\documentclass[11pt]{amsart}
\usepackage{amsmath,amssymb,amsthm}
\usepackage{booktabs}
\usepackage{array}
\usepackage{graphicx}
\usepackage{xcolor}
\usepackage[hidelinks]{hyperref}
\hypersetup{pdftitle={Birkhoff's retrograde orbit conjecture, stability and dynamical convexity in the planar restricted three-body problem},pdfauthor={Utshob Kandel}}
\usepackage[margin=1in]{geometry}
\theoremstyle{plain}
\newtheorem{theorem}{Theorem}[section]
\newtheorem{lemma}[theorem]{Lemma}
\newtheorem{proposition}[theorem]{Proposition}
\newtheorem{corollary}[theorem]{Corollary}
\newtheorem{mainthm}{Theorem}

\newtheorem{maincor}[mainthm]{Corollary}
\theoremstyle{definition}

\newtheorem{remark}[theorem]{Remark}

\begin{document}

\title[Birkhoff's retrograde orbit conjecture]{Birkhoff's retrograde orbit conjecture,\\ stability and dynamical convexity\\ in the planar restricted three-body problem}

\author{Utshob Kandel}
\address{Independent researcher (unaffiliated), Chitwan, Nepal}
\thanks{\textit{Corresponding author.} Utshob Kandel, Chitwan, Nepal. \href{mailto:utshobkandel@gmail.com}{\texttt{utshobkandel@gmail.com}}}
\email{utshobkandel@gmail.com}

\begin{abstract}
In the planar circular restricted three-body problem, a satellite whose Jacobi constant $C$ exceeds the value $C_{L_1}$ at the first Lagrange point stays near one primary or far from both. We study the motion near either primary, regularised at collision, for every mass ratio and every $C>C_{L_1}$.
First, exactly one collision-free periodic orbit is retrograde, that is, embedded and winding once around the primary against the rotation of the frame. As Birkhoff conjectured, it bounds a disk-like global surface of section, and such disks are the pages of an open book. Second, this orbit is stable in the planar problem, and every neighbourhood of it contains infinitely many collision-free periodic orbits. Third, the flow is dynamically convex. Combined with a theorem of Liu and Salom\~ao, the proof also shows that for $C$ slightly below $C_{L_1}$ there are, for every mass ratio, infinitely many orbits homoclinic to the Lyapunov orbit between the primaries. Earlier results of this kind concern large $C$, Hill's lunar problem, mass ratios near $0$, $1/2$ and $1$, and small ranges of parameters. The proof uses an explicit angle that increases along every orbit except the retrograde one, a second one that decreases wherever the motion is retrograde, and coordinates in which Kepler's motion is an exact rotation. It is computer-assisted: interval arithmetic proves inequalities in at most five variables and, for the stability, encloses power series of the invariant tori by a contraction argument.
\end{abstract}

\maketitle

\section{Introduction}\label{sec:intro}

\subsection{The results}
In 1915 Birkhoff proved that in the planar circular restricted three-body problem a satellite can move around either primary on a retrograde periodic orbit, for every mass ratio, as long as the curve of zero velocity has a closed oval around this primary. He thought it probable that such an orbit always bounds a disk that is transverse to the flow and that every other orbit crosses again and again \cite[p.~328]{Birkhoff1915}. A disk of this kind reduces the motion to an area-preserving map. We prove that it exists for all mass ratios and all energies below the first critical value. We also prove that the retrograde orbit is unique and stable, and that the flow is dynamically convex.

Two primaries move on circles about their centre of mass, and a massless satellite moves in the same plane. In the frame
that rotates with the primaries this is a Hamiltonian system with two degrees of freedom, whose energy is usually
replaced by the Jacobi constant $C$. Let $C_{L_1}$ be the value of $C$ at the Lagrange point between the primaries. For
$C>C_{L_1}$ the region open to the satellite has three components, one around each primary and one unbounded. This paper is about the
two bounded ones.

\begin{figure}[!ht]
\centering
\includegraphics[width=0.92\textwidth]{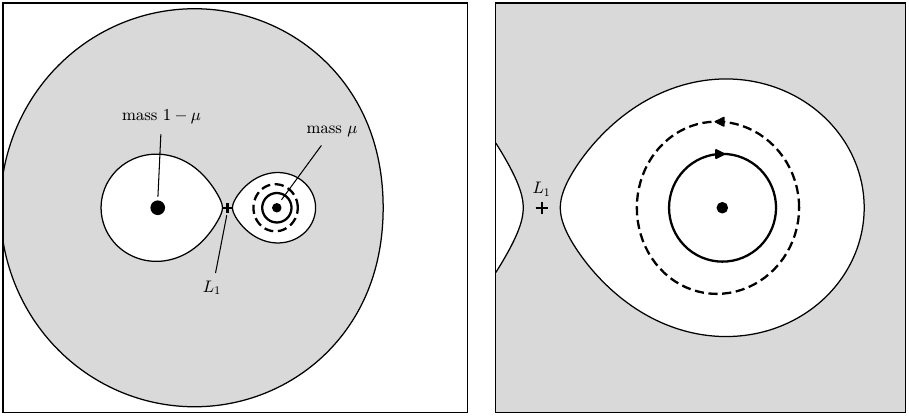}
\caption{The region open to the satellite (white) for $\mu=0.3$ and $C=3.950$, slightly above $C_{L_1}=3.920$. Right: the component $\mathcal K_C$ around the primary of mass $\mu$, with the retrograde orbit (solid) and the symmetric orbit $P$ of Corollary~\ref{cor:symmetric}(1) (dashed). All figures of this paper are illustrations from ordinary numerical integration, and nothing in the proofs uses them.}\label{fig:region}
\end{figure}

Both can be treated at once by a choice of notation. \emph{Throughout, $\mu\in(0,1)$ is the mass of the primary that
the component surrounds}, and the other primary has mass $1-\mu$. Thus small $\mu$ describes the neighbourhood of a light moon and
$\mu$ near $1$ that of the heavy body. The values $0$ and $1$ are excluded. Figure~\ref{fig:region} shows an example.

\begin{mainthm}[the retrograde orbit]\label{thm:birkhoff}
Let $\mu\in(0,1)$ and $C>C_{L_1}(\mu)$. The component of the level of Jacobi constant $C$ that surrounds the primary of mass $\mu$, regularised at collision, is diffeomorphic to $\mathbb{RP}^3$.
\begin{enumerate}
\item It contains exactly one retrograde periodic orbit, that is, exactly one periodic orbit without collision whose curve in the rotating plane is embedded and winds around the primary once, clockwise if the frame turns counterclockwise. Along it the satellite moves clockwise around the primary at all times. The orbit is symmetric under the reflection in the axis of the primaries, and it is elliptic and nondegenerate.
\item This orbit is the binding of a rational open book whose pages are disk-like global surfaces of section. On the double cover $S^3$ it lifts to the binding of an open book whose pages are disks.
\end{enumerate}
\end{mainthm}

Part (2) goes back to Birkhoff \cite[p.~328]{Birkhoff1915} and is called \emph{Birkhoff's retrograde orbit conjecture} by Liu and Salom\~ao \cite[Section~1.4]{LiuSalomao2025}. By part (1) it holds for every retrograde orbit in the sense of Hryniewicz, Salom\~ao and Wysocki \cite[Def.~1.16]{HryniewiczSalomaoWysocki2023}, in particular for the orbits that Birkhoff constructed. \emph{Embedded} means that the velocity never vanishes and that the curve does not meet itself. Along the orbit the polar angle of the satellite about the primary decreases in the rotating frame and, as the proof shows, also in axes of fixed direction.

A global surface of section is a surface bounded by periodic orbits that is transverse to the flow in its interior and that every other orbit meets infinitely often, in forward and in backward time. The word \emph{rational} refers to the boundary of the pages: the orbit is not contractible in $\mathbb{RP}^3$, and the boundary of a page covers it twice. On $S^3$ it covers the lifted orbit once.

\begin{mainthm}[stability and infinitely many periodic orbits]\label{thm:main}
Let $\mu\in(0,1)$ and $C>C_{L_1}(\mu)$. The orbit of Theorem~\ref{thm:birkhoff} is stable in the planar problem. On its energy surface every neighbourhood of it contains invariant tori that fill a set of positive measure, and infinitely many periodic orbits without collision that move clockwise around the primary at all times.
\end{mainthm}
In particular there are infinitely many periodic orbits around each primary for every $\mu\in(0,1)$ and every $C>C_{L_1}(\mu)$. Stable means that all orbits that start close enough to the given one, also with a slightly different Jacobi constant, stay close to it for all positive and negative times. The proof is in Section~\ref{sec:stable}. It uses Theorem~\ref{thm:birkhoff}, classical theorems on area-preserving maps, and one more computation (Appendix~\ref{app:stability}). For large $C$ the stability and the tori are due to Kummer \cite[p.~1335]{Kummer1979}.

The supplement contains a second, independent proof that there are infinitely many periodic orbits, possibly with collisions. It uses neither Theorem~\ref{thm:birkhoff} nor stability, but compares one or two periodic orbits with the volume of the energy surface by means of theorems of Cristofaro-Gardiner, Hryniewicz, Hutchings and Liu \cite{CGHHL2023,CGHHL2026}. Nothing in this paper depends on it.

\begin{mainthm}[dynamical convexity]\label{thm:mainconvex}
Let $\mu\in(0,1)$ and $C>C_{L_1}(\mu)$. On the double cover $S^3$ every closed orbit of the regularised flow has Conley--Zehnder index at least $3$, that is, the flow is dynamically convex. The lift of the orbit of Theorem~\ref{thm:birkhoff} has index $3$.
\end{mainthm}
The theorem answers a question of Albers, Fish, Frauenfelder and van Koert, who asked whether the flow is dynamically convex for all energies below the first critical value, and who tended to believe, on the basis of numerical results, that the answer is yes for all mass ratios \cite[p.~2]{AFFvK2013}. The proof is in Section~\ref{sec:dynconv}. Theorem~\ref{thm:dynconv} says more, namely that the index of every other closed orbit is bounded below by its linking number with the lift of the retrograde orbit.

\begin{maincor}\label{cor:return}
Let $\mu\in(0,1)$ and $C>C_{L_1}(\mu)$, and take a page of the open book on $S^3$ in Theorem~\ref{thm:birkhoff}. The return map of its interior is an area-preserving diffeomorphism of an open disk of finite area, and it has infinitely many periodic points.
\end{maincor}
The corollary follows quickly from Theorems~\ref{thm:birkhoff} and~\ref{thm:main} (Section~\ref{sec:return}), because every closed orbit except the binding meets the page and different orbits give different periodic points.

\begin{maincor}[symmetric periodic orbits]\label{cor:symmetric}
Let $\mu\in(0,1)$ and $C>C_{L_1}(\mu)$, and consider the same component as in Theorem~\ref{thm:birkhoff}.
\begin{enumerate}
\item There is a closed orbit $P$ of the regularised flow that is symmetric under the reflection in the axis of the primaries and crosses every page of the open book on $\mathbb{RP}^3$ in Theorem~\ref{thm:birkhoff} exactly once. On $S^3$, $P$ and the binding orbit lift to the two circles of a Hopf link.
\item Infinitely many closed orbits of the regularised flow are symmetric under this reflection.
\end{enumerate}
\end{maincor}
The proof is in Section~\ref{sec:symmetric}. Part (1) needs only Theorem~\ref{thm:birkhoff}, part (2) also Theorem~\ref{thm:main}. Unlike the periodic orbits in Theorem~\ref{thm:main}, the closed orbits in this corollary may have collisions. That a symmetric disk-like surface of section gives two or infinitely many symmetric orbits was observed by Kang \cite[Section~1.1]{Kang2018}; see also \cite{FrauenfelderKang2023,Kim2022} and Section~\ref{sec:symmetric}. What is new here is the surface of section, and that there are always infinitely many such orbits, for every $(\mu,C)$.

Theorem~\ref{thm:mainconvex} and published theorems on dynamically convex flows give two more open books: $P$ too is the binding of a rational open book whose pages are disk-like global surfaces of section (Corollary~\ref{cor:Pbook}), and the retrograde orbit and $P$ together bound annulus-like ones (Corollary~\ref{cor:annulus}). Apart from these two corollaries nothing in the paper uses Theorem~\ref{thm:mainconvex}.

\begin{maincor}[just below $C_{L_1}$]\label{cor:neck}
For every $\mu\in(0,1)$ there is a number $\epsilon>0$ such that the following holds for $C_{L_1}(\mu)-\epsilon<C<C_{L_1}(\mu)$. The two bounded components are then joined by a neck at the Lagrange point, which contains a hyperbolic periodic orbit, the Lyapunov orbit. A sphere through this orbit divides the joined component, regularised at collision, into two chambers, one around each primary.
\begin{enumerate}
\item The joined component has a $3$-$2$-$3$ foliation in the sense of Liu and Salom\~ao \cite[Def.~1.7]{LiuSalomao2025}. It consists of the Lyapunov orbit, a retrograde orbit around each primary, and surfaces transverse to the flow: the two halves of the sphere and, in each chamber, a family of planes whose boundary covers the retrograde orbit twice, and one cylinder between this orbit, again covered twice, and the Lyapunov orbit.
\item Each chamber contains infinitely many closed orbits of the regularised flow and infinitely many orbits that are homoclinic to the Lyapunov orbit.
\item If the branches of the stable and the unstable manifold of the Lyapunov orbit in one of the chambers do not coincide, the flow has positive topological entropy.
\end{enumerate}
\end{maincor}
Liu and Salom\~ao proved these statements under two hypotheses on the flow at $C=C_{L_1}$ \cite[Thm.~1.9]{LiuSalomao2025}: the double cover of the retrograde orbit has index at least $3$, and no other contractible closed orbit of rotation number $1$ and bounded action is unlinked from it. Both hold if the flow is dynamically convex there. They proved this for $\mu=\tfrac12$, deduced the corollary for $\mu$ near $\tfrac12$ \cite[Thms.~1.12, 1.13]{LiuSalomao2025}, and expect dynamical convexity at $C=C_{L_1}$ for every mass ratio \cite[Remark~1.15]{LiuSalomao2025}. For $\mu$ near $0$ and $1$ they proved the same conclusions for all energies between those of $L_1$ and $L_2$ \cite[Thm.~1.2]{LiuSalomaoNecks2026}. In Section~\ref{sec:neck} we verify the two hypotheses for every mass ratio. This needs the angle and the uniqueness in Theorem~\ref{thm:birkhoff}, but neither dynamical convexity at $C=C_{L_1}$ nor further computation. The method gives no value for $\epsilon$. Corollary~\ref{cor:neck} is the only result of this paper that depends on the preprint \cite{LiuSalomao2025}.

Homoclinic orbits to the Lyapunov orbit were studied by McGehee \cite{McGehee1969} around the heavy primary when the other mass is small, see \cite[Remark~1.14]{LiuSalomao2025}. For the transversality of the invariant manifolds of Lyapunov orbits see \cite{LlibreMartinezSimo1985}.

\medskip\noindent\textbf{Scope.}\ {} Uniqueness in Theorem~\ref{thm:birkhoff} concerns embedded curves. Numerically there are also periodic orbits that go around the primary once, clockwise, and cross themselves (Section~\ref{sec:uidea}). Stability is meant in the plane, and we give no estimate for the size of the neighbourhoods. The closed orbits in the corollaries are those of the regularised flow. We call them \emph{generalised} periodic orbits: each of them is a periodic solution of the restricted problem or a periodic chain of arcs from collision to collision. Theorem~\ref{thm:mainconvex} is weaker than convexity of the energy surface in suitable coordinates, which we do not prove. At $C=C_{L_1}$ the surface is singular. There Liu and Salom\~ao proved the lower bound $3$ for the index of the closed orbits in the regular part of the level if $\mu=\tfrac12$ \cite[Prop.~1.11, Thm.~1.12]{LiuSalomao2025} or $\mu$ is near $0$ or $1$ \cite[Thm.~1.1]{LiuSalomaoNecks2026}.

\medskip\noindent\textbf{The role of the computer.}\ {} The proofs are written out by hand except for inequalities that are verified in interval arithmetic. For Theorem~\ref{thm:birkhoff} these are inequalities between functions that are explicit except for one radius, the solution of an equation: two tables for the surfaces of section (Appendix~\ref{app:tables}) and three lists for the uniqueness (Appendix~\ref{app:unique}). They have at most five variables, and no orbit is integrated. For Theorem~\ref{thm:main} the invariant tori near the retrograde orbit are computed as a power series up to third order, and a contraction argument encloses the exact series (Appendix~\ref{app:stability}). The set of parameters is compact, because it contains the limits $C=\infty$ and $\mu=0$ and reaches a little below $C_{L_1}$. Theorem~\ref{thm:mainconvex} follows from one more inequality between explicit functions, in five variables (Appendix~\ref{app:dynconv}). The corollaries need no further computation. Each computation was done twice, by programs that share no code. Section~\ref{sec:trust} describes them and lists what each theorem depends on.

The scaled equations extend to the limit $\mu\to0$, which is Hill's lunar problem. What follows there for periodic orbits is the subject of Section~\ref{sec:hillcor}.

\subsection{The idea of Theorem~\ref*{thm:birkhoff}: an angle that only increases}\label{sec:ideaA}
Consider first Kepler's problem in the rotating frame, which is the case $\mu=1$. In Levi-Civita's coordinates $(z,w)\in\mathbb{C}^2$, $q=z^2$, the circular retrograde orbit lies on a complex line $w=-ikz$, where $k>0$ is fixed by the energy ($k=2/\sqrt R$ for the radius $R$). The
function $w+ikz$ therefore vanishes on this orbit and nowhere else on the energy surface, and away from the orbit its argument is an angle. Suppose that this angle increases along every other orbit, with a speed that stays positive near the circular orbit too. Then the flow crosses each surface on which the angle is constant in one direction only, and every orbit comes back to it. These surfaces are the pages.

For other mass ratios we use the same function in scaled form, $W=w+i\kappa kz$ with $\kappa=\mu^{1/3}$, and we choose $k$ from the energy by
\begin{equation}\label{eq:kintro}
\frac{C-(1-\mu)^2-2(1-\mu)}{\mu^{2/3}}=\frac{k^2}4-\frac4k ,
\end{equation}
as in Kepler's problem. It remains to show that this angle still increases along the flow and that there is a true periodic orbit near the line $W=0$.

Away from this line the derivative of $\arg W$ along the flow has an exact formula. For given distance from the primary the worst direction is the one towards the other primary, and this leaves an inequality in one variable. One expects trouble near the Lagrange point, but the two quantities
that compete there tend to zero together, and their quotient stays away from the critical value (Lemma~\ref{lem:lagr}). For this reason the proof needs no expansion at $L_1$, and no limit in $\mu$ is special.

The periodic orbit is found as a fixed point of a map on Fourier series. For large $k$ the estimates are done by hand, otherwise by the second table. Near this orbit we replace $W$ by the deviation from the true periodic orbit and join the two functions smoothly. The first table shows that the angle increases there as well. Convexity and holomorphic curves are not used in this proof, and neither is the direct orbit.

For the uniqueness we need a second angle. In Kepler's problem the Laplace vector, which points to the pericentre, stands still in axes of fixed direction and therefore turns clockwise in the rotating frame. For every $\mu$ and $C$ a modification of its direction decreases along each orbit as long as the satellite moves clockwise around the primary. The two angles are coupled, because over one clockwise turn of the satellite their difference changes by a fixed amount. On a second orbit of this kind the first angle would have to increase and the second one to decrease, and for a single turn this is impossible. It remains to see that on an embedded retrograde orbit the satellite always moves clockwise, and this follows from a comparison of forces along its outward and inward arcs (Section~\ref{sec:ucurve}).

\subsection{The idea of Theorem~\ref*{thm:main}: coordinates in which Kepler's motion is a rotation}\label{sec:idea}
On a small surface transverse to the retrograde orbit the flow has a return map. It preserves an area, and the orbit is a fixed point. By Theorem~\ref{thm:birkhoff} this point is elliptic, so that near it the map is, to first order, a rotation by an angle $\omega$ in suitable coordinates. Suppose that $0<\omega<\tfrac\pi2$ and that the angle of rotation changes with the distance from the fixed point, with a coefficient $\mathcal T\ne0$ in the lowest order. Moser's theorem then gives closed invariant curves around the fixed point, in every neighbourhood of it and for all nearby energies at once. The flow carries them around the orbit and forms tori. A torus divides the three-dimensional energy surface, and an orbit that starts inside stays inside. This is the stability. Since the angle of rotation changes with the distance, Birkhoff's fixed point theorem gives infinitely many periodic points in every neighbourhood of the fixed point.

There remain the two conditions on $\omega$ and $\mathcal T$, which have to be proved for every mass ratio and every energy. The obstacle is the limit $C\to\infty$. There the motion tends to Kepler's, all orbits close, and both numbers tend to $0$. We therefore use Poincar\'e's variables for the Kepler ellipse on which the satellite moves at a given moment, scaled with the energy. In them the eccentricity and the direction of the pericentre form one complex number $x$, and the mean longitude $t$ serves as time. In Kepler's problem in the rotating frame $x$ moves on a circle with constant speed. In general the equation of motion on the energy surface is
\[
\frac{dx}{dt}=i\varepsilon\,\bigl(x+\varepsilon\,g(x,t)\bigr),\qquad \varepsilon=\frac8{k^3},
\]
with a function $g$ that remains analytic for $\varepsilon=0$, that is, for $C=\infty$, and also in the limit $\mu=0$. The powers of $\varepsilon$ can then be divided out of $\omega$ and $\mathcal T$ by hand. What is left are two inequalities between numbers of order one on a compact set of parameters. They are proved for all energies at once: the invariant tori near the orbit are computed as power series, and a contraction argument in interval arithmetic encloses the exact series (Appendix~\ref{app:stability}).

\subsection{The idea of Theorem~\ref*{thm:mainconvex}: a comparison of two speeds}\label{sec:ideaC}
The usual way to dynamical convexity is to show that the energy surface is strictly convex in suitable coordinates \cite{HWZ1998}. In Levi-Civita's coordinates this fails already for Kepler's problem in the rotating frame, for energies close to the critical one \cite[Thm.~1.2]{AFFvK2013}; what is known for other mass ratios is reported in Section~\ref{sec:earlier}. We use the angle of Section~\ref{sec:ideaA} instead. The index of a closed orbit counts how often nearby orbits turn around it. Along every closed orbit on $S^3$ other than the lifted retrograde orbit the angle, in the form that is corrected near that orbit, increases by a multiple of $2\pi$, and this multiple is at least $1$. We compare the two speeds at each point of the energy surface outside the retrograde orbit. If nearby orbits always turn faster than the corrected angle, up to a term with mean zero, every such closed orbit turns often enough, and nothing has to be known about it. The comparison is an inequality between explicit functions, which is proved by interval arithmetic. The retrograde orbit itself is treated separately, with the bounds for its rotation from Section~\ref{sec:unique}.

\medskip\noindent\textbf{Relation between the theorems.}\ {}
Theorem~\ref{thm:birkhoff} tells us that the orbit for which the two inequalities behind Theorem~\ref{thm:main} are proved is the retrograde one. Theorem~\ref{thm:mainconvex} uses the angle that was constructed for Theorem~\ref{thm:birkhoff} and the uniqueness of the retrograde orbit. Theorems~\ref{thm:main} and~\ref{thm:mainconvex} do not depend on each other.

In the other direction, Theorem~\ref{thm:mainconvex} implies part (2) of Theorem~\ref{thm:birkhoff} for every retrograde orbit. Hryniewicz and Salom\~ao proved that for a dynamically convex flow on $\mathbb{RP}^3$ every closed orbit with the knot type and the self-linking number of the retrograde orbit binds a rational open book with disk-like surfaces of section as pages \cite[Cor.~1.8]{HryniewiczSalomao2016}, and Liu and Salom\~ao obtained Birkhoff's conjecture in this way for $\mu$ near $\tfrac12$ \cite[Thm.~1.16]{LiuSalomao2025}. In our case this is not a second proof, since our proof of Theorem~\ref{thm:mainconvex} uses the angle and the orbit of Theorem~\ref{thm:birkhoff}. The direct proof gives the pages explicitly, as level sets of the angle, and needs no holomorphic curves.

Theorem~\ref{thm:birkhoff} also reduces the whole flow to an area-preserving map of a disk, and by theorems of Brouwer and Franks such a map has one periodic point or infinitely many (Proposition~\ref{prop:franks}). Theorem~\ref{thm:main} decides between the two, and this is what Corollaries~\ref{cor:return} and~\ref{cor:symmetric}(2) need.

\subsection{Earlier work}\label{sec:earlier}
We translate to our notation, in which $\mu$ is the mass of the primary around which the satellite moves. Appendix~\ref{app:earlier} gives the exact ranges and more references, and Table~\ref{tab:sos} there lists the known surfaces of section.

\medskip\noindent\textbf{Surfaces of section.}\ {}
Birkhoff constructed symmetric retrograde orbits for every mass ratio \cite[\S\S16--18]{Birkhoff1915}, and when the other body has small mass he sketched a disk-like surface of section bounded by such an orbit \cite[\S19]{Birkhoff1915}. For every mass ratio and sufficiently large $C$ the disk was described by Kummer \cite{Kummer1979}. For all $C>C_{L_1}$ it is due to McGehee \cite{McGehee1969} for $\mu$ near $1$, and to Liu and Salom\~ao for $\mu$ near $0$, $\tfrac12$ and $1$, who show that every retrograde orbit bounds one \cite{LiuSalomao2025,LiuSalomaoNecks2026}. In Hill's lunar problem they prove the conjecture for all energies below the critical one \cite{LiuSalomaoHill2026}. Earlier results for $\mu$ near $0$ depend on $C$ \cite{AFFHvK2012,HryniewiczSalomao2016,Kim2022}, and for a small range of energies around the heavier primary there is a computer-assisted proof by Joung and van Koert \cite{JoungvanKoert2025}. Grisa has announced computer-assisted proofs for all $C>C_{L_1}$ at three single values of $\mu$ \cite{Grisa2026,Grisa2026b}, which we have not checked (Appendix~\ref{app:earlier}). No earlier result that we found covers every mass ratio, or an explicit interval of mass ratios, for all energies up to the first critical one. Joung and van Koert write that uniqueness and nondegeneracy of the retrograde orbit were known for a small mass of the other body, but not in general \cite[p.~1]{JoungvanKoert2025}.

\medskip\noindent\textbf{Dynamical convexity.}\ {}
Hofer, Wysocki and Zehnder introduced this condition and showed that it implies the existence of a disk-like global surface of section on $S^3$ \cite{HWZ1998}. For Kepler's problem in the rotating frame it was proved by Albers, Fish, Frauenfelder and van Koert \cite{AFFvK2013}. Liu and Salom\~ao proved it for all $C>C_{L_1}$ and $\mu$ near $0$, $\tfrac12$ and $1$ \cite{LiuSalomao2025,LiuSalomaoNecks2026}, and in Hill's lunar problem for every energy up to and including the critical one \cite[Cor.~2.7]{LiuSalomaoHill2026}. Most of these results follow from strict convexity in suitable coordinates. Around the heavy primary Frauenfelder, van Koert and Zhao have such an embedding for Kepler's problem in the rotating frame, below the first critical energy, and for the restricted problem outside a small neighbourhood of the collisions \cite{FrauenfelderVanKoertZhao2016,FrauenfelderVanKoertZhao2022}.

That Birkhoff's conjecture could be proved by convexity was proposed by Frauenfelder, van Koert and Zhao \cite[p.~3]{FrauenfelderVanKoertZhao2016}. In their numerical computations Levi-Civita's surface seems to be convex for all $\mu\in(0.01,0.99)$ up to the critical energy, and convexity seems to fail only for $\mu$ very close to $0$ or $1$ and energies close to the critical one. They add that this is not a proof, and that a proof would need precise estimates, for instance in interval arithmetic \cite[p.~5]{FrauenfelderVanKoertZhao2016}. Joung and van Koert announce work of Bowen Liu and van Koert that proves convexity for a wide range of parameters \cite[Remark~1.4]{JoungvanKoert2025}. According to Joung's thesis it also shows that for $\mu=\tfrac12$ convexity fails at some energies close to the critical one \cite[Thm.~6.4.6]{Joung2025}. By the theorem of Hofer, Wysocki and Zehnder a proof of convexity gives dynamical convexity, and with it a surface of section, for the parameters that it covers. Where convexity fails, other coordinates or another argument are needed, and the uniqueness of the retrograde orbit does not follow from convexity.

\medskip\noindent\textbf{Stability and infinitely many periodic orbits.}\ {}
For every mass ratio and large $C$ Kummer proved that the retrograde orbit is stable and surrounded by infinitely many invariant tori \cite{Kummer1979}. Numerically its stability has been studied since the 1960s, by H\'enon in Hill's problem \cite{Henon1969}, by H\'enon and Guyot \cite{HenonGuyot1970}, and by Benest around the lighter primary for all mass ratios \cite{Benest1974,Benest1977}. In this literature the orbit belongs to the family called $f$. Benest finds that all orbits of the family are linearly stable if the lighter body has mass less than about $0.0477$, and that an interval of unstable orbits appears for larger masses \cite[p.~152]{Benest1977}. By Theorem~\ref{thm:main} these unstable orbits have $C\le C_{L_1}$. Hryniewicz and Salom\~ao asked whether the boundary orbit of the surface of section that convexity gives is elliptic, having in mind a study of its stability with KAM theory, and they found an elliptic or parabolic one for $\mu$ near $0$, depending on $C$ \cite[p.~2, Thm.~1.12]{HryniewiczSalomao2016}. For the retrograde orbit Theorems~\ref{thm:birkhoff} and~\ref{thm:main} give both properties, for every $(\mu,C)$. The existence of infinitely many periodic orbits is classical when almost all mass is in the primary \cite{Poincare1912,Birkhoff1913,Birkhoff1915} and for large $C$ \cite{Conley1963,Kummer1979}; for Hill's problem and large $C$ it is proved in \cite{GrottaRagazzoLiuSalomao2025}.

Computer-assisted proofs have been used in this problem before, among others for invariant tori that confine an asteroid \cite{CellettiChierchia2007}, for heteroclinic connections between periodic orbits \cite{WilczakZgliczynski2003,WilczakZgliczynski2005}, and for transversal intersections of invariant manifolds of Lyapunov orbits \cite{Capinski2012}.

To our knowledge, both parts of Theorem~\ref{thm:birkhoff} are new in this generality, stability was known only for large $C$, and the question of \cite[p.~2]{AFFvK2013} was open for general mass ratios.

\subsection{Plan of the paper}
Section~\ref{sec:setting} fixes the coordinates and the energy surface. Section~\ref{sec:birkhoff} constructs the orbit and the surfaces of section of Theorem~\ref{thm:birkhoff}, with two tables in Appendix~\ref{app:tables}, and contains the proofs of Corollaries~\ref{cor:return} and~\ref{cor:symmetric}, which use Theorem~\ref{thm:main}. Section~\ref{sec:unique} proves that the orbit is unique, elliptic and nondegenerate, with three lists in Appendix~\ref{app:unique}. Section~\ref{sec:stable} proves Theorem~\ref{thm:main}, with a computation that Appendix~\ref{app:stability} describes. Section~\ref{sec:dynconv} proves Theorem~\ref{thm:mainconvex}, with Appendix~\ref{app:dynconv}; it uses Sections~\ref{sec:birkhoff} and~\ref{sec:unique} but not Section~\ref{sec:stable}. Its last part proves Corollary~\ref{cor:neck}. Hill's lunar problem follows in Section~\ref{sec:hillcor}, and Section~\ref{sec:trust} describes the computer-assisted parts. Appendix~\ref{app:earlier} contains the details on earlier work.
\section{The energy surface}\label{sec:setting}

\subsection{Coordinates centred at the primary}
We normalise the distance of the primaries, the total mass and the angular velocity to $1$. In the usual barycentric frame put the
primary of mass $\mu$ at $(1-\mu,0)$ and the other one at $(-\mu,0)$. The Hamiltonian is
$H=\tfrac12|p|^2+yp_x-xp_y-\mu/\rho_1-(1-\mu)/\rho_2$, where $\rho_1,\rho_2$ are the distances to the primaries of mass $\mu$ and $1-\mu$, and $C=-2H$. We move the origin to the primary of mass $\mu$ and subtract its
velocity: $x=1-\mu+q_1$, $y=q_2$, $p_x=P_1$, $p_y=P_2+1-\mu$. With complex notation for $q$ and
$J=q_1P_2-q_2P_1$ this gives
\begin{equation}\label{eq:H}
H+\tfrac12c_0=\tfrac12|P|^2-J-\frac\mu{|q|}-\mathsf T(q),\qquad
\mathsf T(q)=(1-\mu)\Bigl(\frac1{|1+q|}-1+q_1\Bigr),
\end{equation}
where $c_0=(1-\mu)^2+2(1-\mu)$. The level of Jacobi constant $C$ is $\{H+\tfrac12c_0=-\tfrac12E\}$ with
\[
E=C-c_0 .
\]
The \emph{tide} $\mathsf T$ vanishes to second order at $q=0$. For $q=re^{i\varphi}$ with $r<1$ it is
$\mathsf T=(1-\mu)\sum_{n\ge2}(-r)^nP_n(\cos\varphi)$, where $P_n$ are the Legendre polynomials. Since
$|\dot q|^2=\Phi(q)-C$ with
\begin{equation}\label{eq:Phi}
\Phi(q)=c_0+\frac{2\mu}{|q|}+|q|^2+2\mathsf T(q),
\end{equation}
the positions open to the satellite are $\{\Phi\ge C\}$. Write $f(r)=r^2+2/r$. The identity
$x^2+y^2=\mu\rho_1^2+(1-\mu)\rho_2^2-\mu(1-\mu)$ gives
\begin{equation}\label{eq:star}
\Phi=\mu f(\rho_1)+(1-\mu)f(\rho_2)-\mu(1-\mu).
\end{equation}
The function $f$ is strictly convex with minimum $f(1)=3$.

Let $L_1$ be the critical point of $\Phi$ between the primaries, $d_1\in(0,1)$ its distance from the primary of mass $\mu$ and
$C_{L_1}=\Phi(L_1)$. For $C>C_{L_1}$ let $\mathcal K_C$ be the component of $\{\Phi\ge C\}$ whose closure contains the origin.
By \eqref{eq:star}, $C_{L_1}\ge3-\mu(1-\mu)$, so $E>3\mu>0$.

\begin{lemma}\label{lem:disc}
If $C>C_{L_1}$, then $\mathcal K_C$ lies in the open disk $\{\rho_1<d_1\}$, and it contains every point $q\ne0$ of this disk with $\Phi(q)\ge C$.
\end{lemma}
\begin{proof}
On the circle $\rho_1=d_1$ only $f(\rho_2)$ varies in \eqref{eq:star}, and $\rho_2$ runs through $[1-d_1,1+d_1]$. By convexity
the maximum is at an end. Since $f(1+d)-f(1-d)=-4d^3/(1-d^2)<0$, it is at $\rho_2=1-d_1$, which is $L_1$. Hence
$\Phi\le C_{L_1}<C$ on the circle. The connected set $\mathcal K_C$ contains points near the origin and does not meet the circle.

For the second statement we use that $\Phi$ has no local maximum: by \eqref{eq:star} its Laplacian is
\[
\mu\Bigl(4+\frac2{\rho_1^3}\Bigr)+(1-\mu)\Bigl(4+\frac2{\rho_2^3}\Bigr)>0 .
\]
Let $O$ be a component of $\{\Phi>C\}$ in the disk. If the origin were not in the closure of $O$, this closure would be compact and free of singularities, with $\Phi=C$ on the boundary of $O$, and $\Phi$ would have a maximum in $O$. Thus $O$ reaches the
origin. Since $\Phi\to\infty$ there, all points near the origin belong to one component, and therefore $O$ is the only component and $O\subset\mathcal K_C$. A point of the disk with $\Phi=C$ is not a local maximum, so it lies in the closure of $O$ and therefore in $\mathcal K_C$.
\end{proof}

The first statement is also \cite[Cor.~5.3]{AFvKP2012}.

\subsection{Regularisation}
Let $q=z^2$ and $P=w/(2\bar z)$ (Levi-Civita \cite{LeviCivita1906,LeviCivita1920}). Then $P\cdot dq=w\cdot dz$, and the map is two-to-one with deck
transformation $\sigma(z,w)=(-z,-w)$. Multiplying \eqref{eq:H} by $4|z|^2$ turns the energy level into $\{K=0\}$ with
\begin{equation}\label{eq:K}
K=\tfrac12|w|^2+2E|z|^2-4\mu-2|z|^2(z_1w_2-z_2w_1)-4|z|^2\mathsf T(z^2).
\end{equation}
The function $K$ is analytic for $z^2\ne-1$, in particular at collision, where $z=0$. On $\{K=0\}$ the flow of $K$ is the physical flow with
the time change $dt=4|z|^2ds$. Let $\mathcal L\subset\{K=0\}$ be the preimage of the energy surface over
$\mathcal K_C\setminus\{0\}$ together with the collision circle $\{z=0,\ |w|^2=8\mu\}$.

\begin{lemma}\label{lem:star}
For every $\mu\in(0,1)$ and $C>C_{L_1}(\mu)$, $\mathcal L$ is a compact connected regular component of $\{K=0\}$, and the radial field
$Y=\tfrac12(z\partial_z+w\partial_w)$ satisfies $dK(Y)>0$ on it. Hence $\mathcal L$ is a star-shaped hypersurface
of $\mathbb{R}^4$, and $\lambda=\tfrac12(w\cdot dz-z\cdot dw)$ restricts to a contact form on $\mathcal L\cong S^3$ whose Reeb
field is a positive multiple of the Hamiltonian field of $K$.
\end{lemma}
\begin{proof}
The flow of $Y$ covers $(q,P)\mapsto(e^tq,P)$, the flow of $X=q\,\partial_q$. Away from $z=0$ we have
$K=4|z|^2(H+\tfrac12c_0+\tfrac12E)$, so $dK(Y)=4|z|^2\,dH(X)$ on $\{K=0\}$. The field $X$ is transverse to the component of
the energy surface by \cite[Prop.~5.1]{AFvKP2012}, and this holds for both components and for every mass ratio
\cite[Thm.~A, Rem.~1.9]{AFvKP2012}. The component is connected and $dH(X)\to+\infty$ at collision, because the term $\mu/|q|$ dominates, so
$dH(X)>0$ everywhere on it. At $z=0$ we have $dK(Y)=\tfrac12|w|^2=4\mu>0$.

Over $\mathcal K_C$ the numbers $|z|^2=|q|$ and $|1+q|^{-1}$ are bounded, so $K=0$ bounds $|w|$. Limits of points with $z\ne0$ lie
over $\mathcal K_C$ or on the collision circle, so $\mathcal L$ is compact. It is open in $\{K=0\}$ because $\mathcal K_C$ is
isolated in $\{\Phi\ge C\}$ by Lemma~\ref{lem:disc}. Radial projection $\mathcal L\to S^3$ is a local diffeomorphism from a compact manifold, so it is a
covering on each component, hence a diffeomorphism. The directions with $z=0$ are reached only by the collision circle, so
there is one component. Finally, let $\omega=\sum dw_i\wedge dz_i$. Then $\iota_Y\omega=\lambda$, $d\lambda=\omega$ and $\lambda(X_K)=dK(Y)>0$.
Therefore $\lambda$ is a contact form on $\mathcal L$, and $X_K$, which spans the kernel of $d\lambda|_{\mathcal L}$, is a positive multiple of its Reeb field.
\end{proof}

\subsection{Generalised periodic orbits}
The map $\sigma$ preserves $K$ and acts freely on $\mathcal L$, and we put $M=\mathcal L/\sigma\cong\mathbb{RP}^3$. \emph{Generalised periodic
orbits} are the closed orbits on $M$, each counted once as a set. Away from collision they are the periodic orbits
of the satellite in $\mathcal K_C$.

\subsection{Hill's scaling}\label{sec:hill}
Put
\begin{equation}\label{eq:kG}
\kappa=\mu^{1/3},\qquad \Gamma=\frac{C-c_0}{\mu^{2/3}}=\frac E{\kappa^2},\qquad q=\kappa\xi,\quad P=\kappa\eta .
\end{equation}
Then $\kappa^{-2}(H+\tfrac12c_0)=\tfrac12|\eta|^2-\xi\wedge\eta-|\xi|^{-1}-(1-\kappa^3)T_\kappa(\xi)$, on the level $-\Gamma/2$, where
\begin{equation}\label{eq:T}
T_\kappa(\xi)=\frac1{\kappa^2}\Bigl(\frac1{|1+\kappa\xi|}-1+\kappa\xi_1\Bigr)
=\frac{3\xi_1^2-2\kappa\xi_1^3-|\xi|^2(1-\kappa\xi_1)^2}{\sqrt\Delta\,\bigl(1+(1-\kappa\xi_1)\sqrt\Delta\bigr)},\qquad
\Delta=1+2\kappa\xi_1+\kappa^2|\xi|^2 .
\end{equation}
The second form has no division by $\kappa$ and is analytic for $\kappa|\xi|<1$. At $\kappa=0$ it is $(3\xi_1^2-|\xi|^2)/2$, and we have Hill's lunar
problem. For fixed $\kappa>0$ the map $C\mapsto\Gamma$ is an increasing bijection, and we write $\Gamma_{L_1}(\kappa)$ for the image of $C_{L_1}$. At the limit,
$\Gamma_{L_1}(0)=3^{4/3}$.

\medskip\noindent\textbf{The parameter $k$.}\ {}
In Section~\ref{sec:birkhoff} the energy is measured by the number $k>0$ with
\begin{equation}\label{eq:k}
\Gamma=\frac{k^2}4-\frac4k .
\end{equation}
The right side increases from $-\infty$ to $\infty$, so $k$ and $\Gamma$ determine each other. In Kepler's problem in the rotating frame with the same $\Gamma$, the circular retrograde orbit has radius $|\xi|=4/k^2$. The letter $k$ has this meaning throughout, and $\kappa$ is always $\mu^{1/3}$.

\medskip\noindent\textbf{Hill's lunar problem.}\ {}
At $\kappa=0$ the scaled problem is
\[
h_0=\tfrac12|\eta|^2-\xi\wedge\eta-\frac1{|\xi|}-\tfrac12(3\xi_1^2-|\xi|^2),\qquad |\dot\xi|^2=\Phi_0(\xi)-\Gamma\ \text{ on }\{h_0=-\tfrac12\Gamma\},\qquad \Phi_0=\frac2{|\xi|}+3\xi_1^2 .
\]
Its critical points are $(\pm\varrho,0)$ with $\varrho=3^{-1/3}$, and the critical value is $\Gamma=3^{4/3}$. Lemmas~\ref{lem:disc} and~\ref{lem:star} need a new proof there, because $(1-\mu)f(\rho_2)$ in \eqref{eq:star} has no meaning at $\kappa=0$. Let $\mathcal K$ be the component of $\{\Phi_0\ge\Gamma\}$ next to the origin.

\begin{lemma}\label{lem:hill}
Let $\Gamma>3^{4/3}$. (1) $\mathcal K=\{0<|\xi|<\varrho,\ \Phi_0\ge\Gamma\}$, and this set is star-shaped. (2) The conclusions of Lemma~\ref{lem:star} hold for the lift of the energy surface over $\mathcal K$.
\end{lemma}
\begin{proof}
We use polar coordinates $(r,\varphi)$. (1) On $r=\varrho$ we have $\Phi_0\le2/\varrho+3\varrho^2=3^{4/3}<\Gamma$. For $0<r<\varrho$ we have $\partial_r\Phi_0=-2/r^2+6r\cos^2\varphi<0$. Hence the points with $\Phi_0\ge\Gamma$ in the disk form one segment on each ray, beginning at the origin, and their union is $\mathcal K$.
(2) For $0<r<\varrho$ we also have $\partial_r^2\Phi_0\ge4/r^3>2$. Therefore
$g=(\partial_r\Phi_0)^2-4(\Phi_0-\Gamma)$ satisfies $\partial_rg=2\,\partial_r\Phi_0\,(\partial_r^2\Phi_0-2)<0$. On $\partial\mathcal K$ we have $g=(\partial_r\Phi_0)^2>0$, hence $g>0$ on $\mathcal K\setminus\{0\}$. With the velocity
$v=\dot\xi$ and $X=\xi\,\partial_\xi$ one computes
\[
dh_0(X)=-\xi\wedge v+\frac1r-3\xi_1^2\ \ge\ r\bigl(-\tfrac12\partial_r\Phi_0-|v|\bigr)>0,\qquad\text{since } |v|^2=\Phi_0-\Gamma<\tfrac14(\partial_r\Phi_0)^2 .
\]
This replaces \cite[Prop.~5.1]{AFvKP2012} in the proof of Lemma~\ref{lem:star}, and the rest of that proof does not change.
\end{proof}

\subsection{Notation}\label{sec:notation}
Table~\ref{tab:notation} lists the symbols that are used throughout and the letters whose meaning depends on the section. All other letters are used only in the section that introduces them and in the appendix that belongs to it.

\begin{table}[!ht]
\centering
\caption{Notation.}\label{tab:notation}
\footnotesize
\renewcommand{\arraystretch}{1.15}
\begin{tabular}{>{\raggedright\arraybackslash}p{0.25\textwidth}>{\raggedright\arraybackslash}p{0.66\textwidth}}
\toprule
$\mu$, $c=1-\mu$, $\kappa=\mu^{1/3}$ & mass of the primary considered, mass of the other one, length scale\\
$C$, $E$, $\Gamma$, $k$ & four ways to measure the energy: $E=C-c_0$, $\Gamma=E/\kappa^2=\tfrac14k^2-\tfrac4k$\\
$d_1$, $R_L=d_1/\kappa$, $\bar d=1-d_1$ & distance of $L_1$ from the primary, the same in scaled form, distance from the other primary\\
$\mathcal K_C$ & region open to the satellite around the primary\\
$K$, $\hat K=\kappa^{-3}K$ & regularised Hamiltonian in the variables $(z,w)$, and in the scaled variables $(Z,\hat w)$\\
$\mathcal L\cong S^3$, $M=\mathcal L/\sigma$ & regularised energy surface and its quotient $\mathbb{RP}^3$; $X$ is the direction of the flow\\
$R$, $\varphi$, $\theta=\tfrac12\varphi$, $u$ & scaled distance, polar angle, angle of $z$, scaled velocity measured from that on Kepler's circle; $\bar k=k+2R$, $\ell=k/\bar k$\\
$\mathsf T$, $T_\kappa$, $h=-T_\kappa$, $\mathcal H$ & tide of the other primary, its scaled form, its contribution to $Xu$\\
$W$, $W_g$, $W_*$, $\vartheta=\arg W_*$ & the function with increasing argument away from $B$, near $B$, joined, and the angle\\
$B$, $\bar B$, $P$ & retrograde orbit on $\mathcal L$, the same on $M$, symmetric orbit of Corollary~\ref{cor:symmetric}(1)\\
\midrule
$\alpha$ & function $\alpha(r)$ in Section~\ref{sec:region}; angle of a page in Sections~\ref{sec:openbook} to~\ref{sec:symmetric}\\
$\delta$ & $0.03\,k$ in Sections~\ref{sec:birkhoff} and~\ref{sec:unique}; $\kappa\ell_0^2$ in Section~\ref{sec:stable}\\
$d$ & $0.03$ in Lemma~\ref{lem:twist}; $d_1$ in Section~\ref{sec:ucurve}; $j-k$ for a monomial $z^j\bar z^k$ in Appendix~\ref{app:stability}\\
$\eta$ & momentum that belongs to $\xi$ in Sections~\ref{sec:setting} and~\ref{sec:stable} and Appendix~\ref{app:stability}; cut-off function in Sections~\ref{sec:usecond} to~\ref{sec:unear}; $1-R/R_L$ in Section~\ref{sec:dynconv} and Appendix~\ref{app:dynconv}\\
$\Omega$ & angular velocity $-X\theta$ in Sections~\ref{sec:birkhoff} and~\ref{sec:unique}; frequency on the invariant tori in Appendix~\ref{app:stability}\\
$\varepsilon$, $\ell_0$ & $\ell_0=2/k$, $\varepsilon=\ell_0^3$ in Section~\ref{sec:stable}; $\varepsilon_0$ is the constant of the gluing in Section~\ref{sec:twist}\\
$\lambda$ & contact form; eigenvalue of the return map in Section~\ref{sec:stable}\\
$\tau$ & $\tau_1=\tfrac1{10}k$ and $\tau_2=\tfrac15k$ are radii in the $u$-plane; $\tau$ is the scaled twist coefficient in Section~\ref{sec:stable}\\
$t$ & $|u|/k$ in Sections~\ref{sec:birkhoff} and~\ref{sec:unique}; time in Section~\ref{sec:ucurve}; mean longitude in Section~\ref{sec:stable}\\
$\psi$ & cut-off function in Sections~\ref{sec:twist} and~\ref{sec:unique}; eccentric longitude in Appendix~\ref{app:stability}\\
$N$ & right side of \eqref{eq:Xu}\\
$S$, $\mathsf S$ & bound in Lemma~\ref{lem:twist}; $S=k\sqrt R$ and the matrix \eqref{eq:dcS} in Section~\ref{sec:dynconv}\\
$V$, $g$, $f$, $\nu$ & in Section~\ref{sec:dynconv}: rescaled velocity, function with mean zero, scaling factor, unit normal; in Appendix~\ref{app:dynconv} $\nu$ is a quotient of two small numbers\\
\bottomrule
\end{tabular}
\end{table}
\section{Surfaces of section}\label{sec:birkhoff}

\subsection{Statement and idea}\label{sec:bidea}
Recall from Section~\ref{sec:setting} the surface $\mathcal L\cong S^3$, its deck transformation $\sigma$ and the quotient $M=\mathcal L/\sigma\cong\mathbb{RP}^3$. The
reflection $\mathcal R(z,w)=(\bar z,-\bar w)$ preserves $\mathcal L$ and reverses the flow. The following theorem contains Theorem~\ref{thm:birkhoff} except for the statements that the orbit is unique, elliptic and nondegenerate, which are proved in Section~\ref{sec:unique}.

\begin{theorem}\label{thm:section}
Let $\mu\in(0,1)$ and $C>C_{L_1}(\mu)$. The flow on $\mathcal L$ has a closed orbit $B$, free of collisions, along which $\arg z$ decreases strictly, by $2\pi$ in one
period. It is invariant under $\sigma$ and, as a set, under $\mathcal R$. It is the binding of an open book of $\mathcal L$ with pages $D_\alpha$, $\alpha\in\mathbb{R}/2\pi\mathbb{Z}$, such that
\begin{enumerate}
\item every $D_\alpha$ is a smoothly embedded closed disk with boundary $B$, and its interior is transverse to the flow;
\item every orbit other than $B$ meets the interior of every $D_\alpha$ infinitely often, in forward and in backward time, and the return times are bounded;
\item $\sigma(D_\alpha)=D_{\alpha+\pi}$.
\end{enumerate}
\end{theorem}

In the plane, $B$ covers a periodic orbit of the satellite that goes once around the primary in the retrograde direction, with angular velocity of one sign, and is
symmetric about the line of the primaries. By (3) the pages descend to $M$: the interior of each $D_\alpha$ is embedded in $M$, its boundary covers $B/\sigma$ twice, and
we get a rational open book of $\mathbb{RP}^3$ whose pages are disk-like global surfaces of section. The polar angle of the satellite about the primary decreases in the rotating frame and also in axes of fixed direction, because in the notation below the angular velocity is $-(k-\operatorname{Im}u)/(2R)-1$ and $-(k-\operatorname{Im}u)/(2R)$ respectively, and
on $B$ we have $|u|<k$. The orbit comes from a fixed point theorem that gives no uniqueness, and for this reason uniqueness needs the separate proof in Section~\ref{sec:unique}.

The proof is by hand except for the inequalities of Lemmas~\ref{lem:tabone} and~\ref{lem:tabtwo}, which are proved in interval arithmetic, and it uses no result of the later sections.

\medskip\noindent\textbf{Idea.}\ {}
Suppose that $W:\mathcal L\to\mathbb{C}$ is a smooth function that vanishes exactly on a closed orbit $B$, to first order, and that $\arg W$ increases along every other orbit. Then the sets
$\{\arg W=\alpha\}$ are surfaces of section with boundary $B$. If $B$ is unknotted, topology forces them to be disks. The task is therefore to find an orbit and a function with these properties. For the Kepler problem in the rotating frame the
velocity on the retrograde circular orbit has constant length and is orthogonal to the position. In the variables $z,w$ this is a linear relation
$w=-i\kappa k z$, where $k$ is determined by the energy, and it suggests the function
\[
W=w+i\kappa kz .
\]
For \emph{every} mass ratio and energy $\arg W$ increases except close to the retrograde orbit, where $W$ has to be corrected because the true orbit is not exactly a circle.

We begin away from the orbit. Among all positions at a given distance from the primary, the one towards the other primary is the worst, by a positivity
property of Legendre polynomials (Section~\ref{sec:region}), and this removes one variable. Near $L_1$ the flow almost stops, and the speed of $\arg W$ tends to $0$. Its sign is still under control: the two quantities that compete there
tend to $0$ together, and their ratio stays at least $\sqrt3$, while $\tfrac32$ would suffice (Sections~\ref{sec:region} and~\ref{sec:outer}). Close to $B$ we use the angle measured from $B$ itself, whose speed is the twist of the flow around $B$ (Section~\ref{sec:twist}). The orbit $B$ is found near the circle as a fixed point in a space of Fourier series (Section~\ref{sec:orbitB}).

\subsection{Coordinates}\label{sec:bcoord}
We write $c=1-\mu=1-\kappa^3$ for the mass of the other primary and use the scaling of Section~\ref{sec:hill}. The energy is given by the number $k>0$ of \eqref{eq:k}, $\Gamma=\tfrac14k^2-\tfrac4k$. For $c=0$ the retrograde circular orbit of energy $\Gamma$ has radius $4/k^2$ and speed $k/2$ in the units of Section~\ref{sec:hill}. Put
\begin{equation}\label{eq:uvar}
q=\kappa Re^{i\varphi},\quad r=\kappa R,\quad \theta=\arg z=\tfrac12\varphi,\qquad u=\frac{w}{\kappa z}+ik,\qquad W=w+i\kappa kz=\kappa zu .
\end{equation}
In this section $\theta$ is the angle of $z$, which is half the polar angle $\varphi$ of $q$. In Sections~\ref{sec:openbook} to~\ref{sec:symmetric} the letters $D$, $D_\alpha$, $F_\alpha$ mean surfaces. There $\alpha$ is the angle of a page, while in the other subsections it is the function $\alpha(r)$ of Section~\ref{sec:region} or its value at the radius in question. The other primary is in the direction $\varphi=\pi$. We abbreviate $\bar k=k+2R$, $\ell=k/\bar k\in(0,1)$ and, with the tide $T_\kappa$ of \eqref{eq:T},
\[
h(R,\varphi)=-T_\kappa(Re^{i\varphi})=\frac1{\kappa^2}\Bigl(1-r\cos\varphi-\frac1{|1+q|}\Bigr),\qquad \mathcal H=2c\,(Rh_R+\ell h+ih_\varphi).
\]
Let $X=(4\kappa)^{-1}X_K$, the Hamiltonian field of \eqref{eq:K} with a constant change of time; the same letter denotes the derivative along it.

\begin{lemma}\label{lem:beq}
On $\mathcal L\setminus\{z=0\}$
\begin{align}
Xu&=N(u,\varphi):=\frac{ik}2u-\frac{u^2}4+\frac{R|u|^2}{2\bar k}-\mathcal H,\qquad X\theta=-\Omega,\quad \Omega:=\tfrac14(k+2R-\operatorname{Im}u),\label{eq:Xu}\\
X\arg W&=\frac{k-2R}4-\frac{R\operatorname{Im}u}{2\bar k}-\operatorname{Im}\frac{\mathcal H}u\qquad(u\ne0),\label{eq:XW}
\end{align}
and the equation $K=0$ is equivalent to each of the two equations
\begin{align}
R\Bigl(k-\operatorname{Im}u+\frac{|u|^2}{2\bar k}+\frac{4ch}{\bar k}\Bigr)&=\frac4k,\label{eq:lev}\\
|u-i\bar k|^2=y^2:=-\frac{8U}R,\qquad U&:=R\Bigl(\frac\Gamma2-\frac1R-\frac{R^2}2+ch\Bigr).\label{eq:y}
\end{align}
On the collision circle $z=0$ we have $X\arg W=k/4$.
\end{lemma}
\begin{proof}
Put $\zeta=w/z$. Then $z_1w_2-z_2w_1=r\operatorname{Im}\zeta$, and $\tfrac14K=\tfrac18r|\zeta|^2-\tfrac12r^2\operatorname{Im}\zeta+r(\tfrac12E-\mathsf T)-\mu$. The gradient of a function of $(r,\varphi)$ is
$2z(\partial_r+\tfrac ir\partial_\varphi)$ in complex notation. Hence Hamilton's equations for $\kappa X=\tfrac14X_K$ are
\[
\frac{\kappa Xz}z=\frac\zeta4-\frac{ir}2,\qquad \frac{\kappa Xw}z=-ir\zeta+\frac i2r\bar\zeta-\bigl(E-2\mathsf T-2r\mathsf T_r-2i\mathsf T_\varphi\bigr),
\]
and hence $\kappa X\zeta=-\tfrac14\zeta^2+r\operatorname{Im}\zeta-E+2\mathsf T+2r\mathsf T_r+2i\mathsf T_\varphi$. Insert $\zeta=\kappa(u-ik)$, $r=\kappa R$, $E=\kappa^2\Gamma$, $\mathsf T=-c\kappa^2h$ and \eqref{eq:k}, and divide by $\kappa^2$:
\[
Xu=\frac{ik}2u-\frac{u^2}4+R\operatorname{Im}u-Rk+\frac4k-2c(h+Rh_R+ih_\varphi).
\]
The equation $\tfrac14K=0$, divided by $\kappa^3$, is $R\bigl(\tfrac18|u|^2-\tfrac14\bar k\operatorname{Im}u+\tfrac14k\bar k-\tfrac2k+ch\bigr)=1$. Multiplication by $4/\bar k$ gives \eqref{eq:lev}, and multiplication by $8/R$ and completing the square
give \eqref{eq:y}. If $4/k$ is taken from \eqref{eq:lev} and inserted in the last formula for $Xu$, we get \eqref{eq:Xu}. The formula for $X\theta$ is $\operatorname{Im}(Xz/z)$, and
\eqref{eq:XW} is $X\theta+\operatorname{Im}(Xu/u)$. At $z=0$ we have $\kappa Xz=\tfrac14w$, $Xw=0$, $W=w$ and $|w|^2=8\mu\ne0$, so that $XW/W=\tfrac14ik$.
\end{proof}

\begin{figure}[!ht]
\centering
\includegraphics[width=0.46\textwidth]{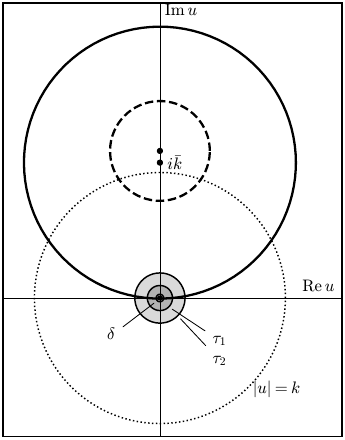}
\caption{The $u$-plane for the values of Figure~\ref{fig:region}, in units of $k$: the circles $|u|=\delta,\tau_1,\tau_2$ and $|u|=k$. For two positions on the side of the other primary, $\varphi=\pi$, the possible $u$ lie on the solid circle ($R=4/k^2$) and on the dashed circle ($R=0.40$), whose centres $i\bar k$ are marked. The orbit $u_B$ lies within $0.002\,k$ of the origin.}\label{fig:disk}
\end{figure}

Equation \eqref{eq:y} is the equation $|\dot q|^2=\Phi-C$ of Section~\ref{sec:setting}. For a given position, $u$ lies on a circle about $i\bar k$, whose centre corresponds to $\dot q=0$. The positions open to the satellite are those with $U\le0$. Figure~\ref{fig:disk} shows two of these circles and the radii $\delta=0.03\,k$, $\tau_1=\tfrac1{10}k$ and $\tau_2=\tfrac15k$, which separate the cases in the proof.

\subsection{The worst direction, and the region}\label{sec:region}
For $0\le r<1$ put
\[
\alpha(r)=\frac{3-2r}{(1-r)^2}=\sum_{n\ge2}(n+1)r^{n-2},\qquad \beta(r)=\frac{6-6r+2r^2}{(1-r)^3}=\sum_{n\ge2}n(n+1)r^{n-2}.
\]
Both increase, and $\alpha(r)\ge3/(1-r)$.

\begin{lemma}\label{lem:worst}
Let $r=\kappa R<1$. For every $\varphi$
\begin{enumerate}
\item[(a)] $|\mathcal H|\le \mathcal H_*(R):=2cR^2\Bigl[\dfrac{2-r}{(1-r)^2}+\dfrac\ell{1-r}\Bigr]\le2cR^2\alpha(r)$, and $\mathcal H=-\mathcal H_*$ at $\varphi=\pi$;
\item[(b)] $|h|\le\dfrac{R^2}{1-r}$ and $|h_R|\le\dfrac{(2-r)R}{(1-r)^2}$, and at $\varphi=\pi$ both are equalities with $h,h_R<0$;
\item[(c)] $|\partial_R\mathcal H|\le2cR\,\beta(r)$ and $|\partial_R(Rh/\bar k)|\le R^2\alpha(r)/\bar k$.
\end{enumerate}
\end{lemma}
\begin{proof}
By the expansion of $1/|1+q|$, $h=-\sum_{n\ge2}(-1)^n\kappa^{n-2}R^nP_n(\cos\varphi)$. The generating function of the Legendre polynomials is $(1-te^{i\varphi})^{-1/2}(1-te^{-i\varphi})^{-1/2}$, so
\begin{equation}\label{eq:legendre}
P_n(\cos\varphi)=\sum_{j=0}^na_ja_{n-j}\,e^{i(2j-n)\varphi},\qquad a_j=4^{-j}\tbinom{2j}j>0 ,\qquad \sum_{j=0}^na_ja_{n-j}=P_n(1)=1 .
\end{equation}
The operator $R\partial_R+\ell+i\partial_\varphi$ multiplies $R^ne^{i(2j-n)\varphi}$ by $n+\ell-(2j-n)=2(n-j)+\ell$. Hence the part of degree $n$ of $\mathcal H$ is
\begin{equation}\label{eq:Hn}
\mathcal H_n=-2c\,(-1)^n\kappa^{n-2}R^n\sum_{j=0}^n\bigl(2(n-j)+\ell\bigr)\,a_ja_{n-j}\,e^{i(2j-n)\varphi},
\end{equation}
and \emph{all coefficients $2(n-j)+\ell$ are positive}. By the symmetry $j\to n-j$ their mean with the weights $a_ja_{n-j}$ is $n+\ell$. At $\varphi=\pi$ every exponential equals $(-1)^n$, so there is no cancellation in the sum over $j$ and $n$.
Summation over $n$ gives (a), and (b) is the same argument for $h$ and $h_R$. For (c), $\partial_R$ replaces $R^n(2(n-j)+\ell)$ by $R^{n-1}\bigl(n(2(n-j)+\ell)-2Rk/\bar k^2\bigr)$. This is at least $R^{n-1}\ell\,(n-2R/\bar k)\ge0$, and the weighted mean is at most $n(n+1)R^{n-1}$.
In the same way $R^{n+1}/\bar k$ is replaced by $R^n\bigl((n+1)/\bar k-2R/\bar k^2\bigr)\in[0,(n+1)R^n/\bar k]$.
\end{proof}

Let $b(R)=\dfrac1R+\dfrac{R^2}2+\dfrac{cR^2}{1-\kappa R}$ on $(0,1/\kappa)$. This function is strictly convex, and by \eqref{eq:y} and Lemma~\ref{lem:worst}(b)
\begin{equation}\label{eq:barrier}
\frac UR\ \ge\ \frac\Gamma2-b(R),\qquad\text{with equality at }\varphi=\pi .
\end{equation}
Thus $L_1$, the critical point on the ray $\varphi=\pi$, corresponds to the minimum of $b$. This minimum is at $R_L:=d_1/\kappa$, and $C>C_{L_1}$ means $\Gamma>2b(R_L)$. The equation $b'(R_L)=0$ reads
\begin{equation}\label{eq:RL}
\frac1{R_L^3}=1+c\,\frac{2-d_1}{(1-d_1)^2} .
\end{equation}

\begin{lemma}\label{lem:bregion}
Let $C>C_{L_1}$.
\begin{enumerate}
\item[(a)] For every $\varphi$, $U/R$ is strictly increasing in $R\in(0,R_L]$, and it is positive at $R_L$. So $\mathcal L$ lies over a star-shaped region $\{R\le R_0(\varphi)\}$, where $R_0(\varphi)<R_L$ is the simple zero of $U$. Conversely, every point of
$\{K=0\}$ with $0<R<R_L$ lies in $\mathcal L$.
\item[(b)] Let $y_\pi(R)=y(R,\pi)$ and $R_0=R_0(\pi)$. Then $y(R,\varphi)\le y_\pi(R)$ and $R_0(\varphi)\le R_0$.
\item[(c)] For every $\theta$ and every $u\in\mathbb{C}$ with $\operatorname{Im}u<k$ there is exactly one point of $\mathcal L$. So $(\theta,u)$ are smooth coordinates on $\{\operatorname{Im}u<k\}\subset\mathcal L$, and $\Omega>0$ there.
\item[(d)] For $0\le a<k$ let $R_a$ be the value of $R$ at $\varphi=\pi$, $u=ia$. Then $|u|\le a$ implies $R\le R_a$.
\item[(e)] $k>4+0.56\,c$.
\end{enumerate}
\end{lemma}
\begin{proof}
(a) By Lemma~\ref{lem:worst}(b), $\partial_R(U/R)\ge-b'(R)>0$ for $R<R_L$, and $U/R\ge\Gamma/2-b(R_L)>0$ at $R_L$. By Lemma~\ref{lem:disc} $\mathcal K_C$ lies in $\{R<R_L\}$, and the part of $\{U\le0\}$ in
this disk is star-shaped, hence connected. It is therefore $\mathcal K_C$. (b) is \eqref{eq:barrier}. (c) By \eqref{eq:y} we look for the zeros of $R\mapsto|u-i(k+2R)|-y(R,\varphi)$ on $(0,R_0(\varphi)]$. The first term has the derivative $2(\bar k-\operatorname{Im}u)/|u-i\bar k|>0$, and $y$
decreases by (a). The difference tends to $-\infty$ at $0$ and is positive at $R_0(\varphi)$. Therefore there is exactly one zero, it is simple, and $y>0$ there. Hence it depends smoothly on $(\theta,u)$. (d) On $|u|\le a$ we have $\bar k-a\le|u-i\bar k|=y\le y_\pi(R)$. The function $\bar k-y_\pi$ increases and
equals $a$ at $R_a$. (e) We have $b(R)\ge\tfrac1R+(\tfrac12+c)R^2\ge\tfrac32(1+2c)^{1/3}$, and this is concave in $c$. Hence $\tfrac{k^2}4-\tfrac4k=\Gamma>3(1+2c)^{1/3}\ge3+1.326\,c$. At $k=4+0.56c$ the left side is at most
$3+1.26c+0.0588c^2+0.0028c^3\le3+1.3217\,c$.
\end{proof}

We need the lower bound (e) because the estimates below get weaker when $k$ is small. Numerically the infimum of $k$ over all $C>C_{L_1}$ is $4$ for $c\to0$ and $4.56$ for $c\to1$, and it is largest near $c=0.86$, where it is about $4.67$. On the ray $\varphi=\pi$ we write $U(R)$ and put
\begin{equation}\label{eq:Q}
Q(R):=2U'(R)=\frac{k^2}4-\frac4k-3R^2-2cR^2\alpha(\kappa R).
\end{equation}

\begin{lemma}[the Lagrange point]\label{lem:lagr}
For $0<R\le R_0$ on the ray $\varphi=\pi$: $Q(R)>0$ and $Q(R)\ge\sqrt3\,R\,y_\pi(R)$.
\end{lemma}
\begin{proof}
$U'(R_0)=R_0\,(U/R)'(R_0)>0$ and $-Q'\ge6R$, so $Q>0$ on $(0,R_0]$. Since $U(R_0)=0$,
\[
Q(R)^2\ \ge\int_R^{R_0}2Q\,(-Q')\,dR'\ \ge\ 12R\int_R^{R_0}Q\,dR'=-24\,R\,U(R)=3R^2y_\pi(R)^2 .\qedhere
\]
\end{proof}
When $C\to C_{L_1}$, both sides tend to $0$ at $L_1$, and the lemma compares them without an expansion.

\subsection{Away from the retrograde orbit}\label{sec:outer}

\begin{proposition}\label{prop:outer}
Let $\mu\in(0,1)$ and $C>C_{L_1}(\mu)$. Then $X\arg W>0$ at every point of $\mathcal L$ with $|u|\ge\tau_1:=\tfrac1{10}k$, and on the collision circle.
\end{proposition}

The collision circle was treated in Lemma~\ref{lem:beq}. The number $\tfrac1{10}$ is a compromise, because the term $\operatorname{Im}(\mathcal H/u)$ is unbounded near $u=0$, and a larger $\tau_1$ makes this section easier and the next one harder.

\medskip\noindent\textbf{Reduction to one variable.}\ {}
Let $a=|u|$. As $\operatorname{Im}u\le a$ and $|\mathcal H|\le\mathcal H_*(R)$, \eqref{eq:XW} gives
\[
X\arg W\ \ge\ G(a):=\frac{k-2R}4-\frac{Ra}{2\bar k}-\frac{\mathcal H_*(R)}a .
\]
By \eqref{eq:y}, $u$ lies on a circle about $i\bar k$ with radius at most $y_\pi(R)$. Hence $\bar k-y_\pi\le a\le\bar k+y_\pi$. Since $G$ is concave in $a$, it is enough to prove $G>0$ at the two ends of the interval
$[\max(\tau_1,\bar k-y_\pi),\ \bar k+y_\pi]$.

\medskip\noindent\textbf{The value at the ends.}\ {}
If $a=\bar k\pm y_\pi>0$, then $u=ia$ is a point of $\mathcal L$ over the ray $\varphi=\pi$, and
\begin{equation}\label{eq:ends}
a\,G(a)=Q(R)+\tfrac14(a-\bar k)(k-6R).
\end{equation}
Indeed, as $\tfrac14\bar k(k-6R)=\tfrac14k^2-kR-3R^2$, the right side is $kR-\tfrac4k-2cR^2\alpha+\tfrac14a(k-6R)$. Now insert $\tfrac4k=R\bigl(k-a+\tfrac{a^2}{2\bar k}-\tfrac{4cR^2}{(1-r)\bar k}\bigr)$, which is
\eqref{eq:lev} at this point, and use $2cR^2\alpha-\tfrac{4cR^3}{(1-r)\bar k}=\mathcal H_*$. The estimate is sharp here, since at these two ends $G(a)$ is the value of $X\arg W$ at a point of $\mathcal L$.

\medskip\noindent\textbf{Upper end, $a=\bar k+y_\pi$.}\ {}
If $k\ge6R$, the right side of \eqref{eq:ends} is at least $Q>0$. If $k<6R$, its last term is at least $-\tfrac32Ry_\pi$, while $Q>0$ and $Q\ge\sqrt3\,Ry_\pi$. In both cases $G>0$.

\medskip\noindent\textbf{Lower end.}\ {}
For $a=\bar k-y_\pi$ the same comparison gives
\begin{equation}\label{eq:lowend}
aG(a)\ \ge\ Ry_\pi\Bigl(\sqrt3+\frac32-\frac k{4R}\Bigr),
\end{equation}
which is useful only if $R$ is not too small compared with $k$. Let $\varpi=\tfrac32+\sqrt3$. For $R>k/(4\varpi)$ \eqref{eq:lowend} suffices. For smaller $R$ we use that for $a\le\bar k$
\begin{equation}\label{eq:Gsimple}
G(a)\ \ge\ \frac{k-4R}4-\frac{2cR^2\alpha(r)}a ,
\end{equation}
together with a lower bound for $a$. Put
\[
J(R)=\frac{k^2}4-kR-\frac1R+\frac4k-\frac73\,cR^2\alpha(\kappa R).
\]
The function $J$ is concave in $R$, and it increases with $k$ as long as $k\ge\max(4,4R)$.

\begin{lemma}\label{lem:J}
If $R\le R_0$, $k>4R$ and $J(R)>0$, then $a=\bar k-y_\pi(R)$ satisfies $a>0$ and $G(a)>0$.
\end{lemma}
\begin{proof}
By \eqref{eq:lev}, $a\ge k-\tfrac4{kR}-\tfrac{4cR^2}{(1-r)\bar k}$. Multiply by $\tfrac14(k-4R)$ and use $\tfrac{k-4R}{4\bar k}\le\tfrac14$ and $\tfrac1{1-r}\le\tfrac13\alpha$. This gives
$\tfrac14a(k-4R)-2cR^2\alpha\ge J(R)>0$; the factor $\tfrac73$ in $J$ is $2+\tfrac13$. Hence $a>0$, and \eqref{eq:Gsimple} gives $G(a)>0$.
\end{proof}

We now go through the values of $R$. Let $R_1=0.255$ if $c\le\tfrac12$ and $R_1=0.24$ if $c>\tfrac12$. For $R\le R_1$ we are so close to the primary that $2cR^2\alpha$ is small even after division by $\tau_1$. For $R_1\le R\le k/(4\varpi)$ we show
$J>0$. For larger $c$ the tide is stronger, and we have to pass to the second argument at a smaller radius.
Steps (i) to (iv) compare the same two numbers, the speed $\tfrac14(k-4R)$ that the angle keeps without the tide, multiplied by $a$, and the bound $2cR^2\alpha(\kappa R)$ for the tide. Our estimates are tightest at the radius $R_1$, where the argument changes.

By Lemma~\ref{lem:bregion}(e), $k\ge k_c:=4+0.56c$. We use $4\varpi(\varpi-1)>28.85$, $1-1/\varpi<0.6907$ and $\tfrac4{k_c}\ge1-0.14c$.

\emph{(i) $R\le R_1$.} Suppose that
\begin{equation}\label{eq:stepi}
2cR^2\alpha(\kappa R)<\tau_1\cdot\tfrac14(k-4R).
\end{equation}
Then $G>0$ on $[\tau_1,\bar k]$ by \eqref{eq:Gsimple}, and on $[\bar k,\bar k+y_\pi]$ by concavity and the upper end. Inequality \eqref{eq:stepi} is hardest at $R=R_1$, $k=k_c$.
For $c\le\tfrac12$ we have $\alpha(0.255)<4.49$. The left side is at most $0.584\,c\le0.292$ and the right side at least $\tfrac1{10}\cdot4\cdot\tfrac14\cdot2.98=0.298$.
For $c>\tfrac12$ we have $\kappa<0.794$ and $\kappa R_1<0.1906$, so $c\,\alpha\le4c$. Also $c\,\alpha\le(1-\kappa^3)(3+1.275\kappa)\le3.3$, because the convex function $\alpha$ lies below its chord on $[0,0.2]$. The left side is
$0.1152\,c\alpha$, and the right side is at least $0.304+0.0985c$. If $c\le0.825$, then $0.1152\cdot4c<0.304+0.0985c$. If $c\ge0.825$, then $0.1152\cdot3.3<0.3803<0.3852\le0.304+0.0985c$.

\emph{(ii) $J(R_1)>0$.} As $J$ increases with $k$, take $k=k_c$. For $c\le\tfrac12$,
$J(R_1)\ge0.058+c\,(1.12-0.1428-0.14-0.682)>0$. For $c>\tfrac12$,
$J(R_1)\ge-0.1267+0.8456c+0.0784c^2-0.1344\min(3.3,4c)\ge0.04$, with the minimum at $c=\tfrac12$.

\emph{(iii) $J(R)>0$ if $k=4\varpi R$ and either $R_n\le R\le0.353$ or $0.353\le R<R_L$, where $R_n:=k_c/(4\varpi)$.} For this $k$
\[
J(R)=R^2\Bigl(4\varpi(\varpi-1)-\frac73c\,\alpha(\kappa R)\Bigr)-\Bigl(1-\frac1\varpi\Bigr)\frac1R .
\]
Let first $R_n\le R\le0.353$; note that $R_n<0.353$ for all $c\le1$. Then $c\alpha\le5.5c$, and $c\alpha\le(1-\kappa^3)(3+2.482\kappa)\le3.75$, again by the chord. As $R^3\ge R_n^3\ge0.0296(1+0.42c)$, the last term divided by $R^2$ is at most
$23.4/(1+0.42c)$. For $c\le0.682$,
\[
\frac{J}{R^2}\ \ge\ 28.85-12.84c-23.4\,(1-0.42c+0.1764c^2)\ \ge\ 5.45-3.02c-4.13c^2>0 .
\]
For $c\ge0.682$, $28.85-\tfrac73\cdot3.75>20>23.4/1.286$. Let now $0.353\le R<R_L$. Then $\kappa R<d_1$, and by \eqref{eq:RL}
\[
c\,\alpha(\kappa R)\le c\,\frac{3-2d_1}{(1-d_1)^2}\le\frac32\,c\,\frac{2-d_1}{(1-d_1)^2}=\frac32\Bigl(\frac1{R_L^3}-1\Bigr)\le5.25 .
\]
The last step is $R_L^{-3}\le4.5$. To see it, write \eqref{eq:RL} with $c=1-d_1^3R_L^{-3}$:
\begin{equation}\label{eq:Lam}
\frac1{R_L^3}=\Lambda(d_1),\qquad \Lambda(d)=\frac{3-3d+d^2}{(1-d)^2(1-d^2)+d^2} .
\end{equation}
Then $\Lambda\le4.5$ is equivalent to $1.5-6d+3.5d^2+9d^3-4.5d^4\ge0$ on $[0,1]$. The derivative of this polynomial increases there, so there is one minimum, near $d=0.402$, and its value is $0.12$.
Therefore $J/R^2\ge28.85-12.25-0.6907/0.353^3>16.6-15.8>0$.

\emph{(iv) $R_1\le R\le k/(4\varpi)$, $R\le R_0$.} If $R\le R_n$, then $J>0$ at both ends of $[R_1,R_n]$ for $k=k_c$, by (ii) and (iii). By concavity it is positive in between, and it increases with $k$. If $R>R_n$, then
$k\ge4\varpi R\ge k_c$, and (iii) and monotonicity in $k$ give $J>0$. Thus Lemma~\ref{lem:J} applies.

\emph{(v) $k/(4\varpi)<R\le R_0$.} The function $\bar k-y_\pi$ increases with $R$ and is positive at $R=k/(4\varpi)$ by (iv). Hence $a=\bar k-y_\pi>0$, and $G(a)>0$ by \eqref{eq:lowend} if $y_\pi>0$, and by $aG(a)=Q>0$ if $y_\pi=0$.

In (iv) and (v) $G$ is positive at both ends of $[\bar k-y_\pi,\bar k+y_\pi]$, hence on the whole interval. This proves Proposition~\ref{prop:outer}. \qed

\subsection{Near the retrograde orbit}\label{sec:twist}
By Lemma~\ref{lem:bregion}(c), $(\theta,u)$ are coordinates on $\{|u|<k\}$, and $\theta$ decreases along orbits. With $s=-\theta$ as time, orbits are the solutions of
\begin{equation}\label{eq:bflow}
\frac{du}{ds}=\Psi(u,s):=\frac{N}\Omega ,
\end{equation}
where the right side has period $\pi$ in $s$, because $\varphi=-2s$. Let $\delta=0.03\,k$ and $\tau_2=\tfrac15k$. The following proposition is proved in Section~\ref{sec:orbitB}.

\begin{proposition}\label{prop:orbitB}
Equation \eqref{eq:bflow} has a solution $u_B$ of period $\pi$ with $|u_B|\le\delta$. It satisfies $u_B(-s)=-\overline{u_B(s)}$.
\end{proposition}

Let $B\subset\mathcal L$ be the corresponding orbit. The number $0.03$ has to be larger than $|u_B|/k$, which numerically is at most $0.0157$, and small compared with $\tau_1/k$. Around $B$ we replace $W$ by
\[
W_g=\kappa z\,\bigl(u-u_B\bigr),\qquad\text{where } u_B \text{ is taken at } s=-\theta .
\]

\begin{lemma}[twist]\label{lem:twist}
Let $|u|\le\tau_2$, $u\ne u_B$. Put $a=\max(|u|,\delta)=tk$, so that $0.03\le t\le0.2$. Let $R_a$ be as in Lemma~\ref{lem:bregion}(d), $\alpha=\alpha(\kappa R_a)$, $\beta=\beta(\kappa R_a)$, $d=0.03$ and
\begin{gather*}
L_0=k(1-t)-\frac{4cR_a^2\alpha}k,\qquad \chi=\frac{R_a(1+t)}{L_0},\\
\Psi_0=\frac4{1-d}\Bigl(\frac d2+\frac{d^2}4+\frac{R_\delta d^2}{2k}+\frac{2cR_\delta^2\,\alpha(\kappa R_\delta)}{k^2}\Bigr).
\end{gather*}
If $L_0>2R_a$, then $X\arg W_g\ge S(t)\,k$ with
\begin{equation}\label{eq:S}
S(t)=\frac14-\frac{R_a}{2k}-\frac d4-\frac{R_at}k-\frac{t^2\chi}2-\frac{2cR_a\beta\chi}k-\frac{\Psi_0}4\Bigl(1+\frac{2R_at}{L_0}\Bigr).
\end{equation}
\end{lemma}
\begin{proof}
Let $v=u-u_B$ and $e=v/|v|$. Along the flow $u_B$ changes with speed $\Omega(u)\Psi(u_B)$, and $N(u_B)=\Omega(u_B)\Psi(u_B)$. Hence
\[
X\arg W_g=-\Omega(u)+\frac{\operatorname{Im}\bigl(\bar e\,[N(u)-N(u_B)]\bigr)}{|v|}-\operatorname{Im}\bigl(\bar e\,\Psi(u_B)\bigr)\frac{\Omega(u)-\Omega(u_B)}{|v|} .
\]
The terms $\tfrac{ik}2u$ and $-\tfrac14u^2$ of $N$ contribute $\tfrac k2-\tfrac14\operatorname{Im}(u+u_B)$. Together with $-\Omega(u)=-\tfrac14(k+2R-\operatorname{Im}u)$ this is
$\tfrac k4-\tfrac R2-\tfrac14\operatorname{Im}u_B$. The large term $\operatorname{Im}u$ cancels, and this is why the estimate works on a disk of fixed relative size.

The other terms are estimated by the mean value theorem on the segment from $u_B$ to $u$, with $\theta$ fixed. This segment lies in $\{|u|\le a\}$, because $|u_B|\le\delta\le a$, and therefore $R\le R_a$ on it. Let $\partial_e$ be the derivative in the direction $e$. From \eqref{eq:lev},
\[
L\,\partial_eR=R\Bigl(\operatorname{Im}e-\frac{\operatorname{Re}(\bar ue)}{\bar k}\Bigr),\qquad L=k-\operatorname{Im}u+\frac{k|u|^2}{2\bar k^2}+4c\,\partial_R\Bigl(\frac{Rh}{\bar k}\Bigr)\ge L_0
\]
by Lemma~\ref{lem:worst}(c). Hence $|\partial_eR|\le\chi$. It follows that $|\partial_e(R|u|^2/2\bar k)|\le R_at+\tfrac12t^2k\chi$ and $|\partial_e\mathcal H|\le2cR_a\beta\chi$. Moreover
$|\partial_e\Omega|=\tfrac14|2\partial_eR-\operatorname{Im}e|\le\tfrac14(1+2R_at/L_0)$, because $0<2R/L<1$. Finally, $|N(u_B)|$ is at most $k^2$ times the bracket in $\Psi_0$, and $\Omega(u_B)\ge\tfrac14k(1-d)$,
so $|\Psi(u_B)|\le\Psi_0k$.
\end{proof}

\medskip\noindent\textbf{Gluing.}\ {}
Let $\psi$ be a smooth function of $\ln|u|$ with $\psi=1$ for $|u|\le\tau_1$, $\psi=0$ for $|u|\ge\tau_2$ and $|\psi'|\le1.05/\ln2$. The interval has length $\ln(\tau_2/\tau_1)=\ln2$, and the factor $1.05$ leaves room for a smooth function.
Define
\begin{equation}\label{eq:Wstar}
W_*=W\Bigl(\frac{u-u_B}u\Bigr)^{\psi}\quad(\tau_1\le|u|\le\tau_2),\qquad W_*=W_g\quad(|u|\le\tau_1),\qquad W_*=W\quad\text{elsewhere},
\end{equation}
with the principal branch of the power. The function $W_*$ is smooth on $\mathcal L$ and odd, $W_*\circ\sigma=-W_*$. It vanishes exactly on $B$, and there $dW_*$ has rank two, since $(\theta,u)$ are coordinates. For $\tau_1\le|u|\le\tau_2$ the angle $f=\arg\frac{u-u_B}u$ satisfies $|f|\le\arcsin(\delta/\tau_1)=\arcsin0.3$, and
with $a=|u|$
\[
X\arg W_*=(1-\psi)\,X\arg W+\psi\,X\arg W_g+f\,X\psi ,\qquad |X\ln|u||=\Bigl|\operatorname{Re}\frac{Xu}u\Bigr|\le\frac a4+\Bigl|\operatorname{Re}\frac{\mathcal H}u\Bigr| .
\]
Put $\varepsilon_0=\tfrac{1.05}{\ln2}\arcsin0.3\approx0.4616$ and use $\bigl|\operatorname{Im}\tfrac{\mathcal H}u\bigr|+\varepsilon_0\bigl|\operatorname{Re}\tfrac{\mathcal H}u\bigr|\le\sqrt{1+\varepsilon_0^2}\,\bigl|\tfrac{\mathcal H}u\bigr|$. Then $X\arg W_*>0$ in this region if, for $0.1\le t\le0.2$, $a=tk$, $R=R_a$ and $\alpha=\alpha(\kappa R_a)$,
\begin{align}
G_1(t)&:=\frac14-\frac{R}{2k}-\frac{Rt}{2k}-\sqrt{1+\varepsilon_0^2}\,\frac{2cR^2\alpha}{tk^2}-\frac{\varepsilon_0t}4>0,\label{eq:G1}\\
G_2(t)&:=S(t)-\varepsilon_0\Bigl(\frac t4+\frac{2cR^2\alpha}{tk^2}\Bigr)>0.\label{eq:G2}
\end{align}

\medskip\noindent\textbf{Reduction to finitely many numbers.}\ {}
For fixed $t$ the number $\rho=R_ak^2$ solves
\begin{equation}\label{eq:rho}
\rho\Bigl(1-t+\frac{t^2k}{2\bar k}-\frac{4cR^2}{(1-r)k\bar k}\Bigr)=4,\qquad R=\frac\rho{k^2},\quad r=\kappa R .
\end{equation}
This is \eqref{eq:lev} at $u=ia$, $\varphi=\pi$, multiplied by $k$. Let $T(\rho)=T(\rho;k,c,\kappa)$ be the left side, for $0<\rho<k^2/\kappa$. There is no need to solve the equation, because an upper bound for $R_ak^2$ is enough and one bound serves for many parameters. This rests on three facts.
\begin{enumerate}
\item \emph{If the parameters belong to some $\mu\in(0,1)$ and $C>C_{L_1}(\mu)$, every $\rho^*$ with $T(\rho^*)\ge4$ satisfies $\rho^*\ge R_ak^2$.} Completing the square as for \eqref{eq:y} gives
\[
T(\rho)-4=\frac{kR}{2\bar k}\bigl((\bar k-a)^2-y_\pi(R)^2\bigr),\qquad a=tk .
\]
For $0<R<R_a$ we have $0<\bar k-a<y_\pi(R)$ by the proof of Lemma~\ref{lem:bregion}(d). Hence $T(\rho)<4$ for $0<\rho<R_ak^2$.
\item \emph{For fixed $\rho$ and $t$, $T$ increases with $k$ and decreases when $c$ or $\kappa$ increases.} This can be read off from the formula, since $R=\rho/k^2$ and $k/\bar k=(1+2\rho/k^3)^{-1}$. It holds for all positive $k,c,\kappa$ with $\kappa\rho<k^2$, whether or not they belong to a mass ratio and an energy.
\item \emph{Put $R=\rho^*/k^2$ in place of $R_a$ in \eqref{eq:S}, \eqref{eq:G1} and \eqref{eq:G2}, with a fixed $\rho^*$, and the same for $R_\delta$. Then every subtracted term is nonincreasing in $k$ and nondecreasing in $c$, $\kappa$ and $\rho^*$}, as long as $L_0>0$. For $L_0$ and $L_0-2R$ the opposite holds. Indeed, $L_0$ is $k(1-t)$ minus the product $4\,c\,R^2\,\alpha(\kappa R)\,k^{-1}$, and the subtracted terms are sums of products of the nonnegative factors $c$, $R$, $\alpha(\kappa R)$, $\beta(\kappa R)$, $k^{-1}$, $L_0^{-1}$ and constants that depend on $t$ only.
With $R=\rho^*/k^2$, each of these factors has the same monotonicity.
\end{enumerate}
Now let $c_-<c_+$. We evaluate $T$ at the \emph{corner} $c=c_+$, $\kappa=(1-c_-)^{1/3}$, $k=4+0.56c_-$, and take a number $\rho^*<k^2/\kappa$ with $T(\rho^*)\ge4$ there. For every $\mu$ with $c=1-\mu\in[c_-,c_+]$ and every $C>C_{L_1}(\mu)$, $c$ and $\kappa$ are at most as large as at the corner, and $k$ is larger, by Lemma~\ref{lem:bregion}(e).
Therefore $T(\rho^*)\ge4$ at these parameters by (2), and $R_ak^2\le\rho^*$ by (1). By (3), the values of $S$, $G_1$, $G_2$ and $L_0-2R$ computed at the corner with $R=\rho^*/k^2$ are lower bounds for the true values. \emph{All larger values of $k$ are included.}
The corner itself does not belong to a mass ratio, because $c_++(1-c_-)>1$. It is only a place where explicit formulas are evaluated, and Lemma~\ref{lem:bregion} is not applied there.

\begin{lemma}[Table~\ref{tab:glue}, interval arithmetic]\label{lem:tabone}
For all $\mu\in(0,1)$ and $C>C_{L_1}$ we have $G_1,G_2\ge0.025$ for $0.1\le t\le0.2$, and $L_0>2R_a$ and $S(t)\ge0.096$ for $0.03\le t\le0.2$.
\end{lemma}
This is a table of $200$ entries: $20$ intervals of $c$ and $10$ cells of $t\in[0.1,0.2]$. For an entry one needs a number $\rho^*$ and the explicit formulas above. The program proves all entries in interval arithmetic, and Appendix~\ref{app:tables} works one out by hand. For $t<0.1$ no new computation is needed, as $S(t)$ and $L_0-2R_a$ decrease with $t$. Together with Proposition~\ref{prop:orbitB} this proves the following.

\begin{proposition}\label{prop:angle}
$X\arg W_*>0$ on $\mathcal L\setminus B$, and $X\arg W_*\ge0.096\,k$ where $0<|u-u_B|$ and $|u|\le\tau_1$.
\end{proposition}

\subsection{The orbit}\label{sec:orbitB}
We now prove Proposition~\ref{prop:orbitB}. For a function $f=\sum_jf_je^{2ijs}$ of period $\pi$ let $\|f\|=\sum|f_j|$, which is an algebra norm. Put
\[
R_B=\frac4{k^2},\quad k_B=k+2R_B,\quad \Omega_0=\frac{k_B}4,\quad \nu=\frac k{2\Omega_0}=\frac2{1+8/k^3}<2 ,
\]
and write $R=R_B+f$. For $c=0$ the solution is $u=0$, $f=0$.

\medskip\noindent\textbf{The equations.}\ {}
Equations \eqref{eq:lev} and \eqref{eq:bflow} are equivalent to
\begin{align}
f&=-\frac{R_B+f}k\Bigl(-\operatorname{Im}u+\frac{|u|^2}{2\bar k}+\frac{4ch}{\bar k}\Bigr),\label{eq:fixf}\\
\frac{du}{ds}-i\nu u&=g:=\frac1\Omega\Bigl(-\frac{|u|^2}4-\frac{i(2-\nu)}4u\operatorname{Im}u-\frac{i\nu}2uf+\frac{R|u|^2}{2\bar k}-\mathcal H\Bigr),\quad \Omega=\Omega_0+\frac{2f-\operatorname{Im}u}4 .\label{eq:fixu}
\end{align}
For the second one subtract $i\nu\Omega u$ from $N$ and use $\nu\Omega_0=\tfrac k2$ and $u^2=|u|^2+2iu\operatorname{Im}u$. In Fourier coefficients \eqref{eq:fixu} is
\begin{equation}\label{eq:modes}
u_j=\frac{g_j}{i(2j-\nu)} .
\end{equation}
The divisors are harmless except for $j=1$, where $2-\nu\approx16/k^3$. This near resonance, which reflects the fact that in the Kepler problem all orbits close, is the reason why existence is not obvious for moderate $k$.
In $g$ the tide enters through \eqref{eq:Hn} with $e^{i\varphi}=e^{-2is}$, so the coefficients are known explicitly. To first order the quadratic part of the tide does not act on the mode $j=1$, whereas the cubic part does, with the factor $\kappa$.

\medskip\noindent\textbf{Majorants.}\ {}
For nonnegative sequences $\mathbf a=(\mathbf a_j)$, $\mathbf f=(\mathbf f_j)$ let $\mathcal B(\mathbf a,\mathbf f)$ be the set of pairs $(u,f)$ with $|u_j|\le\mathbf a_j$, $|f_j|\le\mathbf f_j$, all $u_j$ purely imaginary, all $f_j$ real and $f_{-j}=f_j$. If both sequences are summable, this set is convex and compact in the norm $\|\cdot\|$.
On the right sides of \eqref{eq:fixf} and \eqref{eq:modes} replace every function by its sequence of bounds, every product by a convolution, every minus sign by a plus sign, $1/\bar k=1/(k_B+2f)$ and $1/\Omega$ by their geometric series, and $1/(2j-\nu)$ by its absolute value. This defines a monotone map $\mathcal M:(\mathbf a,\mathbf f)\mapsto(\mathbf a',\mathbf f')$ such that the right
sides of \eqref{eq:fixf}, \eqref{eq:modes} map $\mathcal B(\mathbf a,\mathbf f)$ continuously into $\mathcal B(\mathbf a',\mathbf f')$. The conditions on real and imaginary parts are preserved because $h$ is even in $\varphi$.

\begin{lemma}\label{lem:maj}
Let a \emph{box} be given by bounds for finitely many of the numbers $\mathbf a_j$, $\mathbf f_j$ and one bound each for the sums of the others. Suppose that $\mathcal M$ is defined on the box and maps it into itself, and that the box gives $\|\mathbf a\|\le\delta$, $\|\mathbf f\|<R_B$ and $R_B+\|\mathbf f\|<R_L$. Then
Proposition~\ref{prop:orbitB} holds at this $(\kappa,k)$.
\end{lemma}
\begin{proof}
The iterates $\mathcal M^n(0,0)$ increase and stay in the box. Their limit $(\mathbf a,\mathbf f)$ lies in the box, so it is summable, and by monotone convergence it is a fixed point of $\mathcal M$. Therefore $\mathcal B(\mathbf a,\mathbf f)$ is compact, convex and mapped into itself, and Schauder's theorem gives a solution $(u_B,f)$ of \eqref{eq:fixf} and \eqref{eq:fixu}. As
$0<R<R_L$, its points lie on $\mathcal L$ by Lemma~\ref{lem:bregion}(a). As all $u_j$ are imaginary, $u_B(-s)=-\overline{u_B(s)}$.
\end{proof}

\begin{lemma}[$k\ge10$, by hand]\label{lem:khigh}
If $k\ge10$, the box $\|\mathbf a\|\le130/k^4$, $\|\mathbf f\|\le f_0:=1.01\,R_B\bigl(130k^{-4}+4.3R_B^2k^{-1}\bigr)/k$ satisfies the hypotheses of Lemma~\ref{lem:maj}.
\end{lemma}
\begin{proof}
Let $H=130/k^4\le0.0013\,k$. For $k\ge10$ we have $R_B\le0.04$, $f_0\le0.0014R_B$, $\Omega\ge0.998\,\Omega_0\ge0.2495\,k$, and
\[
N_0:=\frac1{2-\nu}\le0.0631\,k^3,\qquad \frac1\nu,\ \frac1{4-\nu}\le0.51 ,\qquad \frac1{|2j-\nu|}\le N_0\ \text{ for all }j .
\]
All estimates are valid for the majorants, since the bounds in Lemma~\ref{lem:worst} come from sums of absolute values of coefficients. In this proof $R$ stands for $R_B+f_0$. The three terms in \eqref{eq:fixf} are at most $H$, $0.51H^2/k$ and, by Lemma~\ref{lem:worst}(b), $4R^2/((1-r)k)\le4.3R^2/k$, since $r\le R\le0.041$. Hence the bound for $\|\mathbf f'\|$ is $\tfrac Rk\bigl(H+0.51\tfrac{H^2}k+4.3\tfrac{R^2}k\bigr)\le f_0$; the factor $1.01$ in $f_0$ pays for the second term and for $R$ in place of $R_B$. In \eqref{eq:modes} the terms of $g$ contribute to $\|\mathbf a'\|$ at most the following.

\emph{Quadratic tide $\mathcal H_2$ at $R_B$, divided by $\Omega_0$.} By \eqref{eq:Hn} its modes are $j=0,-2,2$, with coefficients at most $\tfrac34,\tfrac38,\tfrac{15}8$ times $2cR_B^2$, which gives
\[
\frac{2cR_B^2}{\Omega_0}\Bigl(\frac{3/4}{\nu}+\frac{3/8}{4+\nu}+\frac{15/8}{4-\nu}\Bigr)\le\frac{177}{k^5}\le\frac{17.7}{k^4}.
\]
Indeed $R_B^2/\Omega_0\le64/k^5$, and the bracket is at most $0.378+0.063+0.9375<1.379$, since $\tfrac1\nu\le0.504$ and $\tfrac1{4-\nu}<\tfrac12$.

\emph{Higher parts of the tide at $R_B$, divided by $\Omega_0$.} Here we allow the small divisor in all modes. As $c\kappa=(1-\kappa^3)\kappa\le0.4725$, the bound is
$N_0\tfrac{2c\kappa R_B^3}{\Omega_0}\sum_{n\ge3}(n+1)R_B^{n-3}\le65/k^4$. Here $\tfrac{N_0}{\Omega_0}=\tfrac{k^2}4$ and $R_B^3=64/k^6$, and the sum is $(4-3R_B)/(1-R_B)^2\le4.22$, so that the bound is $2\cdot0.4725\cdot16\cdot4.22/k^4$.

\emph{Terms quadratic in $(u,f)$:} $\tfrac{N_0}\Omega\bigl(\tfrac{H^2}4+\tfrac{2-\nu}4H^2+Hf_0+\tfrac{RH^2}{2k-4f_0}\bigr)\le12/k^4$. At $k=10$ the four terms, multiplied by $k^4$, are at most $10.6$, $0.2$, $0.2$ and $0.1$.

\emph{Change of $1/\Omega$:} $N_0\cdot2R_B^2\cdot3.2\cdot\tfrac{2f_0+H}{4\Omega\Omega_0}\le4/k^4$. At $k=10$ this is $25\cdot0.01024\cdot\tfrac{0.01312}{4\cdot2.495}\le3.4/k^4$. Here $2R_B^2\cdot3.2$ bounds $\mathcal H$ at $R_B$, because $\alpha(0.04)<3.2$.

\emph{Change of $\mathcal H$ with $R$:} $N_0\cdot2cR\,\beta(\kappa R)\cdot1.02f_0/\Omega\le8/k^4$, by Lemma~\ref{lem:worst}(c). At $k=10$ this is $25.1\cdot0.0802\cdot6.52\cdot1.02\cdot5.6\cdot10^{-5}\le7.5/k^4$. There the derivative of $\ell=k/(k+2R)$ enters with the opposite sign. With absolute values the change of $\ell$ adds at most $4cR^2f_0/((1-r)k)$ to the change of $\mathcal H$, less than two per cent of the main term; this is the factor $1.02$.

The sum is at most $107/k^4<H$. The numbers have to be checked only at $k=10$, because the five bounds, multiplied by $k^4$, do not increase with $k$. For the first one this is clear from $177/k^5$. For the others use $N_0/\Omega_0=k^2/4$, $1/\Omega_0\le4/k$, $R_B=4k^{-2}$, $H=130k^{-4}$, and that $\Omega_0/\Omega$, $2-\nu$ and $f_0k^7$ decrease. Multiplied by $k^4$, they are then
$k^0$, $k^{-2}$, $k^{-3}$ and $k^{-3}$ times factors that do not increase. Finally $R_B+f_0<0.05<R_L$, since $R_L^{-3}\le4.5$ by \eqref{eq:Lam}.
\end{proof}

\begin{lemma}[interval arithmetic, Appendix~\ref{app:tables}]\label{lem:tabtwo}
For every $\mu\in(0,1)$ and every $C>C_{L_1}$ with $k\le10$ there is a box that satisfies the hypotheses of Lemma~\ref{lem:maj}.
\end{lemma}

The program covers these parameters with $6603$ boxes. The largest value of $\|\mathbf a\|/k$ is $0.0283$, against the allowed $0.03$. Proposition~\ref{prop:orbitB} follows from Lemmas~\ref{lem:khigh} and~\ref{lem:tabtwo}.

\subsection{From the angle to the open book}\label{sec:openbook}
It remains to prove Theorem~\ref{thm:section}. On $B$ we have $|u|\le\delta$, so that $z\ne0$ and $\Omega>0$, and $\arg z$ decreases strictly. As $u_B$ and $R$ have period $\pi$ in $s=-\theta$, $B$ closes when $\arg z$ has changed by $-2\pi$, and it is invariant under $\sigma:\theta\mapsto\theta+\pi$. In the
coordinates \eqref{eq:uvar} the reflection $\mathcal R$ is $(\varphi,u)\mapsto(-\varphi,-\bar u)$, so $\mathcal R(B)=B$ by the symmetry of $u_B$.

\medskip\noindent\textbf{The surface $\mathcal L$.}\ {}
Lemma~\ref{lem:star}, whose proof uses \cite[Prop.~5.1]{AFvKP2012}, says that $\mathcal L$ is a smooth hypersurface diffeomorphic to $S^3$. Theorem~\ref{thm:section} does not depend on this, because the same follows from Lemma~\ref{lem:bregion}(a). Let $v=w-2i|z|^2z$, the velocity of $z$ under the flow of $K$. Then \eqref{eq:K} reads
\[
K=\tfrac12|v|^2+4\mu\,U ,
\]
where $U$ is a smooth function of $z$ alone, with $U=-1$ at $z=0$. At a point of $\mathcal L$ with $dK=0$ we would have $v=0$, hence $U=0$ and $dU=0$. This is impossible, since $U$ has a simple zero on the boundary of the star-shaped region under $\mathcal L$. Hence $\mathcal L$ is a smooth compact hypersurface, and the map in the next proof identifies it with $S^3$.

\begin{lemma}\label{lem:unknot}
$B$ is unknotted in $\mathcal L$.
\end{lemma}
\begin{proof}
For $z\ne0$ we have $v=\kappa z(u-i\bar k)$, and $|v|^2=-8\mu\,U(R,\varphi)$ by \eqref{eq:y}. By Lemma~\ref{lem:bregion}(a),
\[
(z,v)\longmapsto\Bigl(\sqrt{R/R_0(\varphi)}\,e^{i\theta},\ \sqrt{1-R/R_0(\varphi)}\,\frac v{|v|}\Bigr)
\]
is a homeomorphism from $\mathcal L$ to the unit sphere of $\mathbb{C}^2$. It takes $\sigma$ to the antipodal map, and it is a diffeomorphism where $z\ne0$, because $U$ has a simple zero at $R_0(\varphi)$. The image of $B$ is a graph over $\theta$, and its first component is never $0$. Multiply the second component by $1-\tau$, $0\le\tau\le1$, and
change the modulus of the first one accordingly. This is an isotopy through graphs over $\theta$, that is, through embedded curves that avoid $z=0$, from $B$ to the circle $\{(e^{i\theta},0)\}$.
\end{proof}

\begin{proof}[Proof of Theorem~\ref{thm:section}]
Let $M_B$ be the compact manifold obtained from $\mathcal L$ by blowing up $B$: each point of $B$ is replaced by the circle of normal directions. The field $X$ extends smoothly to $M_B$ and is tangent to the boundary torus, where it is given by the linearised flow. Since $W_*$ is smooth and $dW_*$ has rank two on the normal bundle of $B$,
$\vartheta:=\arg W_*$ extends to a smooth map $\vartheta:M_B\to\mathbb{R}/2\pi\mathbb{Z}$. By Proposition~\ref{prop:angle}, $X\vartheta>0$ on all of $M_B$; on the boundary this follows from the uniform bound near $B$. By compactness $X\vartheta\ge\epsilon>0$.

Hence $\vartheta$ is a submersion, also when restricted to the boundary, and by Ehresmann's theorem it is a fibration. Its fibres $F_\alpha=\vartheta^{-1}(\alpha)$ are compact surfaces with nonempty boundary, transverse to $X$. Every orbit in $M_B$ meets every $F_\alpha$ again after a time of at most $2\pi/\epsilon$, in both directions. By Lemma~\ref{lem:unknot}
$\pi_1(M_B)\cong\mathbb{Z}$, generated by a small meridian circle around $B$. On this circle $\vartheta$ has degree one, because $W_*$ vanishes to first order. Therefore $\vartheta_*:\pi_1(M_B)\to\pi_1(S^1)$ is an isomorphism, and the exact sequence
\[
0=\pi_2(S^1)\to\pi_1(F_\alpha)\to\pi_1(M_B)\to\pi_1(S^1)\to\pi_0(F_\alpha)\to0
\]
shows that $F_\alpha$ is connected and simply connected. A compact connected simply connected surface with nonempty boundary is a disk.

Let $D_\alpha$ be the image of $F_\alpha$ in $\mathcal L$. Its interior is $\{\vartheta=\alpha\}\subset\mathcal L\setminus B$. At each point of $B$ the function $\vartheta$ is strictly monotone in the normal angle and changes by $2\pi$ once around. Hence $\partial F_\alpha$ contains exactly one normal direction at each point of $B$, and since $W_*$ is a
smooth normal coordinate, $D_\alpha$ is a smoothly embedded closed disk with boundary $B$. This proves (1) and (2). As $W_*\circ\sigma=-W_*$, we have $\vartheta\circ\sigma=\vartheta+\pi$, which is (3).
\end{proof}

\subsection{The return map}\label{sec:return}
In this and the next subsection Theorem~\ref{thm:main} is used for Corollaries~\ref{cor:return} and~\ref{cor:symmetric}(2). Its proof in Section~\ref{sec:stable} does not use these two subsections.
Let $D$ be one of the pages, $\mathring D$ its interior, and $\lambda$ the contact form of Lemma~\ref{lem:star}.

\begin{figure}[!ht]
\centering
\includegraphics[width=0.5\textwidth]{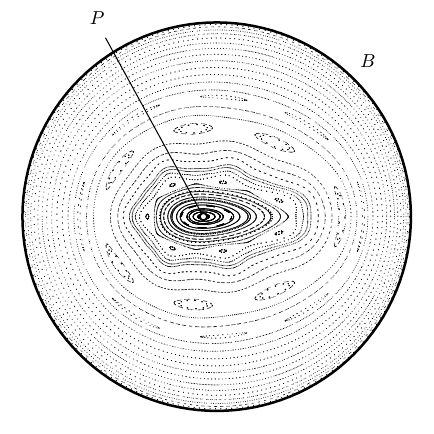}
\caption{The map $g$ of Proposition~\ref{prop:return}(3) on the page $\arg W_*=\tfrac\pi2$, for the values of Figure~\ref{fig:region}: $400$ iterates of each of $44$ points on the line of symmetry. The coordinate on the page is $(w-i\kappa kz)/i$, divided by $(|w-i\kappa kz|^2+|w+i\kappa kz|^2)^{1/2}$. The boundary circle is $B$, and the fixed point in the middle is the orbit $P$.}\label{fig:section}
\end{figure}

\begin{proposition}\label{prop:return}
\begin{enumerate}
\item The first return map $\phi:\mathring D\to\mathring D$ is a diffeomorphism. It preserves the area form $d\lambda|_{\mathring D}$, whose total area is the Reeb period of $B$. In particular the area is finite.
\item The closed orbits on $\mathcal L$ other than $B$ correspond to the periodic orbits of $\phi$. Each of them is linked with $B$: for a suitable orientation of $B$, the linking number is the period of the periodic orbit of $\phi$, so it is at least $1$.
\item $\phi=g\circ g$, where $g$ is an area-preserving diffeomorphism of $\mathring D$, and the generalised periodic orbits other than $B/\sigma$ correspond to the periodic orbits of $g$.
\end{enumerate}
\end{proposition}
\begin{proof}
(1) By Theorem~\ref{thm:section}, $\phi$ is defined on $\mathring D$ and has an inverse, given by the backward flow. Both are smooth by transversality. The restriction of $d\lambda$ to $\mathring D$ is an area form, since the kernel of $d\lambda$ on $\mathcal L$ is spanned by $X$. The flow preserves $d\lambda$ on $\mathcal L$, and since $X$ is in the kernel, the dependence of the return time on the point does not matter.
By Stokes' theorem the area is $\bigl|\int_B\lambda\bigr|$. (2) Every orbit other than $B$ meets $\mathring D$. It crosses $\mathring D$ always in the same direction, and $D$ is a disk with boundary $B$. Hence the linking number of a closed orbit with $B$ is the number of its points on $\mathring D$, which is the period. (3) Let $D=D_\alpha$ and let $\phi':\mathring D_\alpha\to\mathring D_{\alpha+\pi}$ be the first hitting map. Put
$g=\sigma\circ\phi'$. The flow commutes with $\sigma$, which preserves $\lambda$, and therefore $g^2=\phi$. The image of $\mathring D$ in $M$ is an embedded disk that meets every orbit other than $B/\sigma$, and $g$ is its first return map.
\end{proof}
Figure~\ref{fig:section} shows orbits of $g$ for one pair $(\mu,C)$. The contact condition is used here only to call $\bigl|\int_B\lambda\bigr|$ a period. Apart from that we need that $d\lambda$ is the symplectic form and that $\sigma^*\lambda=\lambda$.

\begin{proof}[Proof of Corollary~\ref{cor:return}]
The map and its area are treated in Proposition~\ref{prop:return}. By Theorem~\ref{thm:main} there are infinitely many closed orbits on $M$, hence on $\mathcal L$. Different closed orbits other than the binding give disjoint periodic orbits of $g$ and of $\phi$. Hence both maps have infinitely many periodic points.
\end{proof}

By a theorem of Cristofaro-Gardiner, Hryniewicz, Hutchings and Liu \cite[Thm.~1.1, Cor.~1.3]{CGHHL2026} the Reeb flow on $\mathcal L$ has either two or infinitely many simple closed orbits. The surface of section gives this alternative too.

\begin{proposition}\label{prop:franks}
Theorem~\ref{thm:section} and Franks' theorem \cite[Thm.~4.4]{Franks1996} imply that $\mathcal L$ carries either exactly two or infinitely many simple closed orbits.
\end{proposition}
\begin{proof}
The map $\phi$ is an orientation-preserving homeomorphism of an open disk and preserves a finite measure that is positive on open sets. Hence no open set is wandering, and by Brouwer's plane translation theorem $\phi$ has a fixed point $p$. If $p$ is the only periodic point, then $\mathcal L$ has exactly two simple closed orbits, $B$ and the one through $p$. Suppose that there is another periodic point.
The restriction of $\phi$ to $\mathcal A:=\mathring D\setminus\{p\}$ is a diffeomorphism of an open annulus. It fixes both ends: punctured neighbourhoods of $p$ go to punctured neighbourhoods of $p$, so the other end is fixed too. It is isotopic to the identity: identify $\mathring D$ with $\mathbb{R}^2$ and $p$ with $0$; then
$x\mapsto\tau^{-1}\phi(\tau x)$, $0<\tau\le1$, is an isotopy that fixes $0$, from $\phi$ to the linear map $d\phi(0)$ in the limit $\tau\to0$. As $\phi$ preserves an area form, $\det d\phi(0)>0$, and the linear maps with positive determinant form a connected group.

Franks' theorem is stated for a finite measure on the annulus that is homeomorphic to Lebesgue measure on $S^1\times(0,1)$. Here this is elementary. Let $(x,y)\in\mathbb{R}/\mathbb{Z}\times(0,1)$ be coordinates on $\mathcal A$, $d\lambda=f\,dx\,dy$ with $f>0$, $m(y)=\int_0^1f(x,y)\,dx$, and let $A=\int_0^1m\,dy<\infty$ be the total area. The diffeomorphism
\[
(x,y)\longmapsto\Bigl(\frac1{m(y)}\int_0^xf(s,y)\,ds,\ \frac1A\int_0^ym(s)\,ds\Bigr)
\]
of $\mathbb{R}/\mathbb{Z}\times(0,1)$ has the Jacobian $f/A$, so it carries $d\lambda$ to $A$ times Lebesgue measure. Franks' theorem says that a homeomorphism of the open annulus that preserves such a measure and has one periodic point has infinitely many. Therefore
$\phi$ has infinitely many periodic points. They do not lie on finitely many orbits, because a closed orbit meets $\mathring D$ in finitely many points.
\end{proof}

Franks' theorem was first stated in \cite{Franks1992}, but by \cite[p.~18]{Franks1996} the proof given there has a gap for the open annulus,
which is our case, and the proof in \cite{Franks1996} closes it.

\subsection{Symmetric orbits}\label{sec:symmetric}
We prove Corollary~\ref{cor:symmetric}. The reflection $\mathcal R(z,w)=(\bar z,-\bar w)$ commutes with $\sigma$ and reverses the flow, and $\mathcal R^*\lambda=-\lambda$. A closed orbit on $M$ is called \emph{symmetric} if the map induced by $\mathcal R$ takes it to itself. For the satellite this is the reflection in the axis of the primaries together with the reversal of time.

\begin{lemma}\label{lem:pagesym}
$\mathcal R(D_\alpha)=D_{\pi-\alpha}$. In particular $\mathcal R$ maps $D:=D_{\pi/2}$ to itself.
\end{lemma}
\begin{proof}
We show that $W_*\circ\mathcal R=-\overline{W_*}$. For $W=w+i\kappa kz$ this is immediate. In the coordinates $(\theta,u)$ the reflection is $(\theta,u)\mapsto(-\theta,-\bar u)$, and by Proposition~\ref{prop:orbitB} it takes $u-u_B$ to $-\overline{(u-u_B)}$. Hence $W_g\circ\mathcal R=\kappa\bar z\cdot\bigl(-\overline{(u-u_B)}\bigr)=-\overline{W_g}$. Where the two functions are joined, $\mathcal R$ takes $(u-u_B)/u$ to its complex conjugate. The exponent $\psi$ in \eqref{eq:Wstar} depends only on $|u|$, and the principal branch of the power commutes with conjugation, so the claim holds there too.
\end{proof}

Let $\mathring D$ be the interior of $D=D_{\pi/2}$, $A$ its area with respect to $d\lambda$, and $\rho:=\mathcal R|_{\mathring D}$. Let $g=\sigma\circ\phi'$ be the map of Proposition~\ref{prop:return}(3), where $\phi':\mathring D\to\mathring D_{3\pi/2}$ is the first hitting map. The map $\rho$ is an involution that takes $d\lambda$ to $-d\lambda$. Since $\mathcal R$ reverses the flow and maps $D_{3\pi/2}$ to itself, $\mathcal R\circ\phi'\circ\rho$ is the first hitting map from $\mathring D$ to $\mathring D_{3\pi/2}$ along the backward flow, and $\sigma$ composed with it is $g^{-1}$. Thus
\begin{equation}\label{eq:rev}
\rho\circ g\circ\rho=g^{-1},\qquad (\rho\circ g^m)^2=\mathrm{id}\quad(m\in\mathbb{Z}).
\end{equation}
By a theorem of Brouwer \cite{Brouwer1919} an involution of the plane that reverses the orientation is conjugate to the reflection in a line (extend it to the sphere by a fixed point at infinity). We apply this to $\rho$ and $\rho\circ g$ on $\mathring D\cong\mathbb{R}^2$. Their fixed point sets are therefore closed subsets homeomorphic to a line. Each of them divides $\mathring D$ into two components, which the involution exchanges. As the involutions are smooth, the lines are smooth curves and have area zero. Both involutions preserve the measure $|d\lambda|$, so each component has area $A/2$.

\begin{proof}[Proof of Corollary~\ref{cor:symmetric}(1)]
Let $\Lambda$ and $\Lambda_1$ be the fixed point sets of $\rho$ and $\rho\circ g$. Suppose that they are disjoint. Then $\Lambda_1$ lies in one component $V$ of $\mathring D\setminus\Lambda$, and one of the two components of $\mathring D\setminus\Lambda_1$, say $V_1$, does not meet the connected set $\Lambda$. Points of $V_1$ near $\Lambda_1$ lie in $V$, so $V_1\subset V$. The other component of $\mathring D\setminus\Lambda_1$ contains a nonempty open subset of $V$ near $\Lambda_1$. Hence the area of $V_1$ is less than that of $V$, although both are equal to $A/2$. This contradiction shows that there is a point $p\in\Lambda\cap\Lambda_1$, and $g(p)=\rho(\rho(g(p)))=\rho(p)=p$.

Let $P$ be the orbit on $M$ through $p$. It is closed and crosses every page of $M$ exactly once, because the orbit $\tilde P$ through $p$ on $\mathcal L$ arrives at $\sigma(p)$ when $\vartheta$ has increased by $\pi$. Since $\mathcal R(p)=p$, it is symmetric. The closed orbit $\tilde P$ meets every $D_\alpha$ exactly once, so it is a section of the fibration $\vartheta:\mathcal L\setminus B\to\mathbb{R}/2\pi\mathbb{Z}$, whose fibres are open disks. Any two sections of this fibration are isotopic, and a small meridian circle around $B$ is another one. By Lemma~\ref{lem:unknot} $B$ is unknotted, so $\tilde P$ and $B$ form a Hopf link.
\end{proof}

\begin{remark}[the direct orbit]\label{rem:direct}
Let $\tau_P$ be the period of $\tilde P$, with $\tilde P(0)=p$. Then $\mathcal R\tilde P(\tau)=\tilde P(-\tau)$ and $\sigma\tilde P(\tau)=\tilde P(\tau+\tau_P/2)$. Hence $\mathcal R$ fixes $\tilde P(0)$ and $\sigma\mathcal R$ fixes $\tilde P(\tau_P/4)$. At the first point $z$ is real and $w$ imaginary, at the second $z$ is imaginary and $w$ real. The satellite on $P$ is therefore on the axis of the primaries at these two times, first at a point $q\ge0$ and then at a point $q\le0$. If $q\ne0$, it crosses the axis there at a right angle or is at rest; if $q=0$, it collides with the primary. The direct circular orbit in Kepler's problem has this symmetry.

Birkhoff calls an orbit that makes one positive circuit of the retrograde orbit a direct periodic orbit of simple type \cite[\S19, p.~327]{Birkhoff1915}. For our open book this means that it crosses each page once. He deduced such an orbit from the disk by Brouwer's fixed point theorem, and expected that both exist as long as the curve of zero velocity has a closed oval around the primary \cite[p.~328]{Birkhoff1915}. Theorem~\ref{thm:birkhoff} and Corollary~\ref{cor:symmetric}(1) confirm this. The name is topological: we do not claim that $P$ goes around the primary once in the plane, that it avoids collision, or that it is the only orbit of this kind.
\end{remark}

The second part follows from work of Kang, who proved that a reversible area-preserving map of the disk has either precisely one symmetric fixed point and no other periodic point, or infinitely many symmetric periodic points \cite[Cor.~1.2]{Kang2018}, and pointed out what this means for the restricted problem: where an invariant disk-like surface of section is known, there are two or infinitely many symmetric orbits. Frauenfelder and Kang \cite[Thms.~2.3 and~2.5]{FrauenfelderKang2023} state this for all dynamically convex star-shaped hypersurfaces with such a symmetry, for which they construct an invariant disk. Kim \cite[Thms.~2.1 and~2.6]{Kim2022} carried this out for $\mu$ near $0$, depending on $C$, and for Hill's problem at sufficiently low energies, for symmetric orbits that cross the axis at right angles once on each side of the primary; the symmetric fixed point behind part (1) appears in his introduction too. The half-return map, which is our $g$, is also considered there. See also Liu, Wang and Yan \cite[Thm.~2]{LiuWangYan2022} for the annulus. What we add is the surface of section and the infinitely many orbits for every $(\mu,C)$. We give a short proof, which follows Kang's idea and shows in addition that infinitely many periodic points lie on the line $\Lambda$.

\begin{proposition}\label{prop:kang}
If $g$ has a periodic point other than $p$, then infinitely many periodic points of $g$ lie on $\Lambda$.
\end{proposition}
\begin{proof}
Suppose that the set of periodic points of $g$ on $\Lambda$ is finite. It contains $p$. Let $x$ be the last of these points along the line $\Lambda$ in one of its directions. Then $\Lambda\setminus\{x\}$ consists of two open half-lines $\Lambda^+$ and $\Lambda^-$, and $\Lambda^+$ contains no periodic point. Let $y\ne x$ be another periodic point of $g$ (take $y=p$ if $x\ne p$, otherwise the given point), and let $f=g^N$, where $N$ is a common period of $x$ and $y$. We first note that
\begin{equation}\label{eq:rays}
f^m(\Lambda^+)\cap\Lambda=\emptyset\qquad(m\ne0).
\end{equation}
Indeed, if $s\in\Lambda^+$ and $f^m(s)\in\Lambda$, then $f^m(s)=\rho(f^m(s))=f^{-m}(\rho(s))=f^{-m}(s)$ by \eqref{eq:rev}. Thus $f^{2m}(s)=s$, and $s$ would be a periodic point.

The set $\mathring D\setminus\{x\}$ is an open annulus, and $\Lambda^+$, $\Lambda^-$ are closed subsets of it that join its two ends. Its universal cover is homeomorphic to $\mathbb{R}\times(0,1)$; let $\beta$ be the generator of the deck group that moves points to the right. For two disjoint lifts $\ell,\ell'$ of lines joining the ends we write $\ell<\ell'$ if $\ell$ lies to the left of $\ell'$. The lifts of $\Lambda^\pm$ can be numbered so that $\Lambda^+_0<\Lambda^-_0<\Lambda^+_1<\Lambda^-_1<\cdots$ with $\Lambda^\pm_n=\beta^n\Lambda^\pm_0$. The strip $\Omega$ between $\Lambda^+_0$ and $\Lambda^-_0$ is mapped bijectively to one component of $\mathring D\setminus\Lambda$ and has area $A/2$.

By the choice of $x$, $y\notin\Lambda^+$. If $y\notin\Lambda$, we may replace $y$ by $\rho(y)$, which is also fixed by $f$, since $f(\rho(y))=\rho(f^{-1}(y))=\rho(y)$. We can therefore assume that $y$ lies in the image of $\Omega$ or on $\Lambda^-$. Then $y$ has a lift $y_0\in\Omega\cup\Lambda^-_0$, and $y_{-1}:=\beta^{-1}(y_0)$ lies to the left of $\Lambda^+_0$. As $f$ preserves the orientation and fixes the two ends of the annulus, it has a lift $\tilde f$ with $\tilde f(y_0)=y_0$, which commutes with $\beta$ and preserves the order $<$. Then also $\tilde f(y_{-1})=y_{-1}$. Hence for every $m$ the line $\tilde f^m(\Lambda^+_0)$ has $y_0$ on its right and $y_{-1}$ on its left. For $m\ne0$ it is disjoint from $\Lambda^+_0$ and $\Lambda^-_0$ by \eqref{eq:rays}. It cannot lie to the right of $\Lambda^-_0$: then the connected set formed by $\Lambda^-_0$ and all points to its left would not meet it, although this set contains $y_0$ and $y_{-1}$, which lie on different sides. It therefore lies to the left of $\Lambda^+_0$ or in $\Omega$.

If $\tilde f(\Lambda^+_0)<\Lambda^+_0$, we replace $f$ and $\tilde f$ by their inverses. Hence we may assume $\Lambda^+_0<\tilde f(\Lambda^+_0)$, and then
\[
\Lambda^+_0<\tilde f(\Lambda^+_0)<\tilde f^2(\Lambda^+_0)<\cdots<\Lambda^-_0 .
\]
The regions between consecutive lines are disjoint subsets of $\Omega$. Each is the image of the first one under a power of $\tilde f$, so all have the same positive area. This is impossible, because $\Omega$ has finite area.
\end{proof}

\begin{proof}[Proof of Corollary~\ref{cor:symmetric}(2)]
By Theorem~\ref{thm:main} there are infinitely many closed orbits on $M$, and by Proposition~\ref{prop:return}(3) all but one of them correspond to periodic orbits of $g$. Hence Proposition~\ref{prop:kang} applies. A closed orbit on $M$ meets the image of $\mathring D$ in finitely many points, so infinitely many closed orbits on $M$ pass through points of $\Lambda$. Such a point is fixed by $\mathcal R$, and therefore the orbit through it is symmetric.
\end{proof}

For a small mass of the other body Birkhoff found infinitely many symmetric orbits with the corresponding involutions of the annulus between the retrograde and the direct orbit \cite[\S20]{Birkhoff1915}.

\subsection{Remarks}\label{sec:bremarks}
\begin{remark}[circular orbits]\label{rem:pages}
For $c=0$ we have $u_B=0$ and can take $W_*=W$, and the pages are $\{\arg(w+i\kappa kz)=\alpha\}$. The direct circular orbit lies on a line $w=i\kappa k_dz$ with $k_d>0$. There $W=i\kappa(k+k_d)z$, so a page consists of the radial projections to $\mathcal L$ of the segments from one point of the direct orbit to the points of the
retrograde orbit. This is the explicit formula proposed, as a conjecture according to \cite{Joung2025}, by Frauenfelder and van Koert \cite{FrauenfelderVanKoert2018}. Joung verified it by computer for $\mu=\tfrac12$ at one energy, with the true periodic orbits in place of the circles. In the Kepler limit this picture is therefore not new; see also \cite{McGehee1969}.
\end{remark}

\begin{remark}[Hill's lunar problem]
The quantities $R$, $\varphi$, $u$, the field $X$ and all estimates are regular at $\kappa=0$, and both tables include this value. Only $z$ and $w$ have to be rescaled: $z=\kappa^{1/2}Z$ and $w=\kappa^{3/2}\hat w$, so that $\xi=Z^2$ and $\eta=\hat w/(2\bar Z)$ in the notation of Section~\ref{sec:hill}. Then
$w+i\kappa kz=\kappa^{3/2}(\hat w+ikZ)$, and one uses $\hat w+ikZ$ in place of $W$; likewise $v$ in Lemma~\ref{lem:unknot} is divided by $\kappa^{3/2}$. With Lemma~\ref{lem:hill} in place of Lemmas~\ref{lem:disc} and~\ref{lem:star} the same proof gives Theorem~\ref{thm:section} for Hill's lunar problem and every $\Gamma>3^{4/3}$. This case is due to Liu and Salom\~ao \cite{LiuSalomaoHill2026}.
\end{remark}

\begin{remark}[what is not proved]
At $C=C_{L_1}$ the surface is singular, and Theorem~\ref{thm:section} says nothing about it. The angle still increases there, see Section~\ref{sec:neck}. For $C>C_{L_1}$ the proof in this section does not show that $B$ depends continuously on the parameters; this follows from Theorem~\ref{thm:unique}(3).
\end{remark}
\section{The retrograde orbit is unique}\label{sec:unique}

\subsection{Statement and idea}\label{sec:uidea}
As in Theorem~\ref{thm:birkhoff}, a \emph{retrograde orbit} is a periodic orbit of the satellite in $\mathcal K_C$, without collision, whose curve in the rotating plane is embedded and winds around the primary once, clockwise. The angular velocity $\dot\varphi$ about the primary is allowed to change its sign. This is the definition of \cite[Def.~1.16]{HryniewiczSalomaoWysocki2023}. In \cite{LiuSalomaoHill2026} the frame turns the other way, and the same orbits are called counterclockwise.

\begin{theorem}\label{thm:unique}
Let $\mu\in(0,1)$ and $C>C_{L_1}(\mu)$. Let $B$ be the orbit of Theorem~\ref{thm:section} and $\bar B$ the periodic orbit of the satellite that it covers.
\begin{enumerate}
\item $\bar B$ is the only retrograde orbit.
\item $\bar B$ is the only periodic orbit in $\mathcal K_C$ without collision along which $\dot\varphi\le0$ at all times and $\varphi$ changes by $-2\pi$ or $-4\pi$ in one period.
\item $\bar B$ is elliptic and nondegenerate, and its double cover $B$ is nondegenerate too. In the coordinate $u$ every normal vector turns by an angle between $\pi$ and $2\pi$ along $\bar B$. The orbit depends analytically on $(\mu,C)$.
\end{enumerate}
\end{theorem}

By Theorem~\ref{thm:section} we have $\dot\varphi<0$ along $\bar B$ at all times, and $\bar B$ is symmetric about the axis of the primaries. Together with that theorem, part (1) says that \emph{every} retrograde orbit, for every mass ratio and every $C>C_{L_1}$, has these properties and is the binding of a rational open book whose pages are disk-like global surfaces of section. This includes the orbits that Birkhoff constructed. They consist of a half oval on one side of the axis of the primaries, along which the coordinate on the axis is strictly monotone and which meets the axis at right angles at both ends, and of the mirror image of this arc \cite[\S18]{Birkhoff1915}. Such a curve is simple, its velocity never vanishes, and it winds around the primary once, clockwise. The word \emph{embedded} cannot be dropped: numerically there are periodic orbits with winding number $-1$ that intersect themselves and on which $\dot\varphi$ changes its sign, for example, for $\mu=0.7$ and $C=3.925$, the one that starts at $q=0.4406651077$ with the velocity $\dot q=-0.465912958\,i$.

\begin{figure}[!ht]
\centering
\includegraphics[width=0.62\textwidth]{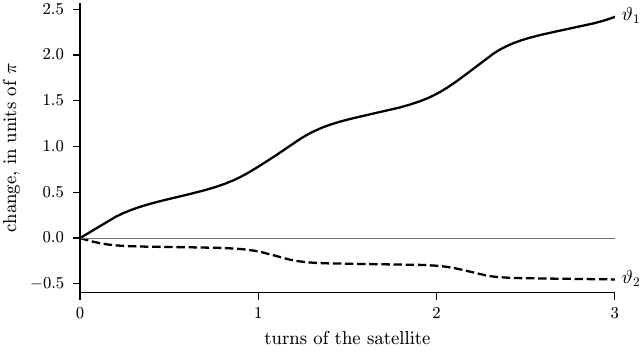}
\caption{The two angles along an orbit that is not closed, for the values of Figure~\ref{fig:region}, during three clockwise turns of the satellite. The orbit starts at $\varphi=0$, $u=0.55\,ik$. The angle $\vartheta_1$ increases and $\vartheta_2$ decreases. Along a closed orbit of this kind $\vartheta_2-\vartheta_1$ would change by exactly $-\pi$ times the number of turns.}\label{fig:angles}
\end{figure}

\medskip\noindent\textbf{Idea.}\ {}
Theorem~\ref{thm:section} rests on an angle $\vartheta_1=\arg W_*$ that increases along every orbit other than $B$. We construct a second angle $\vartheta_2$ that decreases wherever $\dot\varphi<0$. In Kepler's problem the Laplace vector, which points to the pericentre, stands still in axes of fixed direction, and therefore it turns clockwise in the rotating frame. Its direction is our $\vartheta_2$, except near $B$, where the vector is almost zero and has to be measured from $B$ itself. The two angles are related: along an orbit that closes after one clockwise turn $\vartheta_2-\vartheta_1$ changes by exactly $-\pi$ (Figure~\ref{fig:angles}). If $\vartheta_1$ changes by $\pi m$, then $m\ge1$ because it increases, and $m-1<0$ because $\vartheta_2$ decreases. This is impossible, so there is no second orbit with $\dot\varphi\le0$ that closes after one turn. In Section~\ref{sec:ucurve} we show that on an embedded curve $\dot\varphi$ cannot change its sign, because an orbit that moves outward from a point where it is perpendicular to the radius and clockwise stays clockwise until it turns inward.

As in Section~\ref{sec:birkhoff}, the proof is by hand except for some inequalities, here Lemmas~\ref{lem:usize}, \ref{lem:ufar}, \ref{lem:unear} and~\ref{lem:ucurve}, which are proved in interval arithmetic (Appendix~\ref{app:unique}). We keep the notation of Sections~\ref{sec:bcoord} to~\ref{sec:orbitB}, but write $u=u_1+iu_2$ for the real and imaginary part of $u$, and $t=|u|/k$.

\medskip\noindent\textbf{The size of $B$.}\ {}
Put $\delta_*:=\min(0.03\,k,\,3k^{-2})$.

\begin{lemma}[interval arithmetic for $k\le10$]\label{lem:usize}
The solution $u_B$ in Proposition~\ref{prop:orbitB} can be chosen with $|u_B|\le\delta_*$.
\end{lemma}
\begin{proof}
For $k\ge10$ Lemma~\ref{lem:khigh} gives $|u_B|\le130k^{-4}\le1.3k^{-2}$. For $k\le10$ the boxes of Lemma~\ref{lem:tabtwo} satisfy $\|\mathbf a\|\le2.92\,k^{-2}$ in addition.
\end{proof}

From now on $B$ is an orbit obtained from such a solution. Theorem~\ref{thm:section} and Proposition~\ref{prop:angle} hold for it, because their proofs use nothing about $u_B$ beyond Proposition~\ref{prop:orbitB}. Afterwards the choice does not matter: every such solution has $|u_B|<k$, hence $\dot\varphi<0$, so it covers a retrograde orbit, and by part (1) there is only one.

\medskip\noindent\textbf{Elementary bounds.}\ {}
By \eqref{eq:RL}, $1+2c\le R_L^{-3}$, and $R_L^{-3}\le4.5$ by \eqref{eq:Lam}. Hence on $\mathcal L$
\begin{equation}\label{eq:ubounds}
R<R_L\le1<\frac k4,\qquad \frac23<\ell<1,\qquad h\le\frac{R^2}2,\qquad cR^2\le0.481,\qquad \frac{cR^2}{1-r}\le0.643 .
\end{equation}
The third bound follows from $|1+q|^{-1}=(1+2r\cos\varphi+r^2)^{-1/2}\ge1-r\cos\varphi-\tfrac12r^2$, and the fourth from $c(1+2c)^{-2/3}\le3^{-2/3}$. The left side of the last one is largest at $R_L$, where by \eqref{eq:RL} it equals $R_L^2(R_L^{-3}-1)\tfrac{1-d_1}{2-d_1}\le\tfrac12(R_L^{-1}-R_L^2)$.

\subsection{The second angle}\label{sec:usecond}
Put
\[
p:=k-u_2+\frac{i\ell}2\bar u,\qquad \operatorname{Re}p=k-\Bigl(1-\frac\ell2\Bigr)u_2,\quad \operatorname{Im}p=\frac{\ell u_1}2,\qquad \mathcal E:=\frac{R\,|u|\,|p|}4 .
\]
For $c=0$ one finds from \eqref{eq:lev} that $\tfrac i4Re^{i\varphi}up$ is the Laplace vector of Kepler's problem, normalised such that its length $\mathcal E$ is the eccentricity.

\begin{lemma}\label{lem:usecond}
Where $z$, $u$ and $p$ do not vanish,
\[
X\arg(up)-2\Omega=-R+\operatorname{Im}\zeta=:\Delta_0,\qquad X\ln\mathcal E=\operatorname{Re}\zeta,\qquad \zeta:=-\frac{\mathcal H}u+\frac1p\Bigl(\operatorname{Im}\mathcal H-\frac{i\ell}2\overline{\mathcal H}\Bigr).
\]
\end{lemma}
\begin{proof}
Put $g=\tfrac{i\ell}2\bar u$ and $\varepsilon=\tfrac R{2\bar k}=\tfrac{1-\ell}4$. By Lemma~\ref{lem:beq} and $\operatorname{Re}\tfrac{Xz}z=\tfrac14u_1$ we have $XR=\tfrac12Ru_1$ and $X\ell=-2k\bar k^{-2}XR=-2\varepsilon\ell u_1$. First omit $\mathcal H$ in $Xu$. Then $\tfrac1uXu=\tfrac{ik}2-\tfrac u4+\varepsilon\bar u$ and $\operatorname{Im}Xu=\tfrac12u_1(k-u_2)$, so
\[
Xp=-\tfrac12u_1(k-u_2)-2\varepsilon u_1g+g\bigl(-\tfrac{ik}2-\tfrac{\bar u}4+\varepsilon u\bigr)=-\tfrac12u_1(k-u_2)-g\Bigl(\frac{ik}2+\frac{2-\ell}4\bar u\Bigr),
\]
because $\varepsilon u-2\varepsilon u_1=-\varepsilon\bar u$ and $\tfrac14+\varepsilon=\tfrac{2-\ell}4$. This is $p\,(-\tfrac12u_1+\tfrac\ell4\bar u)$: the difference of the two expressions is
\[
(k-u_2)\frac{\ell\bar u}4+g\Bigl(-\frac{u_1}2+\frac{\bar u}2+\frac{ik}2\Bigr)=(k-u_2)\frac{\ell\bar u}4+\frac{i\ell\bar u}2\cdot\frac{i(k-u_2)}2=0 .
\]
Hence $\tfrac{X(up)}{up}=\tfrac{ik}2-\tfrac u4+\varepsilon\bar u-\tfrac12u_1+\tfrac\ell4\bar u$. As $\varepsilon+\tfrac\ell4=\tfrac14$, its imaginary part is $\tfrac12(k-u_2)=2\Omega-R$ and its real part is $-\tfrac12u_1=-X\ln R$. The tide changes $Xu$ by $-\mathcal H$ and $Xp$ by $\operatorname{Im}\mathcal H-\tfrac{i\ell}2\overline{\mathcal H}$, and this gives $\zeta$.
\end{proof}

If $u_2\le\bar k$, then $\operatorname{Re}p>0$. Indeed $\operatorname{Re}p\ge k$ for $u_2\le0$, and otherwise $\operatorname{Re}p\ge k-\bar k+\tfrac12\ell\bar k=\tfrac12k-2R>0$. In a neighbourhood of $\{u_2\le\bar k\}$ we can therefore take $\arg p\in(-\tfrac\pi2,\tfrac\pi2)$, which is a smooth function.

Let $\eta\in[0,1]$ be a smooth function of $\ln\mathcal E$ with $\eta=1$ for $\mathcal E\le0.4$, $\eta=0$ for $\mathcal E\ge0.55$ and $|\eta'|\le1.05/\ln\tfrac{11}8<3.31$. We use $\eta(\ln\mathcal E)$ where $u_2<k$ and put $\eta=0$ where $u_2\ge k$.

\begin{lemma}\label{lem:ucut}
(a) If $u_2=k$, then $\mathcal E\ge\tfrac56$. (b) If $u_2<k$ and $t\ge1.5$, then $\mathcal E>0.55$. (c) If $t\le\tfrac3{32}$, then $\mathcal E<0.4$. In particular $\eta$ is a smooth function on $\{z\ne0\}$, and $\eta=1$ for $t\le\tfrac3{32}$.
\end{lemma}
\begin{proof}
(a) For $u_2=k$ we have $|p|=\tfrac12\ell|u|$, and \eqref{eq:lev} gives $\mathcal E=\tfrac18R\ell|u|^2=1-cR\ell h\ge1-\tfrac12cR^3\ge1-\tfrac c{2+4c}\ge\tfrac56$.

Let now $u_2<k$, $P=1-u_2/k>0$ and $m=\tfrac12\ell t$. By \eqref{eq:lev}, $\mathcal E=\tfrac{t|p|}{k\Sigma}$ with $\Sigma=P+tm+4c\ell hk^{-2}$.
(b) By \eqref{eq:ubounds} $0.55\,\Sigma\le0.55(P+tm)+0.034$, and $tm\ge\tfrac13t^2\ge0.75$. If $u_2\ge0$, then $|p/k|^2=P^2+P\ell u_2/k+m^2\ge P^2+m^2$, hence $|p/k|\ge0.5P+0.866m$ and $t|p/k|-0.55\,\Sigma\ge0.2P+0.31\,tm-0.034>0$.
If $u_2=-t_2k<0$, then $P=1+t_2$ and $|p/k|^2=(1+(1-\tfrac\ell2)t_2)^2+\tfrac14\ell^2(t^2-t_2^2)\ge1+t_2+m^2$, because $1-\tfrac\ell2\ge\tfrac12\ge\tfrac\ell2$. Hence $|p/k|\ge0.8\sqrt P+0.6m$. From $\sqrt P\le\sqrt{1+t}\le t/0.948$ we get $0.55P\le0.581\,t\sqrt P$, and $t|p/k|-0.55\,\Sigma\ge0.21\,t\sqrt P+0.05\,tm-0.034>0$.
(c) $|p/k|\le1+t$ and $\Sigma\ge1-t-\tfrac{4cR^2}{(1-r)k^2}\ge1-t-0.161\ge0.745$, so $\mathcal E\le0.094\cdot1.094/0.745<0.14$.
\end{proof}

Let $\mathcal D$ be the set of points of $\mathcal L\setminus B$ with $z\ne0$ and $u_2\le\bar k$. Recall the cut-off $\psi(\ln|u|)$ in \eqref{eq:Wstar} and $f=\arg\frac{u-u_B}u$ (principal value, $u_B$ at $s=-\theta$). We put
\[
\vartheta_1:=\arg W_*,\qquad \Upsilon:=(\psi-\eta)f-\arg p,\qquad \vartheta_2:=\vartheta_1+\theta-\Upsilon .
\]
Where $\psi\ne\eta$, we have $|u|>\tau_1$ or $\mathcal E>0.4$, hence $t>\tfrac3{32}>0.03\ge|u_B|/k$, and $f$ is smooth with $|f|<\tfrac\pi2$. Therefore $\Upsilon$ is a smooth and single-valued function in a neighbourhood of $\mathcal D$ in $\{z\neq0\}\setminus B$, and since $u$, $R$, $\varphi$ and $u_B$ do not change under $\sigma$, we have $\Upsilon\circ\sigma=\Upsilon$. From $W=\kappa zu$ and \eqref{eq:Wstar} we get modulo $2\pi$
\begin{equation}\label{eq:utheta}
\vartheta_2=\arg(up)+\eta f+2\theta\ \text{ where }\eta<1,\qquad \vartheta_2=\arg\bigl((u-u_B)p\bigr)+2\theta\ \text{ where }\eta=1 .
\end{equation}
Put $\Delta_B:=X\arg((u-u_B)p)-2\Omega$ for $u\ne u_B$. Then $\Delta_B-\Delta_0=Xf$, and Lemma~\ref{lem:usecond} gives
\begin{equation}\label{eq:uXtheta}
X\vartheta_2=(1-\eta)\bigl(\Delta_0+f\eta'\operatorname{Re}\zeta\bigr)+\eta\,\bigl(\Delta_B+f\eta'\operatorname{Re}\zeta\bigr).
\end{equation}

\begin{proposition}\label{prop:usecond}
$X\vartheta_2<0$ at every point of $\mathcal D$ with $u_2<\bar k$, that is, where $\dot\varphi<0$. Moreover $\Delta_B\le-0.03\,R$ where $0<|u-u_B|$ and $t\le\tfrac3{32}$.
\end{proposition}
In Section~\ref{sec:ufar} we prove that the first bracket in \eqref{eq:uXtheta} is negative where $\mathcal E\ge0.4$ or $u_2\ge k$, and in Section~\ref{sec:unear} that the second one is negative where $u_2<k$ and $\mathcal E<0.55$. These are the places where the factors $1-\eta$ and $\eta$ can be positive, so this proves the proposition. Before proving these two statements we deduce parts (2) and (3) of the theorem.

\begin{proof}[Proof of Theorem~\ref{thm:unique}(2)]
Let $\gamma\ne\bar B$ be such an orbit and let $\varphi$ change by $-2\pi n$ in one period, $n\in\{1,2\}$. A lift of one period to $\mathcal L$ stays in $\mathcal D$. On it $\theta$ changes by $-\pi n$, so it goes from a point $x$ to $\sigma^n(x)$. By Proposition~\ref{prop:angle} $\vartheta_1$ increases strictly along the lift, and since $W_*\circ\sigma=-W_*$, it changes by $\pi m$ with an integer $m\ge1$, $m\equiv n$ modulo $2$.

The function $\Upsilon$ returns to its value, so $\vartheta_2$ changes by $\pi(m-n)$. By Proposition~\ref{prop:usecond} $X\vartheta_2<0$ where $\dot\varphi<0$. Where $\dot\varphi=0$ we have $X\vartheta_2\le0$ by continuity, because every point of $\mathcal L$ with $z\ne0$ and $u_2=\bar k$ is a limit of points with $u_2<\bar k$ (move $u$ on the circle \eqref{eq:y}; if its radius is $0$, make $R$ a little smaller first). Such times are isolated, since $\varphi$ is an analytic function of time and not constant. Hence $\vartheta_2$ decreases strictly and $m<n$. For $n=1$ this contradicts $m\ge1$, and for $n=2$ it contradicts $m\ge1$ together with $m\equiv0$ modulo $2$.
\end{proof}

\begin{proof}[Proof of Theorem~\ref{thm:unique}(3)]
Let $v$ be a solution of the linearised equation \eqref{eq:bflow} along $B$; it describes $u-u_B$ to first order. The inequalities $X\arg W_g\ge0.096\,k$ of Proposition~\ref{prop:angle} and $\Delta_B\le-0.03R$ of Proposition~\ref{prop:usecond} hold near $B$ with fixed constants, so they remain true in the limit $u\to u_B$ from every direction, where $\arg(u-u_B)$ becomes $\arg v$. Over one turn of the satellite $\theta$ changes by $-\pi$ and $\arg p$ returns to its value. The first inequality therefore says that the change of $\arg v$ is greater than $\pi$, and the second one that it is less than $2\pi$.

The linearised return map for one turn in the coordinate $u$ is a real $2\times2$ matrix. It has no real eigenvalue, because for an eigenvector $\arg v$ would change by a multiple of $\pi$. Its determinant is $1$: the return map of the section $\theta=\mathrm{const}$, composed with $\sigma$, fixes $u_B$ and preserves the restriction of $d\lambda$, which is a positive density in the coordinate $u$. Hence the eigenvalues are $e^{\pm2\pi ia}$, and we can fix $a$ by the turning of vectors: after $n$ turns every vector has turned by an angle between $\pi n$ and $2\pi n$, so the mean angle per turn, $2\pi a$, lies in $[\pi,2\pi]$. It is neither $\pi$ nor $2\pi$, as there is no real eigenvalue, and therefore $\tfrac12<a<1$. Thus $\bar B$ is elliptic and nondegenerate, and since $e^{4\pi ia}\ne1$, its double cover is nondegenerate.

By the implicit function theorem $\bar B$ has an analytic continuation to nearby $(\mu,C)$. The conditions that $\dot\varphi<0$ and that $\varphi$ changes by $-2\pi$ persist, so by (2) the continued orbit is the orbit $\bar B$ of the new parameters.
\end{proof}

\subsection{Away from \texorpdfstring{$B$}{B}}\label{sec:ufar}
Here we show that the first bracket in \eqref{eq:uXtheta} is negative, so that $\vartheta_2$ decreases where the Laplace vector is not small. Without the tide the bracket is $-R$, and the question is whether the tide, divided by $R$, can outweigh this. Lemma~\ref{lem:ufar} answers it on a bounded set, and two estimates by hand cover large $u$ and the neighbourhood of $L_1$.

The tide contributes the velocity $-\mathcal H$ to $Xu$. With the gradient $\nabla$ in the $u$-plane for fixed $R$ and $\varphi$, and the scalar product of the plane, this means $\operatorname{Im}\zeta=-\langle\mathcal H,\nabla\arg(up)\rangle$ and $\operatorname{Re}\zeta=-\langle\mathcal H,\nabla\ln|up|\rangle$, where
\begin{align}
\nabla\arg(up)&=\Bigl(\frac{\ell\operatorname{Re}p}{2|p|^2}-\frac{u_2}{|u|^2},\ \Bigl(1-\frac\ell2\Bigr)\frac{\operatorname{Im}p}{|p|^2}+\frac{u_1}{|u|^2}\Bigr),\label{eq:ugradarg}\\
\nabla\ln|up|&=\Bigl(\frac{\ell\operatorname{Im}p}{2|p|^2}+\frac{u_1}{|u|^2},\ -\Bigl(1-\frac\ell2\Bigr)\frac{\operatorname{Re}p}{|p|^2}+\frac{u_2}{|u|^2}\Bigr).\notag
\end{align}
Let $e_*=3.31\arcsin(\delta_*/|u|)$ if $u_2<k$ and $t>\tfrac3{32}$, and $e_*=0$ otherwise. Then $|f\eta'|\le e_*$, because $\eta'=0$ in the other cases by Lemma~\ref{lem:ucut}. Since $|\mathcal H|\le\mathcal H_*(R)$ by Lemma~\ref{lem:worst}(a) and a norm is convex, the first bracket in \eqref{eq:uXtheta} is negative if
\begin{equation}\label{eq:uS}
\mathcal S:=\frac{\mathcal H_*(R)}R\ \max_\pm\bigl|\nabla\arg(up)\pm e_*\nabla\ln|up|\bigr|<1 .
\end{equation}
This bound no longer depends on the direction $\varphi$. For fixed $u$ and $\ell$ the number $\mathcal S$ increases with $R$. On a box $R$ is therefore replaced by an upper bound $R'$ in $\mathcal H_*(R)/R$, and $\ell$, which enters $\mathcal H_*$ and the gradients, by the interval $[\tfrac k{k+2R'},1]$. Upper bounds for $R$ come from the following fact. \emph{Let $u_2<\bar k$ at a point of $\mathcal L$. If $R'\le R_L$, $k+2R'\ge u_2$ and $|u-i(k+2R')|^2\ge y_\pi(R')^2$, then $R\le R'$}, where $y_\pi(R')^2=-8U(R',\pi)/R'$ also if this is negative. Indeed, for radii $R''$ with $k+2R''\ge u_2$ the difference $|u-i(k+2R'')|^2-y_\pi(R'')^2$ increases strictly, since the first term has the derivative $4(k+2R''-u_2)\ge0$ and $y_\pi^2$ decreases by Lemma~\ref{lem:bregion}(a), and at $R''=R$ it is at most $0$ by \eqref{eq:y} and Lemma~\ref{lem:bregion}(b).

\begin{lemma}[first list, interval arithmetic]\label{lem:ufar}
For all $\mu\in(0,1)$ and $C>C_{L_1}$ we have $\mathcal S<0.97$ at every point of $\mathcal L$ with $t\le3$ for which either $u_2<k$ and $\mathcal E\ge0.4$, or $k\le u_2<\bar k$ and $R/\bar k<\tau_0(c)$.
\end{lemma}
Here $\tau_0(c)$ is the smallest multiple of $\tfrac1{1000}$ that satisfies the condition \eqref{eq:utau} below. It lies between $0.090$ for $c=1$ and $0.111$ for $c=0$. Two regions remain.

\medskip\noindent\textbf{Large $u$.}\ {} Let $t>3$ and $u_2<\bar k<1.5k$. By \eqref{eq:lev} and Lemma~\ref{lem:worst}(b) $Rk^2\,(1-\tfrac{u_2}k+\tfrac12\ell t^2-0.161)\le4$, where the bracket is at least $\tfrac13t^2-0.661\ge0.259\,t^2$. Hence $R\le\tfrac1{16}\cdot1.72\le0.108$ and $\mathcal H_*\le2cR^2\cdot3.51$. The part of each gradient in \eqref{eq:ugradarg} that contains $p$ has length at most $(1-\tfrac\ell2)/|p|$. For $u_2<k$ we have $|p|\ge\tfrac12\ell|u|$ by the proof of Lemma~\ref{lem:ucut}(b), so each gradient is at most $\tfrac2{\ell|u|}\le\tfrac3{|u|}$, and $1+e_*\le1.04$. For $u_2\ge k$ we have $|p|\ge\tfrac12\ell|u_1|$ and $u_1^2\ge0.75|u|^2$, which gives $3.31/|u|$, and $e_*=0$. In both cases $\mathcal S\le2\cdot0.108\cdot3.51\cdot3.31/12<1$.

\medskip\noindent\textbf{Near the Lagrange point.}\ {}
\begin{lemma}\label{lem:uLone}
Let $k\le u_2<\bar k$ and put $\tau=R/\bar k=\tfrac{1-\ell}2<\tfrac16$, $c_*=\sqrt{3(1+2c)}$, $\nu=\tfrac12-3\tau$. If
\begin{equation}\label{eq:utau}
\mathsf K:=\frac{\nu^2}{\ell^2}+\frac\ell2\Bigl(1-\frac\ell2\Bigr)\ \le\ 13.32\,c_*\,\tau^2 ,
\end{equation}
then $\mathcal S<1$. If \eqref{eq:utau} holds for one $\tau$, it holds for all larger $\tau<\tfrac16$.
\end{lemma}
\begin{proof}
Both terms of $\mathsf K=(\tfrac{1-6\tau}{2(1-2\tau)})^2+\tfrac14-\tau^2$ decrease with $\tau$, which proves the last statement.

(i) In Lemma~\ref{lem:lagr} we also have $Q(R)>c_*Ry_\pi(R)$. Indeed, $R^2\alpha(\kappa R)=\sum_{n\ge2}(n+1)\kappa^{n-2}R^n$ has a derivative of at least $6R$, so $-Q'\ge6R(1+2c)$, and the proof given there yields $Q^2\ge Q(R_0)^2+3(1+2c)R^2y_\pi^2$.

(ii) Multiplying out, one sees that \eqref{eq:ends} holds at $a=\bar k-y_\pi$ for every sign of $a$, if $aG(a)$ is read as $\tfrac14a(k-2R)-\tfrac{Ra^2}{2\bar k}-\mathcal H_*$. Solved for $\mathcal H_*$ it says
\[
\mathcal H_*=\tfrac14\bar k(k-4R)-Q-\frac{Ry_\pi^2}{2\bar k} .
\]
Let $\mathsf d=|u-i\bar k|/\bar k$, which is at most $y_\pi/\bar k$ by \eqref{eq:y} and Lemma~\ref{lem:bregion}(b). As $\tfrac{k-4R}{4\bar k}=\tfrac\nu2$, (i) gives
\begin{equation}\label{eq:uHstar}
\mathcal H_*/\bar k^2<\frac\nu2-c_*\tau\mathsf d=\frac\nu2(1-\mathsf q),\qquad \mathsf q:=\frac{2c_*\tau\mathsf d}\nu<1 .
\end{equation}

(iii) Write $u=\bar k\,(Y_1+iY)$ with $Y=1-\varrho$, $0<\varrho\le2\tau$, so that $|Y_1|\le\mathsf d$ and $Y\ge\ell$. Then $\tfrac p{\bar k}=p_1+\tfrac{i\ell}2Y_1$ with $p_1=\nu+(1-\tfrac\ell2)\varrho\ge\nu$. The first component of $\bar k\,\nabla\arg(up)$ is
\[
\frac{\ell p_1/2}{p_1^2+\ell^2Y_1^2/4}-\frac Y{Y_1^2+Y^2}=\frac{(Y-\ell)\,(Yp_1-\tfrac\ell2Y_1^2)}{(Y_1^2+Y^2)(p_1^2+\tfrac14\ell^2Y_1^2)},\qquad 0\le Y-\ell\le2\tau .
\]
Moreover $Yp_1\ge\nu$, since this function is concave in $\varrho$, equals $\nu$ at $\varrho=0$, and equals $\tfrac12\ell^3=\tfrac12(1-2\tau)^3\ge\nu$ at $\varrho=2\tau$. Hence the fraction without the factor $Y-\ell$ is at most $1/(Yp_1)\le1/\nu$. As the denominator is at least $(\tfrac\ell2Y_1^2+Yp_1)^2$ by Cauchy's inequality, the fraction is also at least $-1/(4Yp_1)$. So the first component has modulus at most $2\tau/\nu$. The second one is $Y_1\,\bigl(\tfrac1{Y_1^2+Y^2}+\tfrac\ell2(1-\tfrac\ell2)\tfrac{\bar k^2}{|p|^2}\bigr)$, and its modulus is at most $\mathsf d\,(\ell^{-2}+\tfrac\ell2(1-\tfrac\ell2)\nu^{-2})=\mathsf d\,\mathsf K/\nu^2$.

(iv) Here $e_*=0$. By (ii) and (iii), and with $\mathsf d=\nu\mathsf q/(2c_*\tau)$,
\[
\mathcal S<\frac1\tau\cdot\frac\nu2(1-\mathsf q)\sqrt{\frac{4\tau^2}{\nu^2}+\frac{\mathsf d^2\mathsf K^2}{\nu^4}}=(1-\mathsf q)\sqrt{1+\mathsf M\mathsf q^2},\qquad \mathsf M=\frac{\mathsf K^2}{16c_*^2\tau^4} .
\]
The right side is at most $1$ if $\mathsf q=0$ or $\mathsf M\le\frac{2-\mathsf q}{\mathsf q(1-\mathsf q)^2}$. On $(0,1)$ this fraction is smallest where $\mathsf q^2-3\mathsf q+1=0$, and its minimum is $(\tfrac{1+\sqrt5}2)^5>11.09$. Hence $\mathsf K\le4\sqrt{11.09}\,c_*\tau^2$ is enough, and $4\sqrt{11.09}>13.32$.
\end{proof}
The estimate stays valid up to $C=C_{L_1}$, without a margin: at $L_1$ the number $\mathcal S$ tends to $1$. Lemmas~\ref{lem:ufar} and~\ref{lem:uLone} and the estimate for large $u$ prove the statement on the first bracket in \eqref{eq:uXtheta}.

\subsection{Near \texorpdfstring{$B$}{B}}\label{sec:unear}
Here we show that the second bracket in \eqref{eq:uXtheta} is negative, so that $\vartheta_2$ also decreases where it is measured from $B$. Lemma~\ref{lem:uDB} writes $\Delta_B$ as $-R$ plus terms that contain $u_B$ or the tide. These terms contain quotients of differences, which have to be bounded also for $u\to u_B$, and after this Lemma~\ref{lem:unear} proves the inequality.

Let $u_2<k$ and $u\ne u_B$. Put $e=\tfrac{u-u_B}{|u-u_B|}$, $\varepsilon=\tfrac{1-\ell}4$, and let the index $\circ$ denote values at the point $(\theta,u_B)$; in particular $N_\circ=N(u_B,\varphi)$. We abbreviate the quotients of differences by
\[
\partial R=\frac{R-R_\circ}{|u-u_B|},\qquad \partial\varepsilon=\frac{\varepsilon-\varepsilon_\circ}{|u-u_B|},\qquad \partial\mathcal H=\frac{\mathcal H-\mathcal H_\circ}{|u-u_B|} .
\]

\begin{lemma}\label{lem:uDB}
With $g_0:=\operatorname{Im}e-2\,\partial R$ we have
\begin{align}
\Delta_B=-R&-\frac\ell4\operatorname{Im}u_B-2\varepsilon\operatorname{Im}e\operatorname{Re}(\bar eu_B)-\operatorname{Im}e\;|u_B|^2\,\partial\varepsilon\notag\\
&+\frac{g_0}{4\Omega_\circ}\operatorname{Im}(\bar eN_\circ)-\operatorname{Im}(\bar e\,\partial\mathcal H)+\operatorname{Im}\frac{\operatorname{Im}\mathcal H-\frac{i\ell}2\overline{\mathcal H}}p .\label{eq:uDB}
\end{align}
\end{lemma}
\begin{proof}
In the proof of Lemma~\ref{lem:twist} we computed
\[
X\arg(u-u_B)=\frac{\operatorname{Im}(\bar e(N-N_\circ))}{|u-u_B|}-\frac{\operatorname{Im}(\bar eN_\circ)}{\Omega_\circ}\cdot\frac{\Omega-\Omega_\circ}{|u-u_B|},\qquad \frac{\Omega-\Omega_\circ}{|u-u_B|}=-\frac{g_0}4 ,
\]
and the proof of Lemma~\ref{lem:usecond} shows that $X\arg p$ is $-\tfrac\ell4u_2$ plus the last term of \eqref{eq:uDB}. The terms $\tfrac{ik}2u-\tfrac14u^2$ of $N$ contribute $\tfrac k2-\tfrac14(u_2+\operatorname{Im}u_B)$ to the first fraction. Together with $-\tfrac\ell4u_2$ and $-2\Omega=-\tfrac12(k+2R-u_2)$ this is $-R+\varepsilon u_2-\tfrac14\operatorname{Im}u_B$. The term $\varepsilon|u|^2$ of $N$ contributes
\[
-\operatorname{Im}e\,\frac{\varepsilon|u|^2-\varepsilon_\circ|u_B|^2}{|u-u_B|}=-\operatorname{Im}e\,\bigl(|u_B|^2\,\partial\varepsilon+2\varepsilon\operatorname{Re}(\bar eu_B)+\varepsilon|u-u_B|\bigr),
\]
and $\varepsilon u_2=\varepsilon\operatorname{Im}u_B+\varepsilon|u-u_B|\operatorname{Im}e$. The terms with $\varepsilon|u-u_B|$ cancel, and $\varepsilon-\tfrac14=-\tfrac\ell4$.
\end{proof}

Besides $-R$, every term in \eqref{eq:uDB} contains the small number $u_B$ or the tide. We collect the terms of first order in $u_B$. Since $N_\circ=\tfrac{ik}2u_B-\tfrac14u_B^2+\varepsilon_\circ|u_B|^2-\mathcal H_\circ$, they are
\begin{equation}\label{eq:ulin}
m_1\operatorname{Re}(\bar eu_B)-\frac\ell4\operatorname{Im}u_B\ \le\ |u_B|\,\Bigl|m_1e-\frac{i\ell}4\Bigr|,\qquad m_1=\frac{k\,g_0}{8\Omega_\circ}-2\varepsilon\operatorname{Im}e .
\end{equation}
It remains to bound the three quotients of differences. This is done in two steps, and only the first of them uses the segment from $u_B$ to $u$.

(i) \emph{The quotient $\partial R$.} The segment, for fixed $\theta$, lies in $\{\operatorname{Im}u<k\}$, where $(\theta,u)$ are coordinates. As in the proof of Lemma~\ref{lem:twist}, the derivative of $R$ in the direction $e$ is
\begin{equation}\label{eq:udR}
\partial_eR=\frac RL\Bigl(\operatorname{Im}e-\frac{\operatorname{Re}(\bar ue)}{\bar k}\Bigr),\qquad L=k-u_2+\frac{k|u|^2}{2\bar k^2}+4c\,\partial_R\Bigl(\frac{Rh}{\bar k}\Bigr)>0 .
\end{equation}
Here $L$ is the derivative of the left side of \eqref{eq:lev} with respect to $R$. It is positive on all of $\{\operatorname{Im}u<k\}$, because the left side of \eqref{eq:lev} minus the right side equals $\tfrac R{2\bar k}\bigl(|u-i\bar k|^2-y^2\bigr)$, and by the proof of Lemma~\ref{lem:bregion}(c) $|u-i\bar k|-y$ has a positive derivative at its zero, where $y>0$. By the mean value theorem $\partial R$ is the value of \eqref{eq:udR} at a point of the segment. In general $R$ is not monotone on the segment, and its values there need not lie between $R_\circ$ and $R$. Therefore \eqref{eq:udR} has to be bounded with an enclosure of $R$ on the whole segment. Without any information about the segment, $\partial R$ can also be enclosed directly, as the quotient of $R-R_\circ$ and $|u-u_B|$.

(ii) \emph{The quotients $\partial\varepsilon$ and $\partial\mathcal H$.} The angle $\varphi$ is the same at $u_B$ and at $u$. Moreover $\mathcal H=2cR^2g$ with $g:=(Rh_R+\ell h+ih_\varphi)/R^2$, and for fixed $\varphi$ both $\varepsilon=\tfrac{1-\ell}4$ and $g$ are smooth functions of the one variable $R$ on $(0,R_L]$. We apply the mean value theorem in this variable, on the interval between $R_\circ$ and $R$, and obtain
\[
\partial\varepsilon=\frac{k\,\partial R}{2(k+2R')^2},\qquad
\partial\mathcal H=2c\,\partial R\,\bigl((R+R_\circ)\,g+R_\circ^2\,\partial_Rg\bigr),
\]
where $R'$ lies between $R_\circ$ and $R$, and $\partial_Rg$ is taken at such intermediate radii too, one for the real and one for the imaginary part. The values of $R$ at the other points of the segment in the $u$-plane play no role here, even if they do not lie between $R_\circ$ and $R$.

The radius $R$ itself is enclosed by means of \eqref{eq:lev}: the difference of its two sides changes its sign exactly once for $0<R\le R_L$, by (c) of Lemma~\ref{lem:bregion} below $R_0(\varphi)$ and by (a) beyond.

\begin{lemma}[second list, interval arithmetic]\label{lem:unear}
Let $\mu\in(0,1)$ and $C>C_{L_1}$. For every point of $\mathcal L$ with $z\ne0$, $u_2<k$, $t\le1.5$ and $\mathcal E<0.55$, and for every complex number $u_B\ne u$ with $|u_B|\le\delta_*$, the right side of \eqref{eq:uDB} is at most $-0.03R$. If $\mathcal E>0.4$, this remains true when $3.31\arcsin(\delta_*/|u|)\,|\operatorname{Re}\zeta|$ is added to it.
\end{lemma}
It is enough to consider $\varphi\in[0,\pi]$, because the reflection $(\varphi,u,u_B)\mapsto(-\varphi,-\bar u,-\bar u_B)$ does not change the right side of \eqref{eq:uDB}. By Lemma~\ref{lem:ucut}(b) there are no points with $u_2<k$, $\mathcal E<0.55$ and $t\ge1.5$. Hence the second bracket in \eqref{eq:uXtheta} is negative where $u_2<k$ and $\mathcal E<0.55$, and Proposition~\ref{prop:usecond} is proved.

\subsection{On an embedded curve the angular velocity has one sign}\label{sec:ucurve}
It remains to prove part (1) of Theorem~\ref{thm:unique}. We use the position $\xi=q/\kappa=Re^{i\varphi}$ and physical time, for which we write $t$ from now on. Let
\[
\Pi(R,\varphi)=\frac1R+\frac{R^2}2-ch,\qquad\text{so that}\quad \frac UR=\frac\Gamma2-\Pi,\quad \Pi(R,\pi)=b(R) .
\]
The equation of motion $\ddot\xi=-2i\dot\xi+\operatorname{grad}\Pi$ reads in polar coordinates
\begin{equation}\label{eq:upolar}
\ddot R=R\dot\varphi^2+2R\dot\varphi+\Pi_R,\qquad (R^2\dot\varphi)^{\textstyle\cdot}=-2R\dot R+\Pi_\varphi,\qquad \tfrac12|\dot\xi|^2=\Pi-\tfrac12\Gamma .
\end{equation}
Along orbits in $\mathcal K_C$ we have $R<R_L$ and $\tfrac12\Gamma>b(R_L)$. Put $\varsigma=AR^2/R_L^2$ with $A=0.68$, and
\[
\Xi:=-R^2\dot\varphi-\varsigma R\dot R .
\]

\begin{lemma}\label{lem:uXi}
If $\Xi=0$ and $\dot R\ge0$ at some time, then $\dot\Xi=-\Theta$ at this time, where, with $v=|\dot\xi|$,
\begin{equation}\label{eq:uTheta}
\Theta=\Pi_\varphi+\varsigma R\,\Pi_R+\varsigma v^2\,\frac{3+\varsigma^2}{1+\varsigma^2}-2vR\sqrt{1+\varsigma^2} .
\end{equation}
\end{lemma}
\begin{proof}
From $R\dot\varphi=-\varsigma\dot R$ we get $v^2=(1+\varsigma^2)\dot R^2$ and $\ddot R=\varsigma^2\dot R^2/R-2\varsigma\dot R+\Pi_R$. As $\varsigma R$ is a constant times $R^3$,
\[
\dot\Xi=2R\dot R-\Pi_\varphi-3\varsigma\dot R^2-\varsigma R\ddot R=2(1+\varsigma^2)R\dot R-\Pi_\varphi-\varsigma(3+\varsigma^2)\dot R^2-\varsigma R\,\Pi_R .\qedhere
\]
\end{proof}

\begin{lemma}\label{lem:uTheta}
$\Theta<0$ for all $\mu\in(0,1)$, all $\varphi$, $0<R<R_L$ and $0\le\tfrac12v^2\le\Pi(R,\varphi)-b(R_L)$.
\end{lemma}
The proof is given below.

\begin{proposition}\label{prop:uarc}
(a) If $\dot R\ge0$ on $[t_0,t_1]$ and $\dot R=0$, $\dot\varphi<0$ at $t_0$, then $\dot\varphi<0$ on $[t_0,t_1]$. (b) If $\dot R\le0$ on $[t_1,t_0]$ and $\dot R=0$, $\dot\varphi<0$ at $t_0$, then $\dot\varphi<0$ on $[t_1,t_0]$.
\end{proposition}
\begin{proof}
(a) We have $\Xi(t_0)=-R^2\dot\varphi>0$. At a first zero of $\Xi$ in $(t_0,t_1]$ we would have $\dot\Xi\le0$, but $\dot\Xi=-\Theta>0$ there. Hence $\Xi>0$, that is, $-R^2\dot\varphi>\varsigma R\dot R\ge0$ on $[t_0,t_1]$. (b) With $\xi(t)$ also $\overline{\xi(-t)}$ is an orbit for the same $C$. It has the same $R$ and $\dot\varphi$ at corresponding times, and $\dot R$ has the opposite sign. Apply (a) to it.
\end{proof}

\begin{proof}[Proof of Theorem~\ref{thm:unique}(1)]
Let $\xi(t)$ be a retrograde orbit and $T$ its smallest period. In the time $T$ its curve is run through exactly once: the map from $\mathbb{R}/T\mathbb{Z}$ to the curve is an immersion of a circle into a circle, hence a covering, and if it had more than one sheet, the orbit would pass through the same point in the same direction at two times of one period. Its speed would also be the same, because it is determined by $C$ and the position, and so $T$ would not be the smallest period.

Let $\beta(t)$ be a continuous choice of the direction of $\dot\xi$ and $\omega:=\varphi-\beta$. From $\dot\xi=e^{i\varphi}(\dot R+iR\dot\varphi)$,
\begin{equation}\label{eq:uomega}
\dot R=v\cos\omega,\qquad -R\dot\varphi=v\sin\omega,\qquad v=|\dot\xi|>0 .
\end{equation}
The curve is simple, contains $0$ in its interior and is run through clockwise. Hence $\varphi$ changes by $-2\pi$ in one period, and by Hopf's theorem on the rotation of the tangent \cite{Hopf1935} $\beta$ changes by $-2\pi$ too. \emph{Therefore $\omega$ has the period $T$.}

Let $R$ be minimal at the time $t_m$. The open disk about $0$ with radius $R(t_m)$ does not meet the curve, so it lies in the interior, which is on the right of the curve. The direction from $\xi(t_m)$ to $0$ is perpendicular to the velocity and points to its right, that is, $-e^{i\varphi}=-ie^{i\beta}$. Hence we can choose $\omega(t_m)=\tfrac\pi2$. We claim that $0<\omega<\pi$ at all times.

Suppose that $\omega=0$ at some time. By periodicity this happens after $t_m$. Let $t_1$ be the first such time after $t_m$, and $t_0$ the last time before $t_1$ with $\omega=\tfrac\pi2$. On $[t_0,t_1]$ we have $0\le\omega\le\tfrac\pi2$, hence $\dot R\ge0$, and at $t_0$ we have $\dot R=0$ and $\dot\varphi<0$. By Proposition~\ref{prop:uarc}(a) $\dot\varphi<0$ at $t_1$, whereas $\omega=0$ gives $\dot\varphi=0$. Suppose that $\omega=\pi$ at some time. By periodicity this happens before $t_m$. Let $t_1$ be the last such time before $t_m$, and $t_0$ the first time after $t_1$ with $\omega=\tfrac\pi2$. On $[t_1,t_0]$ we have $\tfrac\pi2\le\omega\le\pi$, hence $\dot R\le0$, and Proposition~\ref{prop:uarc}(b) leads to the same contradiction.

This proves the claim, and by \eqref{eq:uomega} $\dot\varphi<0$ at all times. By part (2) the orbit is $\bar B$.
\end{proof}

In short, $\omega$ can neither fall from $\tfrac\pi2$ to $0$ nor from $\pi$ to $\tfrac\pi2$. Since it equals $\tfrac\pi2$ at the point closest to the primary and is periodic, it stays between $0$ and $\pi$.

\medskip\noindent\textbf{Proof of Lemma~\ref{lem:uTheta}: scaling.}\ {}
Write $d=d_1=\kappa R_L$, $x=R/R_L\in(0,1)$, $r=\kappa R=dx$, and put $\gamma=cR_L^3$. By \eqref{eq:Lam} and $c=1-d^3R_L^{-3}$,
\begin{equation}\label{eq:ugamma}
R_L^3=\frac{(1-d)^2+d^3(2-d)}{3-3d+d^2},\qquad \gamma=\frac{(1-d)^3(1+d+d^2)}{3-3d+d^2} .
\end{equation}
Let $\hat\Pi(x,\varphi)=R_L\Pi$, $\mathsf s=|1+q|=(1+2r\cos\varphi+r^2)^{1/2}$ and $\mathsf g=\frac{\mathsf s^2+\mathsf s+1}{(\mathsf s+1)\mathsf s^3}$. Then
\begin{equation}\label{eq:uPi}
\hat\Pi_\varphi=-\gamma x^2\sin\varphi\,(2\cos\varphi+r)\,\mathsf g,\qquad
\mathsf m:=-x^2\hat\Pi_x=1-R_L^3x^3+\gamma x^3\bigl(\mathsf s^{-3}-\cos\varphi\,(2\cos\varphi+r)\,\mathsf g\bigr).
\end{equation}
With $n:=xR_Lv^2$, which runs through $0\le n\le n_*:=2x\bigl(\hat\Pi(x,\varphi)-\hat\Pi(1,\pi)\bigr)$, and $\varsigma=Ax^2$,
\[
\frac{R_L}x\,\Theta=\frac{\hat\Pi_\varphi}x-A\,\mathsf m+A\,n\,\frac{3+\varsigma^2}{1+\varsigma^2}-2\sqrt{R_L^3(1+\varsigma^2)\,n/x} .
\]
This is a quadratic polynomial in $\sqrt n$ with a positive leading coefficient, so its maximum is attained at $n=0$ or $n=n_*$.

\begin{lemma}[third list, interval arithmetic]\label{lem:ucurve}
(a) If $0\le d\le1$, $0<x\le0.97$, $0\le\varphi\le\pi$ and $\hat\Pi(x,\varphi)\ge\hat\Pi(1,\pi)$, then
\[
\frac{|\hat\Pi_\varphi|}x<0.98\,A\,\mathsf m,\qquad \frac{|\hat\Pi_\varphi|}x-0.98\,A\,\mathsf m+A\,n_*\frac{3+\varsigma^2}{1+\varsigma^2}-2\sqrt{R_L^3(1+\varsigma^2)\,n_*/x}<0 .
\]
(b) If $0\le d<1$, $0.97\le x\le1$ and $\epsilon:=1-dx$, then
\begin{equation}\label{eq:unearL}
\gamma\,\frac{1+\epsilon+\epsilon^2}{\epsilon^3}<0.98\,A^2x^4\Bigl(2+R_L^3+\frac{2\gamma}{\epsilon^3}\Bigr).
\end{equation}
\end{lemma}
Since $\hat\Pi$ is even in $\varphi$ and only $|\hat\Pi_\varphi|$ is used, it is enough to consider $0\le\varphi\le\pi$. Part (a) gives $\mathsf m>0$ and then Lemma~\ref{lem:uTheta} for $x\le0.97$.

\medskip\noindent\textbf{Proof of Lemma~\ref{lem:uTheta}: near $L_1$.}\ {}
Let $0.97\le x<1$ and $\hat b(x)=\hat\Pi(x,\pi)=\tfrac1x+\tfrac12R_L^3x^2+\gamma x^2/\epsilon$. All allowed positions satisfy $\hat\Pi(x,\varphi)\ge\hat b(1)$.

(i) By \eqref{eq:legendre} $\hat\Pi_{\varphi\varphi}$ is a series of cosines whose coefficients have the same sign within each degree, and $\sum_ja_ja_{n-j}(2j-n)^2=P_n'(1)=\tfrac12n(n+1)$. Therefore
\[
|\hat\Pi_{\varphi\varphi}|\le M_1:=\gamma x^2\sum_{n\ge2}\frac{n(n+1)}2\,r^{n-2}=\gamma x^2\,\frac{1+\epsilon+\epsilon^2}{\epsilon^3} .
\]
By \eqref{eq:uPi} $\hat\Pi_\varphi$ is positive where $2\cos\varphi<-r$ and negative where $2\cos\varphi>-r$, $0<\varphi<\pi$. We integrate $2\hat\Pi_\varphi\hat\Pi_{\varphi\varphi}$ from $\varphi$ to $\varphi_0$, where $\varphi_0=\pi$ in the first case and $\varphi_0=0$ in the second. As $\hat\Pi_\varphi=0$ at $\varphi_0$ and $\hat\Pi(x,\varphi_0)\le\hat b(x)$,
\[
\hat\Pi_\varphi^2\le2M_1\bigl(\hat\Pi(x,\varphi_0)-\hat\Pi(x,\varphi)\bigr)\le2M_1\bigl(\hat b(x)-\hat b(1)\bigr).
\]

(ii) We have $\hat b'(1)=0$ and $\hat b''=\tfrac2{x^3}+R_L^3+\tfrac{2\gamma}{\epsilon^3}$, which on $[x,1]$ is at least $M_2:=2+R_L^3+2\gamma/\epsilon^3$ with $\epsilon=1-dx$. Hence $\hat b'<0$ on $[x,1)$ and $\hat b'(x)^2=2\int_x^1(-\hat b')\,\hat b''\ge2M_2(\hat b(x)-\hat b(1))$. By Lemma~\ref{lem:worst}(b), $-\hat\Pi_x\ge-\hat b'(x)>0$.

(iii) So $|\hat\Pi_\varphi|\le\sqrt{M_1/M_2}\,|\hat\Pi_x|$. By \eqref{eq:unearL} $M_1<\varsigma^2x^2M_2$, and therefore $|\hat\Pi_\varphi|<\varsigma x\,|\hat\Pi_x|$. This is $\Theta<0$ for $v=0$.

(iv) For $v>0$ it is enough that $A\sqrt n\,\frac{3+\varsigma^2}{1+\varsigma^2}<2\sqrt{R_L^3(1+\varsigma^2)/x}$. As $\gamma/\epsilon^3\le\gamma/(1-d)^3\le3$ and $R_L\le1$, we have $\hat b''\le2\cdot0.97^{-3}+1+6<9.2$ on $[x,1]$, and $n\le2(\hat b(x)-\hat b(1))\le9.2\cdot0.03^2<0.0083$. The left side is less than $0.68\cdot0.0912\cdot3<0.19$, and the right side is at least $2\cdot4.5^{-1/2}>0.94$. \qed

\subsection{Remarks}\label{sec:uremarks}
\begin{remark}[Hill's lunar problem]\label{rem:uhill}
All quantities in this section are regular at $\kappa=0$, where also $d=\kappa R_L=0$, and this value belongs to all three lists and to the boxes of Lemma~\ref{lem:usize}. With Lemma~\ref{lem:hill}(1) in place of Lemma~\ref{lem:disc}, and with the coordinates described in the remark on Hill's problem in Section~\ref{sec:bremarks}, the same proof gives Theorem~\ref{thm:unique} for Hill's lunar problem and every $\Gamma>3^{4/3}$.
\end{remark}
\section{Stability of the retrograde orbit}\label{sec:stable}

\subsection{Statement}
Let $\bar B=\bar B_C$ be the retrograde orbit of Theorem~\ref{thm:unique}. We call it \emph{stable} if for every neighbourhood $\mathcal V$ of it in the phase space of the planar problem there is a neighbourhood $\mathcal V'$ such that every orbit that starts in $\mathcal V'$ stays in $\mathcal V$ for all positive and negative times. The orbits that start in $\mathcal V'$ may have any Jacobi constant close to $C$.

\begin{theorem}\label{thm:stable}
Let $\mu\in(0,1)$ and $C>C_{L_1}(\mu)$.
\begin{enumerate}
\item $\bar B$ is stable.
\item On the energy surface of $\bar B$ every neighbourhood of $\bar B$ contains invariant two-dimensional tori around $\bar B$ that fill a set of positive measure.
\item On the energy surface of $\bar B$ every neighbourhood of $\bar B$ contains infinitely many periodic orbits without collision along which $\dot\varphi<0$ at all times.
\end{enumerate}
\end{theorem}

This is Theorem~\ref{thm:main}. By classical theorems it is enough to know two numbers of the return map of $\bar B$: the angle $\omega$ by which it turns at the fixed point, and the coefficient $\mathcal T$ that says how this angle changes with the distance. We need $0<\omega<\tfrac\pi2$ and $\mathcal T\ne0$. Both numbers tend to $0$ for $C\to\infty$. In Section~\ref{sec:spoincare} we therefore choose coordinates in which the small factors can be split off by hand and $C=\infty$ is an ordinary point. The two inequalities that remain are between numbers of order one. They are proved in interval arithmetic for all $\mu$ and all $C$ at once (Section~\ref{sec:sbox}, Appendix~\ref{app:stability}). Section~\ref{sec:scurves} deduces the theorem.

For large $C$ the stability and the tori are due to Kummer \cite[p.~1335]{Kummer1979}. Around the lighter primary stability was observed numerically for all mass ratios and also for small $C$ \cite{Benest1974,Benest1977}. Computer-assisted proofs of KAM stability for single periodic orbits were given by Kapela and Sim\'o \cite{KapelaSimo2017}. Part~2 of the supplement shows without the computation of Appendix~\ref{app:stability} that the theorem holds, for each $\mu$, for all but finitely many $C>C_{L_1}(\mu)$.

\subsection{The twist coefficient}
In this subsection $F$ is a real analytic local diffeomorphism of $\mathbb{C}=\mathbb{R}^2$ with $F(0)=0$ that preserves an analytic density without zeros. We suppose that $dF(0)$ is the multiplication by $\lambda$, where $|\lambda|=1$ and $\lambda^j\ne1$ for $j=1,2,3$.

\begin{lemma}\label{lem:stwist}
Let $F(z)=\lambda z+\mathsf az^2+\mathsf bz\bar z+\mathsf c\bar z^2+\mathsf dz^2\bar z+\cdots$, where the dots stand for the other terms of order three and for terms of higher order.
\begin{enumerate}
\item There is exactly one homogeneous quadratic polynomial $h=h_1z^2+h_2z\bar z+h_3\bar z^2$ such that $(\mathrm{id}+h)^{-1}\circ F\circ(\mathrm{id}+h)$ has no terms of order two, namely
\[
h_1=\frac{\mathsf a}{\lambda^2-\lambda},\qquad h_2=\frac{\mathsf b}{1-\lambda},\qquad h_3=\frac{\mathsf c}{\bar\lambda^2-\lambda}.
\]
The new coefficient of $z^2\bar z$ is $\mathsf d+2\mathsf ah_2+\mathsf b(h_1+\bar h_2)+2\mathsf c\bar h_3$.
\item This coefficient is $i\lambda\mathcal T$ with a real number $\mathcal T=\mathcal T(F)$, the \emph{twist coefficient}. If also $\lambda^4\ne1$, there is a polynomial change of coordinates, tangent to the identity, after which
\begin{equation}\label{eq:snormal}
F(z)=\lambda z\,(1+i\mathcal T|z|^2)+O(|z|^4).
\end{equation}
\item Let $F'$ be another map as above, with $\lambda'$ in place of $\lambda$. If $g\circ F=F'\circ g$ with an analytic local diffeomorphism $g$, $g(0)=0$, then $\mathcal T(F)\ne0$ if and only if $\mathcal T(F')\ne0$.
\end{enumerate}
\end{lemma}
\begin{proof}
(1) Let $\tilde F=\lambda z+g_3+O(|z|^4)$ be the new map. In $F\circ(\mathrm{id}+h)=(\mathrm{id}+h)\circ\tilde F$ the terms of order two are $\lambda h(z)+\mathsf az^2+\mathsf bz\bar z+\mathsf c\bar z^2=h(\lambda z)$. This determines $h$; note that $|\bar\lambda^2-\lambda|=|1-\lambda^3|$. The terms of order three on the right side are $g_3$. On the left side $\mathsf a(z+h)^2$, $\mathsf b\,|z+h|^2$ and $\mathsf c(\bar z+\bar h)^2$ contribute $2\mathsf azh$, $\mathsf b(z\bar h+\bar zh)$ and $2\mathsf c\bar z\bar h$, and this gives the coefficient of $z^2\bar z$.

(2) The map $\tilde F$ preserves an analytic density $\omega$ with $\omega(0)\ne0$. Write its coefficient of $z^2\bar z$ as $i\lambda\mathcal T$ with $\mathcal T\in\mathbb{C}$. The Jacobian of $\tilde F$ is $|\partial_z\tilde F|^2-|\partial_{\bar z}\tilde F|^2=1+2\operatorname{Re}(\bar\lambda\,\partial_zg_3)+O(|z|^3)$, and its coefficient of $z\bar z$ is $4\operatorname{Re}(i\mathcal T)$. The coefficients of $z\bar z$ in $\omega\circ\tilde F$ and in $\omega$ are equal, because $\tilde F=\lambda z+O(|z|^3)$. As $(\omega\circ\tilde F)\cdot\mathrm{Jac}=\omega$ and the Jacobian has no terms of order one, $\operatorname{Re}(i\mathcal T)=0$. The other terms of order three, $z^3$, $z\bar z^2$ and $\bar z^3$, are removed by a substitution $\mathrm{id}+h'$ with $h'$ homogeneous of order three. Its denominators are $\lambda^3-\lambda$, $\bar\lambda-\lambda$ and $\bar\lambda^3-\lambda$, which are not zero if $\lambda^2\neq1$ and $\lambda^4\ne1$. This does not change the coefficient of $z^2\bar z$.

(3) By (1) we may assume that $F$ and $F'$ have no terms of order two. If $g$ reverses the orientation, we replace $F'(z)$ by $\overline{F'(\bar z)}$ and $g$ by $\bar g$; this changes $\mathcal T(F')$ into $-\mathcal T(F')$. So let $g$ preserve the orientation. The linear map $dg(0)$ conjugates the rotation by $\lambda$ to the rotation by $\lambda'$ and preserves the orientation, hence $\lambda'=\lambda$. As $\lambda$ is not real, a linear map that commutes with it is complex linear. So $g(z)=\gamma z+g_2+g_3+\cdots$ with $\gamma\in\mathbb{C}\setminus\{0\}$ and homogeneous $g_j$ of order $j$. The terms of order two give $g_2(\lambda z)=\lambda g_2(z)$, hence $g_2=0$ as in (1). In the terms of order three the contributions of $g_3$ to the coefficient of $z^2\bar z$ are equal on both sides, and there remains $\gamma\, i\lambda\mathcal T(F)=i\lambda\mathcal T(F')\,\gamma|\gamma|^2$.
\end{proof}

If the differential of a map at the fixed point is only conjugate to the multiplication by $\lambda$, we first introduce a linear coordinate in which it is this multiplication. By (3) the condition $\mathcal T\neq0$ depends neither on this choice nor on the section on which a return map is taken.

\subsection{Coordinates in which Kepler's motion is a rotation}\label{sec:spoincare}
We start from Hill's variables $(\xi,\eta)$ of Section~\ref{sec:hill}. The map $(\xi,\eta)\mapsto(\bar\xi,\bar\eta)$ is symplectic, and since $T_\kappa$ is even in $\xi_2$, it changes only the sign of $\xi\wedge\eta$. After it $\bar B$ turns counterclockwise, and the Hamiltonian is
\[
H=\tfrac12|\eta|^2-\frac1{|\xi|}+\xi\wedge\eta-c\,T_\kappa(\xi)=-\tfrac12\Gamma ,\qquad c=1-\kappa^3 .
\]
Let $\Lambda^2$ be the semi-major axis, $\mathsf g$ the direction of the pericentre and $t$ the mean longitude of the Kepler ellipse that belongs to $(\xi,\eta)$. Poincar\'e's variables $\Lambda$, $t$ and $(2\Lambda-2\,\xi\wedge\eta)^{1/2}e^{i\mathsf g}$ are canonical and analytic also at the circular motions, and in them
$H=-\tfrac1{2\Lambda^2}+\xi\wedge\eta-cT_\kappa$. We put
\begin{equation}\label{eq:sscale}
\ell_0=\frac2k,\quad\varepsilon=\ell_0^3,\quad\delta=\kappa\ell_0^2,\qquad \Lambda=\ell_0(1+\varepsilon w),\quad \bigl(2\Lambda-2\,\xi\wedge\eta\bigr)^{1/2}e^{i\mathsf g}=\sqrt{\ell_0}\,x,\quad \xi=\ell_0^2\hat\xi ,
\end{equation}
with $w\in\mathbb{R}$ and $x\in\mathbb{C}$. By \eqref{eq:k}, $-\tfrac12\Gamma=-\tfrac1{2\ell_0^2}+\ell_0$, so $\ell_0$ is the value of $\Lambda$ on the circular orbit for $c=0$. By \eqref{eq:T}, $T_\kappa(\xi)=\ell_0^4T_\delta(\hat\xi)$. So $H=-\tfrac12\Gamma$ becomes, after division by $\ell_0$,
\begin{equation}\label{eq:senergy}
\frac{w\,(1+\frac12\varepsilon w)}{(1+\varepsilon w)^2}+\varepsilon w-\tfrac12|x|^2-\varepsilon c\,T_\delta(\hat\xi)=0 ,
\end{equation}
where $\hat\xi$ is an analytic function of $(x,t,\varepsilon w)$, given in \eqref{eq:skepler}. For $|x|\le0.05$ this equation has exactly one solution $w=w(x,t)$ with $|\varepsilon w|\le0.1$, and there the derivative of the left side with respect to $w$ is greater than $\tfrac12$ (Appendix~\ref{app:stability}). This derivative is $\ell_0^3\,\partial H/\partial\Lambda=\ell_0^3\,\dot t$. So $t$ increases along the orbits and can serve as time. The equation of motion on the energy surface is then $dx/dt=i\varepsilon\,\nabla w(x,t)$ with $\nabla=\partial_{x_1}+i\partial_{x_2}$. As $w=\tfrac12|x|^2+O(\varepsilon)$, it has the form
\begin{equation}\label{eq:sxflow}
\frac{dx}{dt}=i\varepsilon\,\bigl(x+\varepsilon\,g(x,t)\bigr) ,
\end{equation}
where $g$ has period $2\pi$ in $t$ and is analytic in $x$, $t$ and the parameters $\kappa$ and $\ell_0$, \emph{also at $\kappa=0$ and at $\ell_0=0$}. Everything except the rotation $i\varepsilon x$ has the factor $\varepsilon^2$, and this is the point of the coordinates.

Let $x(t)$ be a solution with period $2\pi$. The return map
\begin{equation}\label{eq:smap}
x(0)\longmapsto x(2\pi)
\end{equation}
near its fixed point preserves the area, because the equation of motion is Hamiltonian. If its multipliers at the fixed point are $e^{\pm i\omega}$ with $0<\omega<\pi$, then there is a complex coordinate on the section that is zero at the fixed point, preserves the area, and in which the differential of the map is the multiplication by $\lambda=e^{i\omega}$. By the last line in the proof of Lemma~\ref{lem:stwist} the twist coefficient $\mathcal T$ is the same in all these coordinates, since there $|\gamma|=1$. The map differs from the rotation by $2\pi\varepsilon$ only by terms with the factor $\varepsilon^2$, and the denominators in Lemma~\ref{lem:stwist}(1) have one factor $\varepsilon$ each. We put
\[
\mathcal T=\varepsilon^2\tau .
\]
The numbers $\omega/\varepsilon$ and $\tau$ are of order one, also for $\ell_0\to0$.

\subsection{Two inequalities for all parameters}\label{sec:sbox}
\begin{proposition}\label{prop:sbox}
Let $0\le\kappa\le1$ and $0<\ell_0\le\bigl(2+0.28\,(1-\kappa^3)\bigr)^{-1}$. There is $x_0\in\mathbb{R}$ such that the solution of \eqref{eq:sxflow} with $x(0)=x_0$ has period $2\pi$ and the following holds.
\begin{enumerate}
\item[(a)] The multipliers of \eqref{eq:smap} at $x_0$ are $e^{\pm i\omega}$ with $0<\frac\omega{2\pi}\le0.1142$, and $6.61<\tau<9.64$.
\item[(b)] $|x|<0.05$ and $|\varepsilon w|<0.1$ along the solution.
\end{enumerate}
\end{proposition}
The proof is in Appendix~\ref{app:stability}. It uses a computer, but no orbit is integrated. The unknown is the family of invariant tori around the solution, written as a power series in the distance up to third order, and $\omega$ and $\tau$ are read off from the two frequencies on the tori. The program solves the equations for the Fourier coefficients of this series approximately, and a contraction argument in interval arithmetic proves that there is an exact solution nearby, with all Fourier modes included. This is done on $1224$ rectangles that cover the set of all $(\kappa,\ell_0)$, for all parameters of a rectangle at once. The rectangles for large $C$ contain $\ell_0=0$, so there is no separate argument for $C\to\infty$. The upper end of $\ell_0$ lies a little beyond the line $C=C_{L_1}$, so that $C_{L_1}$ does not have to be computed.

\begin{proposition}\label{prop:stwo}
Let $\mu\in(0,1)$ and $C>C_{L_1}(\mu)$, and put $\kappa=\mu^{1/3}$, $\ell_0=2/k$. The solution in Proposition~\ref{prop:sbox} belongs to $\bar B$. The map \eqref{eq:smap} is a return map of $\bar B$ for one turn. Its eigenvalues at the fixed point are $e^{\pm i\omega}$ with $0<\omega<0.72$, and its twist coefficient is not zero. In the coordinate $u$ of Theorem~\ref{thm:unique}(3), in which normal vectors turn by $2\pi a$ per turn of the satellite with $\tfrac12<a<1$, this means $a>0.885$.
\end{proposition}
\begin{proof}
By Lemma~\ref{lem:bregion}(e) we have $k>4+0.56\,c$, so $(\kappa,\ell_0)$ is one of the pairs in Proposition~\ref{prop:sbox}. Consider the orbit $\gamma$ of the satellite that belongs to the solution. By (b) the eccentricity of the Kepler ellipse is at most $|x|(1+\varepsilon w)^{-1/2}<0.053$ at all times, so that
\[
0<|\xi|\le1.053\,\Lambda^2\le1.053\cdot1.21\,\ell_0^2<0.32<0.6<R_L ,
\]
where the last step is $R_L^{-3}\le4.5$, see \eqref{eq:Lam}. By Lemma~\ref{lem:bregion}(a) $\gamma$ lies in $\mathcal K_C$, and it has no collision. In the coordinates before the reflection $\xi\wedge\eta=-\Lambda+\tfrac12\ell_0|x|^2<0$, and since $\xi\wedge\eta=|\xi|^2(1+\dot\varphi)$, we have $\dot\varphi<-1$ along $\gamma$. While $t$ increases by $2\pi$, $-\varphi$ increases by $2\pi$ as well, because for an eccentricity below $0.053$ the polar angle and the mean longitude differ by less than $\pi$. So $\varphi$ changes by $-2\pi$ in one period, and $\gamma=\bar B$ by Theorem~\ref{thm:unique}(2).

As $\dot t>0$, \eqref{eq:smap} is the return map of a transverse section. By (a), $0<\omega\le2\pi\cdot0.1142<0.72$, and the twist coefficient is $\varepsilon^2\tau\ne0$. The return maps of two sections have the same eigenvalues, so $\cos2\pi a=\cos\omega$, and $\tfrac12<a<1$ gives $a=1-\tfrac\omega{2\pi}>0.885$.
\end{proof}

\begin{figure}[!ht]
\centering
\includegraphics[width=0.92\textwidth]{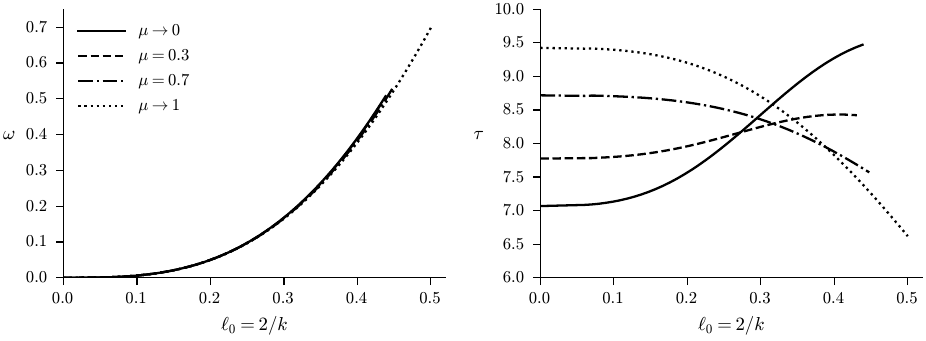}
\caption{The angle $\omega$ of the return map (left) and the twist coefficient $\tau$ (right) as functions of $\ell_0=2/k$, from $C=\infty$ at $\ell_0=0$ to $C=C_{L_1}$ at the end of each curve. For the two limits the mass ratios $\mu=10^{-9}$ and $\mu=1-10^{-6}$ were used. The values at $\ell_0=0$ are those of Remark~\ref{rem:slarge}.}\label{fig:rotation}
\end{figure}

Figure~\ref{fig:rotation} shows numerical values of $\omega$ and $\tau$. They lie within the bounds of Propositions~\ref{prop:sbox} and~\ref{prop:stwo}.

\begin{remark}[large $C$, and the factor $3+\mu$]\label{rem:slarge}
For $\ell_0\to0$ one finds $\tau$ by hand. At $\varepsilon=\delta=0$ the mean of $T_0(\hat\xi)=\tfrac32\hat\xi_1^2-\tfrac12|\hat\xi|^2$ over $t$, for fixed $x$ and up to terms that turn with twice the angle $\mathsf g$, is $\tfrac14(1+\tfrac32e^2)$ with $e^2=|x|^2-\tfrac14|x|^4$. With $J=\tfrac12|x|^2$ the mean of $w$ is therefore, by \eqref{eq:senergy},
\[
J+\varepsilon\Bigl(\tfrac32\bigl(1-\tfrac c4\bigr)J^2+\mathrm{const}\cdot J+\mathrm{const}\Bigr)
\]
up to smaller terms. Hence $\tau\to3\pi(1-\tfrac c4)=\tfrac34\pi\,(3+\mu)$ and $\mathcal T=\tfrac34\pi(3+\mu)\,\Gamma^{-3}(1+o(1))$ for $C\to\infty$. To the factor $3+\mu$ Kepler's problem in the rotating frame contributes $4$ and the tide $-(1-\mu)$. It is also the factor $\tfrac32\bigl(1-\tfrac14(1-\mu)\bigr)$ of Kummer \cite[p.~1348]{Kummer1979}. The value $-3\pi\,(3+\mu)\,\Gamma^{-3}$ in Part~2 of the supplement is the same in another normalisation, since the coordinate there is half as long and has the opposite orientation. We use neither his result nor this remark.
\end{remark}

\subsection{Invariant curves}\label{sec:scurves}
We use three theorems from the literature. The first gives single invariant curves and says nothing about their measure. That the invariant curves around an elliptic fixed point with nonzero twist fill a set of positive measure is classical in KAM theory. For this we use a theorem of Fayad and Krikorian, which is stronger than necessary, because its hypotheses are just what the first theorem provides. The theorem on invariant curves is due to Moser \cite{Moser1962}. We need it for analytic maps and in the form of Siegel and Moser, in which the bound for the error is proportional to the twist. Let $(\vartheta,\rho)\in\mathbb{R}/2\pi\mathbb{Z}\times[\rho_1,\rho_1+1]$. A map of this annulus into $\mathbb{R}/2\pi\mathbb{Z}\times\mathbb{R}$ has the \emph{intersection property} if every closed curve that is a graph $\rho=\rho(\vartheta)$ meets its image.

\begin{theorem}[Siegel, Moser {\cite[\S\S32, 33; pp.~227--228 and 242--244]{SiegelMoser1971}}]\label{thm:moser}
Let $\mathcal U\subset\mathbb{C}$ be a neighbourhood of $[\rho_1,\rho_1+1]$ and $\epsilon>0$. There is $\epsilon'>0$ such that the following holds for all $s\in(0,1]$ and all $\alpha_0\in\mathbb{R}$. Let
\[
(\vartheta,\rho)\longmapsto\bigl(\vartheta+\alpha_0+s\rho+f(\vartheta,\rho),\ \rho+g(\vartheta,\rho)\bigr)
\]
have the intersection property, where $f$ and $g$ are real for real arguments, have period $2\pi$ in $\vartheta$, and are analytic with $|f|+|g|<s\,\epsilon'$ for $|\operatorname{Im}\vartheta|<1$, $\rho\in\mathcal U$. Then there are $\omega\in\alpha_0+s\,(\rho_1,\rho_1+1)$ and an invariant curve $\vartheta=\zeta+\mathsf u(\zeta)$, $\rho=\mathsf v(\zeta)$ on which the map is $\zeta\mapsto\zeta+\omega$. Here $\omega/2\pi$ is a Diophantine number, and $\mathsf u$ and $\mathsf v$ are real for real $\zeta$, have period $2\pi$, and are analytic with $|\mathsf u|+|\mathsf v-(\omega-\alpha_0)/s|<\epsilon$ for $|\operatorname{Im}\zeta|<\tfrac12$.
\end{theorem}
In the book $\alpha_0=0$ at first. The constant is admitted on p.~244, where $\rho$ is replaced by $\rho+\alpha_0/s$. The bound $\epsilon'$ does not depend on $\alpha_0$, because the position of the interval enters the proof only through the choice of $\omega$ with (33;10), and every interval of length $s$ contains such numbers with the same constants (pp.~242--243).

\begin{theorem}[Birkhoff's fixed point theorem, {\cite[\S24, pp.~174--178]{SiegelMoser1971}}]\label{thm:birk}
Let $F$ be a real analytic local diffeomorphism of $\mathbb{R}^2$ that preserves the area and has the fixed point $0$, with eigenvalues $\lambda$ and $\bar\lambda$, $|\lambda|=1$, $\lambda^j\ne1$ for $1\le j\le4$, and $\mathcal T(F)\ne0$. Let $\mathcal W$ be a neighbourhood of $0$. For every sufficiently large $n$ there is a point $z\ne0$ with $F^n(z)=z$ and $F^j(z)\in\mathcal W$ for all $j$.
\end{theorem}
The book states the condition on the twist for an area-preserving normal form (pp.~225--226). By Lemma~\ref{lem:stwist}(3) it does not matter in which normal form the twist coefficient is computed.

\begin{theorem}[Fayad, Krikorian {\cite[Thms.~1, 3]{FayadKrikorian2009}}]\label{thm:fk}
Let $F$ be a smooth diffeomorphism of $\mathbb{R}\times\mathbb{R}/2\pi\mathbb{Z}$ that is homotopic to the identity and has the intersection property for all closed curves that are not contractible. Suppose that $\{0\}\times\mathbb{R}/2\pi\mathbb{Z}$ is invariant under $F$ and that $F$ has a Diophantine rotation number on it. Then the smooth closed curves around the annulus that are invariant under $F$ fill a set of positive measure.
\end{theorem}

Let now $\mu\in(0,1)$, $C>C_{L_1}(\mu)$, and let $P_{C'}$ be the return map \eqref{eq:smap} for the Jacobi constants $C'$ near $C$, in the coordinate $x$. Its fixed point depends analytically on $C'$, because $1$ is not an eigenvalue of $dP_C$, and so do, by the formulas of Lemma~\ref{lem:stwist}(1), the multiplier $\lambda$, the twist coefficient and the coordinates in which $P_{C'}$ has the form \eqref{eq:snormal}. By Proposition~\ref{prop:stwo} we have $\lambda^j\ne1$ for $1\le j\le4$ and $\mathcal T\ne0$ at $C$, hence also for all $C'$ near $C$.

\begin{lemma}\label{lem:suniform}
There are a compact interval $\mathcal I\subset(C_{L_1},\infty)$ with $C$ in its interior, complex coordinates $z$ on the section, zero at the fixed point, that depend analytically on $C'\in\mathcal I$, and $r_0>0$ with the following property. For $0<r\le r_0$ and $C'\in\mathcal I$ the map $P_{C'}$ has two invariant curves that are analytic graphs over the angle $\arg z$, one in $\{r^2<|z|^2<4r^2\}$ and one in $\{4r^2<|z|^2<7r^2\}$. On them it is conjugate to rotations by two different angles, and divided by $2\pi$ these angles are Diophantine numbers.
\end{lemma}
\begin{proof}
For $C'$ in a small interval $\mathcal I$ there are coordinates $z$, analytic in $C'$, in which $P_{C'}$ has the form \eqref{eq:snormal} with $\lambda=e^{i\alpha_0}$, and $|\mathcal T|$ has a positive lower bound. If $\mathcal T<0$, we replace $z$ by $\bar z$, which changes the signs of $\alpha_0$ and $\mathcal T$. Let $\mathcal T>0$.

Put $z=r\sqrt\rho\,e^{i\vartheta}$, where $\rho$ is close to $[2,3]$ or to $[5,6]$. Since $\log(1+i\mathcal Tr^2\rho)=i\mathcal Tr^2\rho+O(r^4)$ and the remainder in \eqref{eq:snormal} is $O(r^4)$, the map is
\begin{equation}\label{eq:sscaled}
\vartheta\mapsto\vartheta+\alpha_0+r^2\mathcal T\rho+r^3f_r(\vartheta,\rho),\qquad \rho\mapsto\rho+r^3g_r(\vartheta,\rho) .
\end{equation}
This holds also for complex $\vartheta$ with $|\operatorname{Im}\vartheta|<1$ and $\rho$ in a small complex neighbourhood of the two intervals. There $z=r\sqrt\rho\,e^{i\vartheta}$ and $\bar z$, which becomes $r\sqrt\rho\,e^{-i\vartheta}$, are independent variables of size $O(r)$, the power series of the map in them converge for small $r$, and $f_r$ and $g_r$ are bounded uniformly in $r$ and $C'\in\mathcal I$.

We apply Theorem~\ref{thm:moser} with $s=r^2\mathcal T$, with $\epsilon=\tfrac14$, and with $\rho_1=2$ and $\rho_1=5$. The errors divided by $s$ are $O(r)$, so their bound holds for all small $r$ and all $C'\in\mathcal I$. The intersection property holds because $P_{C'}$ preserves the area, and a closed curve around the fixed point and its image enclose the same area. We obtain two invariant curves, with $\tfrac74<\rho<\tfrac{13}4$ on the first and $\tfrac{19}4<\rho<\tfrac{25}4$ on the second. By Cauchy's estimate $|\mathsf u'|\le\tfrac12$ for real $\zeta$, so $\zeta\mapsto\vartheta=\zeta+\mathsf u(\zeta)$ is an analytic diffeomorphism of the circle, and the curves are graphs. The two angles lie in $\alpha_0+s(2,3)$ and $\alpha_0+s(5,6)$. They are different modulo $2\pi$ if $4s<2\pi$.
\end{proof}

\begin{proof}[Proof of Theorem~\ref{thm:stable}(1)]
Let $r\le r_0$ and $C'\in\mathcal I$. The region inside the second curve of Lemma~\ref{lem:suniform} contains $\{|z|<2r\}$, lies in $\{|z|<3r\}$, and is invariant under $P_{C'}$. Hence every orbit of $P_{C'}$ that starts in $\{|z|<2r\}$ stays in $\{|z|<3r\}$ for all positive and negative times.

Given $\mathcal V$, choose $r$ and then an interval $\mathcal I'\subset\mathcal I$ around $C$ so small that for all $C'\in\mathcal I'$ the orbits of the flow that start on the section in $\{|z|<3r\}$ stay in $\mathcal V$ until they return to the section, for positive and for negative times. The orbits that start on the section in $\{|z|<2r\}$ for some $C'$ in the interior of $\mathcal I'$, followed until they return, fill a neighbourhood $\mathcal V'$ of $\bar B$ in the phase space, because the flow is transverse to the section on every energy surface. All these orbits stay in $\mathcal V$.
\end{proof}

\begin{proof}[Proof of Theorem~\ref{thm:stable}(2)]
Let $r\le r_0$, let $\mathcal J$ be the first and $\mathcal J'$ the second curve of Lemma~\ref{lem:suniform} for $C'=C$. The open region $\mathcal E$ inside $\mathcal J'$ without the fixed point is invariant under $P_C$, and a diffeomorphism takes it to $\mathbb{R}\times\mathbb{R}/2\pi\mathbb{Z}$ and $\mathcal J$ to $\{0\}\times\mathbb{R}/2\pi\mathbb{Z}$. On $\mathcal E$ the map $P_C$ is homotopic to the identity, and it maps each of the two ends to itself. On $\mathcal J$ its rotation number is Diophantine.

The map $P_C$ has the intersection property on $\mathcal E$ for all closed curves $\gamma$ in $\mathcal E$ that are not contractible, also if they are not simple. Let $\gamma'=P_C(\gamma)$ and suppose that $\gamma\cap\gamma'=\emptyset$. Let $\mathcal G_-$ be the component of $\mathcal E\setminus\gamma$ that contains a neighbourhood of the inner end, and $\mathcal G_+$ the one for the outer end. They are different, because $\gamma$ is not contractible. Their images $\mathcal G_-'$ and $\mathcal G_+'$ are the corresponding components of $\mathcal E\setminus\gamma'$, and they are different too. As the boundaries of $\mathcal G_-$ and $\mathcal G_+$ in $\mathcal E$ are not empty and contained in $\gamma$, the sets $\mathcal G_-\cup\gamma$, $\mathcal G_+\cup\gamma$ and $\mathcal G_-\cup\gamma\cup\mathcal G_+$ are connected. The connected set $\gamma'$ lies in one component of $\mathcal E\setminus\gamma$. If this is neither $\mathcal G_-$ nor $\mathcal G_+$, then $\mathcal G_-\cup\gamma\cup\mathcal G_+$ does not meet $\gamma'$, so that $\mathcal G_-'=\mathcal G_+'$, a contradiction. If $\gamma'\subset\mathcal G_-$, then $\mathcal G_+\cup\gamma$ does not meet $\gamma'$ and is contained in $\mathcal G_+'$. Hence $\mathcal G_-'$ does not meet $\gamma$, and $\mathcal G_-'\subset\mathcal G_-$. The open set $\mathcal G_-\cap\mathcal G_+'$ is not empty, because $\mathcal G_+'$ is a neighbourhood of $\gamma$, which contains boundary points of $\mathcal G_-$, and it does not meet $\mathcal G_-'$. So the area of $\mathcal G_-'$ is smaller than the area of $\mathcal G_-$, which is finite. This is a contradiction, since $P_C$ preserves the area. If $\gamma'\subset\mathcal G_+$, exchange the two ends.

By Theorem~\ref{thm:fk} the smooth invariant curves inside $\mathcal J'$ fill a set of positive measure. The flow carries them around $\bar B$ and forms invariant tori, which fill a set of positive measure on the energy surface. If $r$ is small, they lie in a given neighbourhood of $\bar B$.
\end{proof}

\begin{proof}[Proof of Theorem~\ref{thm:stable}(3)]
Let $\mathcal W$ be a disk on the section around the fixed point that contains no other fixed point of $P_C$. It exists because $1$ is not an eigenvalue. By Theorem~\ref{thm:birk} there is for every large prime number $n$ a point of $\mathcal W$, different from the fixed point, that is fixed by $P_C^{\,n}$ and whose orbit under $P_C$ stays in $\mathcal W$. Its minimal period divides $n$ and is not $1$, so it is $n$. The closed orbit of the flow through this point meets $\mathcal W$ in exactly $n$ points. Different prime numbers therefore give different closed orbits.

If $\mathcal W$ is small, all of them stay in a given neighbourhood of $\bar B$. As $\bar B$ is compact, has no collision and satisfies $\dot\varphi<0$, the same is true for all orbits that stay close enough to it.
\end{proof}

\begin{remark}[Hill's lunar problem]\label{rem:shill}
For $\kappa=0$ the theorem holds for every $\Gamma>3^{4/3}$, with $\Gamma$ in place of $C$. Indeed, the right side of \eqref{eq:k} increases with $k$ and is less than $3^{4/3}$ at $k=4.56=4+0.56\,c$, so Proposition~\ref{prop:sbox} applies. By Lemma~\ref{lem:hill}(1) the radius $0.32$ is less than $\varrho=3^{-1/3}$, which replaces $R_L$ in the proof of Proposition~\ref{prop:stwo}, and Theorem~\ref{thm:unique} holds by Remark~\ref{rem:uhill}.
\end{remark}
\section{Dynamical convexity}\label{sec:dynconv}

\subsection{Statement}
On $\mathcal L$ the planes transverse to the flow, $T\mathcal L/\mathbb{R} X$, form a trivial bundle, and its positive global frames are homotopic to each other. So it makes sense to say by which angle a transverse vector turns along a closed orbit. If every vector turns by more than $2\pi n$, the Conley--Zehnder index, extended to degenerate orbits as in \cite[Section~3]{HWZ1998}, is at least $2n+1$. The flow is \emph{dynamically convex} if every closed orbit on $\mathcal L$ has index at least $3$. These orbits are the lifts of the contractible closed orbits on $M\cong\mathbb{RP}^3$.

\begin{theorem}\label{thm:dynconv}
Let $\mu\in(0,1)$ and $C>C_{L_1}(\mu)$, and let $B$ be oriented by the flow. Let $\gamma\ne B$ be a closed orbit on $\mathcal L$, possibly run through several times. Then $\operatorname{lk}(\gamma,B)\ge1$, and along $\gamma$ every transverse vector turns by more than $2\pi\operatorname{lk}(\gamma,B)$. Hence the index of $\gamma$ is at least $2\operatorname{lk}(\gamma,B)+1$. The index of $B$ is $3$, and the index of its iterates is at least $3$. In particular the flow is dynamically convex.
\end{theorem}

This contains Theorem~\ref{thm:mainconvex}. The cases known before are described in Section~\ref{sec:earlier}. The theorem gives the hypothesis of two published results on dynamically convex flows.

\begin{corollary}\label{cor:Pbook}
Let $\mu\in(0,1)$ and $C>C_{L_1}(\mu)$. On $M$ the symmetric orbit $P$ of Corollary~\ref{cor:symmetric}(1) is the binding of a rational open book whose pages are disk-like global surfaces of section.
\end{corollary}
\begin{proof}
A closed orbit on $M\cong\mathbb{RP}^3$ is $2$-unknotted if it bounds a disk in the same way as $\bar B$ bounds the pages in Theorem~\ref{thm:birkhoff}: the disk is embedded in its interior, and its boundary covers the orbit twice. By \cite[Cor.~1.8]{HryniewiczSalomao2016} every $2$-unknotted closed orbit of a dynamically convex flow on $\mathbb{RP}^3$ with rational self-linking number $-\tfrac12$ is the binding of such an open book. No nondegeneracy is required. By Theorem~\ref{thm:dynconv} it remains to verify the two conditions on $P$, and for this we use only that $P$ crosses every page of the open book of $\bar B$ exactly once.

\emph{$P$ is $2$-unknotted.} Let $\bar\vartheta:M\setminus\bar B\to\mathbb{R}/\pi\mathbb{Z}$ be the map induced by $\vartheta$. It is a fibration whose fibres are open disks, and $P$ is a section of it. Let $B'_\epsilon$ be the curve $u=u_B+\epsilon$ in $\mathcal L$, for a small $\epsilon>0$, with $\theta$ increasing. Near $B$ we have $\vartheta=\theta+\arg(u-u_B)$, so $B'_\epsilon$ is a section of $\vartheta$, and since it is invariant under $\sigma$, its image in $M$ is a section of $\bar\vartheta$. Any two sections of $\bar\vartheta$ are isotopic through sections. Hence $P$ is isotopic to the image of $B'_\epsilon$, and for $\epsilon\to0$ the latter is isotopic to $\bar B$ with the opposite orientation. As $\bar B$ is $2$-unknotted by Theorem~\ref{thm:birkhoff}, so is $P$.

\emph{The self-linking number.} Let $\tilde P$ be the lift of $P$ to $\mathcal L\cong S^3$. Its self-linking number is the linking number of $\tilde P$ with a copy that is pushed off in the direction of a global frame vector of the contact planes $\ker\lambda$. Along the flow these planes are identified with $T\mathcal L/\mathbb{R} X$ and with the tangent planes of the pages, so we may push $\tilde P$ off inside the pages. During an isotopy through sections of $\vartheta$ the pushed-off curve can be chosen as a section that is disjoint from the moving one, and the linking number does not change. So we can compute it for $B'_\epsilon$ with small $\epsilon$. In the proof of Proposition~\ref{prop:dccrit} we show that along $B$ the frame vector $e_1$, seen in the $u$-plane, has winding number $0$ relative to a constant direction. The curve pushed off from $B'_\epsilon$ is therefore isotopic to $B'_{2\epsilon}$ in the complement of $B'_\epsilon$. Finally $\operatorname{lk}(B'_\epsilon,B'_{2\epsilon})=-\operatorname{lk}(B,B'_{2\epsilon})=-1$, because $B'_\epsilon$ is isotopic to $B$ with the opposite orientation in the complement of $B'_{2\epsilon}$, and $B'_{2\epsilon}$ crosses each page once in the positive direction.

Thus $\tilde P$ has self-linking number $-1$. On $M$ the rational self-linking number is $\tfrac14$ of the intersection number of the $2$-disk with the pushed-off copy of $P$, where this copy is run through twice \cite[Section~2.2]{HryniewiczSalomao2016}. The disk and the copy lift to $\mathcal L$, where they meet with intersection number $-1$, and this gives $\tfrac14\cdot2\cdot(-1)=-\tfrac12$.
\end{proof}
The same computation gives the self-linking number $-\tfrac12$ for $\bar B$. Theorem~\ref{thm:dynconv} and \cite[Cor.~1.8]{HryniewiczSalomao2016} therefore give part (2) of Theorem~\ref{thm:birkhoff} again, see Section~\ref{sec:ideaC}.

\begin{corollary}\label{cor:annulus}
Let $\mu\in(0,1)$ and $C>C_{L_1}(\mu)$. On $M$ the retrograde orbit and the symmetric orbit of Corollary~\ref{cor:symmetric}(1) form the binding of an open book whose pages are annulus-like global surfaces of section.
\end{corollary}
For $\mu$ near $0$, $\tfrac12$ and $1$ the annulus-like surfaces of section are already due to Liu and Salom\~ao \cite[Thm.~1.16(iii)]{LiuSalomao2025}, \cite[Thm.~1.1(ii)]{LiuSalomaoNecks2026}, who have them in Hill's lunar problem below the critical energy as well \cite[Thm.~2.1(ii)]{LiuSalomaoHill2026}.
\begin{proof}
This is \cite[Thm.~1.17]{HryniewiczSalomaoWysocki2023}. The hypothesis is dynamical convexity, which holds by Theorem~\ref{thm:dynconv}. The second orbit in that theorem may be any closed orbit that belongs to a fixed point of the first return map of a disk-like global surface of section bounded by the retrograde orbit. The symmetric orbit is of this kind, because it crosses every page of the open book on $M$ in Theorem~\ref{thm:birkhoff} exactly once.
\end{proof}

\subsection{The criterion}\label{sec:dccrit}
The idea is to compare two speeds. The angle $\arg W_*$ increases along a closed orbit $\gamma\ne B$ by $2\pi\operatorname{lk}(\gamma,B)$. If transverse vectors turn faster than this angle, up to a term whose mean is zero, the theorem follows, and nothing has to be known about $\gamma$.

Let $z=\kappa^{1/2}Z$, $w=\kappa^{3/2}\hat w$, so that $W=\kappa^{3/2}(\hat w+ikZ)$ and $|Z|^2=R$, and let
\begin{equation}\label{eq:dcK}
\hat K=\kappa^{-3}K=\tfrac12|\hat w|^2+2\Gamma|Z|^2-4-2|Z|^2\operatorname{Im}(\bar Z\hat w)-4c\,|Z|^2\,T_\kappa(Z^2).
\end{equation}
For a constant $m>0$ that may depend on $\mu$ and $C$ we use the coordinates $(\tilde z,\tilde w)=(\sqrt m\,Z,\hat w/\sqrt m)$ and the Euclidean metric of $\mathbb{R}^4=\mathbb{C}^2$ in them. Put $\mathsf I(\tilde z,\tilde w)=(\tilde w,-\tilde z)$, $\mathsf J(\tilde z,\tilde w)=(i\tilde z,-i\tilde w)$. These maps are orthogonal, their squares are $-1$, they anticommute, and $X=\mathsf I\nabla(\tfrac14\hat K)$. Let $\mathsf H$ be the Hessian of $\tfrac14\hat K$ and $\nu=\nabla\hat K/|\nabla\hat K|$. Then $e_0=\mathsf I\nu$ is the direction of the flow, and $e_1=\mathsf J\nu$, $e_2=\mathsf I\mathsf J\nu$ are a global frame of the planes transverse to it in $T\mathcal L$. Put
\begin{equation}\label{eq:dcS}
\mathsf S_{ij}=\langle e_i,\mathsf He_j\rangle+\delta_{ij}\langle e_0,\mathsf He_0\rangle\qquad(i,j=1,2).
\end{equation}

\begin{lemma}\label{lem:dcturn}
Let $y$ be a solution of the linearised flow, tangent to $\mathcal L$, and $v=\langle y,e_1\rangle+i\langle y,e_2\rangle$. Then $Xv=i\,\mathsf Sv$. So $\arg v$ increases with speed $\langle v,\mathsf Sv\rangle/|v|^2\ge\lambda_{\min}(\mathsf S)$.
\end{lemma}
This formula is due to Grotta-Ragazzo and Salom\~ao \cite{GrottaRagazzoSalomao2006}; see also Chaidez and Edtmair \cite[Prop.~3.10]{ChaidezEdtmair2022}, who write it with the second fundamental form. We give the short proof in our normalisation.
\begin{proof}
Let $y=y_0e_0+v_1e_1+v_2e_2$ and $\mathsf He_0=h_\nu\nu+h_0e_0+h_1e_1+h_2e_2$. We have $Xy=\mathsf I\mathsf Hy$ and $X\nu=\mathsf He_0-h_\nu\nu$. As $\mathsf Je_0=-e_2$, $\mathsf Je_1=-\nu$ and $\mathsf Je_2=e_0$, this gives $Xe_1=\mathsf J(X\nu)=-h_0e_2-h_1\nu+h_2e_0$, and
\[
Xv_1=\langle\mathsf I\mathsf Hy,e_1\rangle+\langle y,Xe_1\rangle=-\langle\mathsf Hy,e_2\rangle+y_0h_2-h_0v_2=-\langle v_1e_1+v_2e_2,\mathsf He_2\rangle-h_0v_2 .
\]
In the same way $Xv_2=\langle v_1e_1+v_2e_2,\mathsf He_1\rangle+h_0v_1$.
\end{proof}

\begin{proposition}\label{prop:dccrit}
Let $g$ be a smooth function on $\mathcal L$, and suppose that
\begin{equation}\label{eq:dcineq}
\lambda_{\min}(\mathsf S)>X\arg W_*+Xg\qquad\text{on }\mathcal L\setminus B .
\end{equation}
Then Theorem~\ref{thm:dynconv} holds.
\end{proposition}
\begin{proof}
\emph{Orbits $\gamma\ne B$.} By Proposition~\ref{prop:angle} $\arg W_*$ increases along $\gamma$, and $W_*$ vanishes exactly on $B$, to first order. So $\arg W_*$ increases by $2\pi n$ with $n=|\operatorname{lk}(\gamma,B)|\ge1$. Here $n=\operatorname{lk}(\gamma,B)$, because the flow crosses the pages in the positive direction. Hence $d\lambda>0$ on them, by Stokes' theorem $\lambda$ has a positive integral over the oriented boundary of a page, and this boundary is $B$ with the direction of the flow. Now integrate \eqref{eq:dcineq} over $\gamma$. The function $g$ returns to its value, and by Lemma~\ref{lem:dcturn} every transverse vector turns by more than $2\pi n$.

\emph{The orbit $B$.} By Theorem~\ref{thm:unique}(3) normal vectors turn along $B$, which covers $\bar B$ twice, by an angle between $2\pi$ and $4\pi$ in the coordinate $u$. We compare this coordinate with the frame. Moving vectors along $X$ into $\{\theta=\mathrm{const}\}$ gives a linear map from the plane of $e_1,e_2$ to the $u$-plane at each point of $B$. It preserves the orientation: $d\lambda(e_1,e_2)>0$ because $e_2=\mathsf Ie_1$, and on $\{\theta=\mathrm{const}\}$ we have $\lambda=-\tfrac12\kappa^2R\,du_1$, hence $d\lambda=\tfrac12\kappa^2\,\partial_{u_2}R\;du_1\wedge du_2$, where $\partial_{u_2}R>0$ by \eqref{eq:udR} for $u_2<k$. So along $B$ we have a loop of linear maps with positive determinant. Its winding number does not depend on $(\mu,C)$, because $B$ depends analytically on $(\mu,C)$ by Theorem~\ref{thm:unique}(3) and the set of these parameters is connected. It is $0$: take $m=k$, which is allowed since all positive global frames are homotopic, and let $C\to\infty$. In the coordinates $\zeta=kZ$ and $\hat w$ the surface $\mathcal L$ tends to the sphere $|\zeta|^2+|\hat w|^2=8$ and $B$ to the circle $\hat w=-i\zeta$. There $e_1$ is a positive multiple of $(i\zeta,-\zeta)$, and in this direction $u=k(\hat w+i\zeta)/\zeta$ changes by a negative multiple of $k$, which is a constant direction. Moving $e_1$ along $X$ does not change this, because $u=0$ along $B$ in the limit. Thus the rotation number of $B$ in the frame lies strictly between $1$ and $2$. The index of $B$ is $3$, and the $j$-th iterate has index at least $2j+1$.
\end{proof}

\subsection{The inequality}\label{sec:dcineq}
Let $\bar d=1-d_1$, the distance of $L_1$ from the other primary. We take
\begin{equation}\label{eq:dcchoice}
m=fk,\quad f=0.74+1.2\,\bar d-\bar d^{\,2},\qquad g=-a_0\operatorname{Re}(\bar Z\hat w),\quad a_0=0.32-0.2\,\bar d .
\end{equation}
Since $XZ=\tfrac14\partial_{\hat w}\hat K$, $g$ is $-2a_0XR$, a multiple of the radial velocity. The constants in $f$ and $a_0$ were chosen numerically, and the proof needs only the inequality in the next lemma. For $C\to\infty$ the inequality is easy to understand. With $f=1$ the surface $\mathcal L$ becomes a round sphere, $\mathsf S$ tends to $\tfrac k2$ times the identity and $X\arg W_*$ to $\tfrac k4$, so that \eqref{eq:dcineq} reads $2>1$ in the unit $\tfrac k4$.

\begin{lemma}[interval arithmetic]\label{lem:dcineq}
Let $\mu\in(0,1)$ and $C>C_{L_1}(\mu)$. With the choice \eqref{eq:dcchoice}, inequality \eqref{eq:dcineq} holds on $\mathcal L\setminus B$.
\end{lemma}
Theorem~\ref{thm:dynconv} follows from this lemma and Proposition~\ref{prop:dccrit}. In the rest of this section we reduce the lemma to inequalities between explicit functions of at most five variables.

\medskip\noindent\textbf{The matrix.}\ {}
The maps $\mathsf I$ and $\mathsf J$ commute with $(Z,\hat w)\mapsto(e^{i\alpha}Z,e^{i\alpha}\hat w)$, and this rotation only shifts $\varphi$ by $2\alpha$ in $\hat K$. So we may take $Z=s:=\sqrt R\ge0$ with the tide evaluated at $(R,\varphi)$. Let $V=\hat w-2iRs=a+ib$, which is $\partial_{\hat w}\hat K$, let $p=(fk)^{-1}\partial_Z\hat K$, and $\mathsf N=|V|^2+|p|^2$. In Appendix~\ref{app:dynconv} we compute a real number $\mathsf a$ and a complex number $\mathsf s$, explicit functions of $\mu$, $k$, $R$, $\varphi$ and $V$, such that $\tfrac4k\mathsf S-\mathsf q=\mathsf M(\mathsf q)/\mathsf N$ for every $\mathsf q\in\mathbb{R}$, with the symmetric matrix
\begin{equation}\label{eq:dcM}
\begin{aligned}
\mathsf M_{11}&=(\mathsf a+f-\mathsf q)\,\mathsf N+\operatorname{Re}\bigl(\bar{\mathsf s}\,(V^2-p^2)\bigr),\\
\mathsf M_{22}&=2\mathsf a|V|^2+2f|p|^2+\tfrac{8R}k\operatorname{Im}(pV)-\mathsf q\,\mathsf N,\\
\mathsf M_{12}&=(f-\mathsf a)\operatorname{Re}(\bar pV)+\operatorname{Re}(\bar{\mathsf s}\,pV)+\tfrac{2R}k\operatorname{Im}(V^2-p^2).
\end{aligned}
\end{equation}
Then \eqref{eq:dcineq} says that $\mathsf M(\mathsf q)$ is positive definite for $\mathsf q=\tfrac4k(X\arg W_*+Xg)$. If this holds for some $\mathsf q$, it holds for all smaller ones, so \emph{upper bounds for $X\arg W_*$ are enough}. Where $|u|\ge\tau_2$ we have $W_*=W$, and $X\arg W$ is explicit too.

\medskip\noindent\textbf{Near $B$.}\ {}
Here we need the twist estimate in the other direction.
\begin{lemma}\label{lem:dctwist}
Let $|u|\le\tau_2$, $u\ne u_B$. In the notation of Lemma~\ref{lem:twist} with $t=\tfrac15$,
\begin{equation}\label{eq:dctwist}
X\arg W_g\le\frac k4-\frac R2+\varsigma_*k,\qquad \varsigma_*=\frac d4+\frac{R_at}k+\frac{t^2\chi}2+\frac{2cR_a\beta\chi}k+\frac{\Psi_0}4\Bigl(1+\frac{2R_at}{L_0}\Bigr),
\end{equation}
and $\varsigma_*<0.0991$ for all $\mu\in(0,1)$ and $C>C_{L_1}(\mu)$ (interval arithmetic).
\end{lemma}
\begin{proof}
In the proof of Lemma~\ref{lem:twist} $X\arg W_g$ is $\tfrac k4-\tfrac R2-\tfrac14\operatorname{Im}u_B$ plus terms that are estimated by their absolute values. These estimates and $|u_B|\le d\,k$ give the upper bound as well. The bounds increase with $t$, so $t=\tfrac15$ serves for all $|u|\le\tau_2$. By the facts (1) to (3) after \eqref{eq:rho} $\varsigma_*$ is largest at $C=C_{L_1}$. The number comes from the program \texttt{rest2.cpp}, which evaluates $\varsigma_*$ there on $4000$ intervals of $\bar d\in[0,1]$, with upper bounds for $c$ and $\kappa$ and a lower bound for $k$ on each interval. The largest value, $0.09903$, occurs near $\bar d=0.94$. A second table with $1000$ intervals, made by another program, gives $4\varsigma_*\le0.3983$.
\end{proof}
For $|u|\le\tau_1$ we have $W_*=W_g$. For $\tau_1\le|u|\le\tau_2$, the formula after \eqref{eq:Wstar} shows that $X\arg W_*$ exceeds a mean value of $X\arg W$ and $X\arg W_g$ by at most $\varepsilon_0|X\ln|u||$. Therefore it is enough that $\mathsf M(\mathsf q)$ is positive definite for the two values of $\mathsf q$ in which $X\arg W_*$ is replaced by $X\arg W+\varepsilon_0|X\ln|u||$ and by the right side of \eqref{eq:dctwist} plus $\varepsilon_0|X\ln|u||$. In the program $4\varsigma_*$ is replaced by the larger number $0.39831$.

\medskip\noindent\textbf{The regions.}\ {}
Put $\eta=1-x$ with $x=R/R_L$. By the reflection $(\varphi,a)\mapsto(-\varphi,-a)$ we may assume $0\le\varphi\le\pi$. Table~\ref{tab:dcreg} lists five regions, each with five variables that run through a box. In region \texttt{K} the energy is one of the variables, and $|V|$ is computed from it. In the other regions $V$ is a variable, and the energy is an explicit function of the five variables. The ends $\mu=1$, $\mu=0$, $C=\infty$ and $C=C_{L_1}$ belong to the boxes, and no limit needs a separate argument. At $L_1$ the matrix $\mathsf M$ vanishes to second order when $C\to C_{L_1}$, and for $\mu\to0$ the same happens at $L_2$, because $L_1$ and $L_2$ have the same energy in Hill's problem. In the last three regions the factor $\eta^2$ is therefore divided out of $\mathsf M$. This also makes the end $\mu\to1$ regular, where the other primary and $L_1$ come together.

\begin{table}[!ht]
\centering
\caption{The regions for Lemma~\ref{lem:dcineq}. The variables run through the intervals in the third column, and $\tan\chi=2\sqrt r\cos\frac\varphi2/(1-r)$ with $r=\kappa R$. The last column counts the boxes into which the program divides the region.}\label{tab:dcreg}
\small
\renewcommand{\arraystretch}{1.25}
\begin{tabular}{c>{\raggedright\arraybackslash}p{0.33\textwidth}>{\raggedright\arraybackslash}p{0.43\textwidth}r}
\toprule
 & region & variables & boxes\\
\midrule
\texttt{K} & $x\le\frac3{16}$, with collision & $\bar d\in[0,1]$, $\frac1k\in[0,\frac14]$, $\varphi\in[0,\pi]$, $k\sqrt R\in[0,3]$, $\arg V\in[0,2\pi]$ & $152\,126$\\
\texttt{A} & $\frac3{16}\le x\le\frac78$ & $\bar d\in[0,1]$, $x$, $\varphi\in[0,\pi]$, $a,b\in[-2.83,2.83]$ & $5\,150\,612$\\
\texttt{S} & $\eta\le\frac18$, $\bar d\le4\eta$ & $\eta$, $\frac{\bar d}\eta\in[0,4]$, $\chi\in[0,\frac\pi2]$, $\frac a\eta,\frac b\eta\in[-6,6]$ & $270\,292$\\
\texttt{L} & $\eta\le\frac18$, $\bar d\ge4\eta$, $2\cos\frac\varphi2\le2.75\,\eta$ & $\bar d\in[0,1]$, $\frac\eta{\bar d}\in[0,\frac14]$, $\frac2\eta\cos\frac\varphi2\in[0,2.75]$, $\frac a\eta,\frac b\eta\in[-6,6]$ & $85\,652$\\
\texttt{N} & $\eta\le\frac18$, $\bar d\ge4\eta$, $2\cos\frac\varphi2\ge2.75\,\eta$ & $\eta$, $\frac{1-\bar d}{\eta^2}\in[0,4.5]$, $\frac2\eta\sin\frac\varphi2\in[0,2.5]$, $\frac a\eta,\frac b\eta\in[-6,6]$ & $3\,611$\\
\bottomrule
\end{tabular}
\end{table}

\medskip\noindent\textbf{What the program proves.}\ {}
The program \texttt{cov2.cpp} divides the five boxes of Table~\ref{tab:dcreg} into $5\,662\,293$ smaller ones, not counting those that were subdivided. For each of them it proves either that $\mathsf M(\mathsf q)$ is positive definite on the whole box, for each $\mathsf q$ that is needed there, or that no point of the box belongs to an energy above $C_{L_1}$. The first conclusion holds for $3\,536\,819$ boxes and the second for $2\,125\,474$. No orbit is integrated. Appendix~\ref{app:dynconv} contains the formulas, the proof that the regions cover $\mathcal L$ and the inequality that is verified on a box. Another program proves Lemma~\ref{lem:dcineq} with another method (Section~\ref{sec:dcchecks}).

\subsection{Just below the critical energy}\label{sec:neck}
We prove Corollary~\ref{cor:neck}. Liu and Salom\~ao reduced it to two properties of the flow at $C=C_{L_1}$, stated as (a) and (b) below. Both follow from the angle $\arg W_*$, which still increases on the critical level, and from the uniqueness of the retrograde orbit for $C>C_{L_1}$. Theorem~\ref{thm:dynconv} is not needed.

Let $C=C_{L_1}(\mu)$, that is, $\Gamma=2b(R_L)$. We begin with the region open to the satellite. As in the proof of Lemma~\ref{lem:bregion}(a), $U/R$ is strictly increasing in $R\in(0,R_L]$ for every $\varphi$, and by \eqref{eq:barrier} it is at least $0$ at $R_L$. If it is $0$ there, then $h=-R_L^2/(1-\kappa R_L)$, hence $(-1)^nP_n(\cos\varphi)=1$ for all $n\ge2$, and $n=2,3$ leave only $\varphi=\pi$. So $U(\cdot,\varphi)$ has exactly one zero $R_0(\varphi)$ in $(0,R_L]$. It is simple and smaller than $R_L$ for $\varphi\ne\pi$, while $R_0(\pi)=R_L$, and it depends continuously on $\varphi$. Let $\mathcal L_0$ be the part of $\{K=0\}$ over $\{R\le R_0(\varphi)\}$, together with the collision circle, and let $p_\pm$ be its two points over $L_1$. There $u=i\bar k$, and the flow stands still. By the formula $K=\tfrac12|v|^2+4\mu U$ of Section~\ref{sec:openbook} they are the only critical points of $K$ on $\mathcal L_0$. We put $M_0=\mathcal L_0/\sigma$.

\begin{proposition}\label{prop:critical}
Let $\mu\in(0,1)$ and $C=C_{L_1}(\mu)$. Then $\mathcal L_0$ is homeomorphic to $S^3$. There are $C_n\downarrow C_{L_1}$ for which the orbits $B$ of Theorem~\ref{thm:section} converge, with all derivatives, to a closed orbit $B_0\subset\mathcal L_0\setminus\{p_\pm\}$. Every orbit $B_0$ that arises in this way is invariant under $\sigma$ and has the following properties.
\begin{enumerate}
\item Every closed orbit $\gamma\ne B_0$ on $\mathcal L_0\setminus\{p_\pm\}$, possibly run through several times, satisfies $\operatorname{lk}(\gamma,B_0)\ge1$.
\item Along $B_0$ every transverse vector turns by more than $2\pi$ relative to a global frame, so the index of $B_0$ is at least $3$.
\end{enumerate}
\end{proposition}
\begin{proof}
\emph{What remains true at $C=C_{L_1}$.} The map in the proof of Lemma~\ref{lem:unknot} is a homeomorphism from $\mathcal L_0$ to $S^3$, because for this it is enough that $U<0$ for $R<R_0(\varphi)$. Parts (b), (c) and (d) of Lemma~\ref{lem:bregion} hold with the same proofs; note that at $p_\pm$ we have $\operatorname{Im}u=\bar k>k$. In (e) we now have $\Gamma\ge3(1+2c)^{1/3}$, and the conclusion $k>4+0.56\,c$ is still strict, since $1.326>1.3217$. In Lemma~\ref{lem:lagr} both $U/R$ and its derivative vanish at $R_0=R_L$, so $Q(R_0)=0$. As $-Q'\ge6R$, we have $Q>0$ on $(0,R_L)$, and the same integral gives $Q\ge\sqrt3\,Ry_\pi$.

\emph{The angle away from $B_0$.} A point of $\mathcal L_0$ other than $p_\pm$ has $R<R_L$, so that $Q(R)>0$ and $y_\pi(R)>0$. Besides this and \eqref{eq:lev}, the proof of Proposition~\ref{prop:outer} uses only $Q\ge\sqrt3\,Ry_\pi$, $k>4+0.56\,c$ and Lemma~\ref{lem:bregion}(b). Hence $X\arg W>0$ at all points of $\mathcal L_0\setminus\{p_\pm\}$ with $|u|\ge\tau_1$ and on the collision circle.

\emph{The angle near $B_0$.} On $\{|u|\le\tau_2\}$ we have $R\le R_{\tau_2}<R_L$ by Lemma~\ref{lem:bregion}(d). On this set the right side of \eqref{eq:bflow} and all its derivatives are bounded and continuous in $C$ up to $C=C_{L_1}$. So for a suitable sequence $C_n\downarrow C_{L_1}$ the solutions $u_B$ of Proposition~\ref{prop:orbitB} converge with all derivatives to a solution $u_0$ of period $\pi$ with $|u_0|\le\delta$. It gives the orbit $B_0$. Define $W_g$ and $W_*$ with $u_0$ in place of $u_B$. Lemma~\ref{lem:twist} and the gluing use only $|u_0|\le\delta$ and Lemma~\ref{lem:bregion}(b) to (d). In the reduction to finitely many numbers, fact (1) rests on Lemma~\ref{lem:bregion}(d) and the choice of the corner on $k>4+0.56\,c$, so the bounds of Lemma~\ref{lem:tabone} hold at $C=C_{L_1}$ as well. Therefore $X\arg W_*>0$ on $\mathcal L_0\setminus(B_0\cup\{p_\pm\})$, and $X\arg W_g\ge0.096\,k$ where $u\ne u_0$ and $|u|\le\tau_1$.

(1) The function $W_*$ is continuous on $\mathcal L_0$ and vanishes exactly on $B_0$, to first order. The group $H_1(\mathcal L_0\setminus B_0)\cong\mathbb{Z}$ is generated by a small circle that runs counterclockwise around $B_0$ in the $u$-plane. It has linking number $1$ with $B_0$, because $d\lambda$ is a positive multiple of $du_1\wedge du_2$ on $\{\theta=\mathrm{const}\}$, and $\arg W_*$ increases by $2\pi$ along it. Hence $\arg W_*$ changes by $2\pi\operatorname{lk}(\gamma,B_0)$ along $\gamma$. Since it increases along $\gamma$, the linking number is positive.

(2) The bound for $X\arg W_g$ passes to the linearised flow: if $\zeta$ is a transverse vector along $B_0$, written in the coordinate $u$, then $\arg(z\zeta)$ increases at least with speed $0.096\,k$. Along $B_0$ the angle $\arg z$ decreases by $2\pi$, so $\arg\zeta$ increases by more than $2\pi$. We compare with the frame $e_1,e_2$ for $m=k$, which is defined on $\mathcal L_0\setminus\{p_\pm\}$ because $\nabla\hat K\ne0$ there. As in the proof of Proposition~\ref{prop:dccrit}, moving vectors along $X$ into $\{\theta=\mathrm{const}\}$ gives at every point with $\operatorname{Im}u<k$ a linear map with positive determinant from the plane of $e_1,e_2$ to the $u$-plane. The closed curves $\theta\mapsto(\theta,u(\theta))$ with $\operatorname{Im}u<k$, for all $\mu\in(0,1)$ and $C\ge C_{L_1}(\mu)$, can be deformed into each other through curves of this kind. So the loops of linear maps along them all have the same winding number, and by the limit $C\to\infty$ in that proof it is $0$. Thus transverse vectors turn by more than $2\pi$ relative to $e_1,e_2$. As $\mathcal L_0\setminus\{p_\pm\}$ is simply connected, every global frame with the same orientation gives the same index.
\end{proof}

\begin{proof}[Proof of Corollary~\ref{cor:neck}]
Liu and Salom\~ao work with the energy $-\tfrac12C$ and with a frame that turns clockwise, so position and momentum have to be reflected in the axis of the primaries. This reflection is symplectic and changes neither the indices nor the orientation. They regularise both collisions at once with the coordinate $x$ given by $q=\sinh^2(x/2)$. For $|q|<1$ the function $z=\sinh(x/2)$ is an analytic coordinate with nonzero derivative. Around one primary their regularisation and ours therefore differ only by a change of coordinates and of time, and the quotients are the same. In particular, at $C=C_{L_1}$ their chamber around the primary of mass $\mu$ is $M_0$.

For $C>C_{L_1}$ they take the retrograde orbits that Birkhoff's shooting method gives, and by \cite[Thm.~1.5]{LiuSalomao2025} there is a continuous family $P_3$ of such orbits that extends to $C=C_{L_1}$ and a little below. By \cite[Thm.~1.9]{LiuSalomao2025}, for $C$ slightly below $C_{L_1}$ a given chamber has a foliation of the kind described in (1), and (2) and (3) hold in it, if the following is true at $C=C_{L_1}$:
\begin{enumerate}
\item[(a)] no contractible closed orbit other than $P_3$ has rotation number $1$, linking number $0$ with the double cover of $P_3$, and action at most the $|d\lambda|$-area of a fixed disk whose boundary covers $P_3$ twice;
\item[(b)] the double cover of $P_3$ has index at least $3$.
\end{enumerate}
If this holds for both chambers, the two foliations together give the one in (1). The theorem also presupposes that $P_3$ is $2$-unknotted with rational self-linking number $-\tfrac12$, which they state together with \cite[Thm.~1.5]{LiuSalomao2025}. For $C>C_{L_1}$ it follows here from Theorem~\ref{thm:birkhoff}(2) and the remark after Corollary~\ref{cor:Pbook}.

For $C>C_{L_1}$ the orbit $P_3$ is the orbit $\bar B$ covered by $B$, by Theorem~\ref{thm:unique}(1). Since $P_3$ depends continuously on $C$, at $C=C_{L_1}$ it is the orbit covered by $B_0$ in Proposition~\ref{prop:critical}, whose double cover is $B_0$. This gives (b). A contractible closed orbit on $M_0$ other than $P_3$ lifts to a closed orbit $\gamma\ne B_0$ on $\mathcal L_0\setminus\{p_\pm\}$. A disk in $M_0$ whose boundary covers $P_3$ twice lifts to two disks with boundary $B_0$, and each of them has the intersection number $\operatorname{lk}(\gamma,B_0)\ge1$ with $\gamma$. So the linking number in (a) is not $0$, whatever the rotation number and the action are. Both chambers are covered, because $\mu\in(0,1)$ was arbitrary and we can replace it by $1-\mu$.
\end{proof}

That the joined component has infinitely many closed orbits for $C$ slightly below $C_{L_1}$, without their distribution over the two chambers, also follows from published theorems, as in \cite[Thm.~1.4]{KimRuck2026}. The component is of contact type \cite[Thm.~A, Rem.~1.9]{AFvKP2012}, and a contact form on $\mathbb{RP}^3\#\mathbb{RP}^3$ has infinitely many simple closed orbits, because this manifold is not a lens space and its second cohomology is finite \cite[Cor.~1.7]{CGHHL2026}.
\section{Hill's lunar problem}\label{sec:hillcor}

At $\kappa=0$ the scaled problem of Section~\ref{sec:hill} is Hill's lunar problem, and the parameters of all our computations include this value. For $\Gamma>3^{4/3}$ consider the bounded component of $\{h_0=-\tfrac12\Gamma\}$, regularised at collision.

\begin{corollary}\label{cor:hill}
Let $\Gamma>3^{4/3}$. The component contains exactly one retrograde orbit. This orbit is elliptic and stable in the planar problem. On its energy surface every neighbourhood of it contains invariant tori that fill a set of positive measure, and infinitely many periodic orbits without collision.
\end{corollary}
\begin{proof}
These are Theorems~\ref{thm:unique} and~\ref{thm:stable} for $\kappa=0$, which hold by Remarks~\ref{rem:uhill} and~\ref{rem:shill}.
\end{proof}

For sufficiently large $\Gamma$, without an explicit bound, it is known that there are infinitely many periodic orbits: Grotta-Ragazzo, Liu and Salom\~ao \cite[Thm.~6.1]{GrottaRagazzoLiuSalomao2025} prove it with the rotation numbers of the retrograde and the direct orbit. The corollary covers every energy below the critical one.

That the regularised component is of contact type below the critical energy is also known from Lee \cite[Cor.~1.2]{Lee2014} and from Liu and Salom\~ao \cite[Prop.~2.6]{LiuSalomaoHill2026}. The latter show that an explicit shear $(y,x)\mapsto(y+\nabla G_0(x),x)$ makes the lifted surface strictly convex up to the critical energy, and deduce that the flow is dynamically convex for every energy up to and including the critical one \cite[Cor.~2.7]{LiuSalomaoHill2026}. Their energy $\mathcal E$ and our $\Gamma$ are related by $\Gamma=-2\cdot3^{-2/3}\mathcal E$ (put $\xi=3^{-1/3}q$ and reflect $q_2$), and their critical value $-\frac92$ is our
$3^{4/3}$. For every energy below the critical one Liu and Salom\~ao also prove that the retrograde orbit binds an open book whose pages are disk-like surfaces of section, and that it bounds annulus-like ones together with each orbit that belongs to a fixed point of the return map \cite[Thm.~2.1]{LiuSalomaoHill2026}. Slightly above the critical energy they find infinitely many periodic orbits \cite[Thm.~2.3]{LiuSalomaoHill2026}.
\section{The computer-assisted parts}\label{sec:trust}
The three theorems rest on different programs and partly on different published results, which are listed in Table~\ref{tab:depends}.

\begin{table}[ht]
\centering
\caption{What the theorems depend on. Theorems~\ref{thm:main} and~\ref{thm:mainconvex} also use Theorem~\ref{thm:birkhoff}, but not each other. Corollaries~\ref{cor:return} and~\ref{cor:symmetric}(2) depend on the first two columns.}\label{tab:depends}
\footnotesize
\setlength{\tabcolsep}{4pt}
\begin{tabular}{>{\raggedright\arraybackslash}p{0.11\textwidth}>{\raggedright\arraybackslash}p{0.30\textwidth}>{\raggedright\arraybackslash}p{0.26\textwidth}>{\raggedright\arraybackslash}p{0.24\textwidth}}
\toprule
 & Theorem~\ref{thm:birkhoff} & Theorem~\ref{thm:main}, in addition & Theorem~\ref{thm:mainconvex}, in addition\\
\midrule
published theorems & the fixed point theorem of Schauder, the fibration theorem of Ehresmann, and for uniqueness Hopf's theorem on the rotation of the tangent \cite{Hopf1935}; not \cite[Prop.~5.1]{AFvKP2012}, see below. For Corollary~\ref{cor:symmetric} also Brouwer's theorem on involutions \cite{Brouwer1919}, for Corollary~\ref{cor:neck} two theorems of Liu and Salom\~ao \cite[Thms.~1.5, 1.9]{LiuSalomao2025} & Moser's theorem on invariant curves and Birkhoff's fixed point theorem, both as in \cite{SiegelMoser1971}, and a theorem of Fayad and Krikorian (Theorems~\ref{thm:moser} to~\ref{thm:fk}) & none; for Corollary~\ref{cor:Pbook} a theorem of Hryniewicz and Salom\~ao \cite[Cor.~1.8]{HryniewiczSalomao2016}, for Corollary~\ref{cor:annulus} one of Hryniewicz, Salom\~ao and Wysocki \cite[Thm.~1.17]{HryniewiczSalomaoWysocki2023}\\
programs & \texttt{table.cpp}: a table of $200$ entries and $6603$ boxes of parameters (Appendix~\ref{app:tables}). For uniqueness \texttt{orbit\_bound.cpp}, the same $6603$ boxes with a sharper bound, and \texttt{unique.cpp} and \texttt{spiral.cpp}, three lists with about a million boxes (Appendix~\ref{app:unique}) & \texttt{cover.cpp} in the folder \texttt{stability/tori}: $1224$ boxes of parameters, and \texttt{check\_cover2.py}, which checks the cover; as a check \texttt{tcap.cpp}: $1154$ boxes, and \texttt{check\_cover.py} (Appendix~\ref{app:stability} and Part~3 of the supplement) & \texttt{cov2.cpp}: $5.7$ million boxes, a script that checks the cover, and two small programs, \texttt{claims.cpp} and \texttt{rest2.cpp}; as a check \texttt{cover.cpp} in the folder \texttt{convexity/cover}: $320$ million boxes, half of them only subdivided (Appendix~\ref{app:dynconv} and Part~3 of the supplement)\\
interval arithmetic & its own, without a library: each operation rounds to nearest and the result is moved outwards & its own, without a library, with directed rounding; in \texttt{tcap.cpp} CAPD \cite{CAPD2021}, with directed rounding, and its automatic differentiation, while the step of the integration and the arithmetic for the parameters are our own & its own, without a library: Taylor models with bounds for the rounding errors; directed rounding in \texttt{cover.cpp}\\
variables & the two parameters, at most three variables of position and velocity, no orbits & two parameters, and the invariant tori near one orbit up to third order; in \texttt{tcap.cpp} the orbit and the flow near it up to third order & the two parameters, three variables of position and velocity, no orbits\\
in common & \multicolumn{3}{>{\raggedright\arraybackslash}p{0.82\textwidth}}{the compiler and the floating-point unit of the processor; the coordinates of Section~\ref{sec:setting}}\\
\bottomrule
\end{tabular}
\end{table}

\medskip\noindent\textbf{Theorem~\ref*{thm:birkhoff}.}\ {}
The proof does not need the cited result on contact type, because Section~\ref{sec:openbook} shows directly that $\mathcal L$ is a smooth hypersurface diffeomorphic to $S^3$. The form $\lambda$ of Lemma~\ref{lem:star} is used for area-preserving return maps, in Sections~\ref{sec:return} and~\ref{sec:symmetric} for Corollaries~\ref{cor:return} and~\ref{cor:symmetric}, and in the proof of Theorem~\ref{thm:unique}(3). Of this form they use only that $d\lambda$ is the symplectic form and how $\lambda$ behaves under $\sigma$ and $\mathcal R$, and not that it is a contact form.

The first table (Lemma~\ref{lem:tabone}) proves that the angle increases near the periodic orbit, and the second (Lemma~\ref{lem:tabtwo}) that this orbit exists for $k\le10$, while for $k\ge10$ the existence is proved by hand. Both were computed again by a second program that shares no code with the first, with the same conclusions.

The uniqueness, ellipticity and nondegeneracy of the orbit rest on the three lists of Appendix~\ref{app:unique} and on the sharper bound for the size of the orbit (Lemmas~\ref{lem:ufar}, \ref{lem:unear}, \ref{lem:ucurve} and~\ref{lem:usize}). The first two of these lists prove that the second angle decreases, and the third that the angular velocity does not change its sign on an embedded retrograde orbit. Each of the three lists was proved again by a second, separately written program, and the bound for the size of the orbit by the second program of Appendix~\ref{app:tables}. Theorem~\ref{thm:section} does not depend on these lists. The rest of the proof of Theorem~\ref{thm:birkhoff} is done by hand in Sections~\ref{sec:birkhoff} and~\ref{sec:unique}.

\medskip\noindent\textbf{Theorem~\ref*{thm:main}.}\ {}
The proof in Section~\ref{sec:stable} uses Theorem~\ref{thm:birkhoff}, with its tables and lists, only to identify the orbit. The two inequalities of Proposition~\ref{prop:sbox} rest on a program that solves the equations for the invariant tori near the orbit, and on Lemmas~\ref{lem:storus} and~\ref{lem:scontr}, which are proved by hand and which no program checks. Another program, \texttt{tcap.cpp}, proves the two inequalities again for all these parameters, including Hill's problem, with a wider enclosure of $\tau$. It integrates the orbit and the flow near it and does not use the two lemmas. Both programs use the same scaling and the same set of parameters, and both rely on Theorem~\ref{thm:unique} and Lemmas~\ref{lem:bregion} and~\ref{lem:stwist}, so that an error in these would not be seen by either of them (Appendix~\ref{app:stability}). Theorem~\ref{thm:birkhoff} and Corollary~\ref{cor:symmetric}(1) do not depend on this computation. The supplement proves in another way that there are infinitely many generalised periodic orbits for every $(\mu,C)$, hence Corollaries~\ref{cor:return} and~\ref{cor:symmetric}(2), and that the orbit is stable for each $\mu$ and all but finitely many $C$. The programs for Parts~1 and~2 of the supplement are different ones.

\medskip\noindent\textbf{Theorem~\ref*{thm:mainconvex}.}\ {}
The proof in Section~\ref{sec:dynconv} uses the angle of Theorem~\ref{thm:birkhoff} and, for the orbit $B$, Theorem~\ref{thm:unique}(3). Lemma~\ref{lem:dcineq} rests on the program \texttt{cov2.cpp}, which integrates no orbit, and on two small ones: \texttt{claims.cpp} for the statement that the five regions cover the energy surface, and \texttt{rest2.cpp} for the estimate near $B$. Appendix~\ref{app:dynconv} and Lemma~\ref{lem:dctwist} contain all formulas that they evaluate. Another program, \texttt{cover.cpp}, proves the lemma again with another method and in regions of its own. The two programs have in common the statement of the lemma, the functions $f$ and $a_0$ in it, and the estimate near $B$ (Lemma~\ref{lem:dctwist}); an error in what Proposition~\ref{prop:dccrit} deduces from the lemma would not be seen by either of them. Corollaries~\ref{cor:Pbook} and~\ref{cor:annulus} depend in addition on \cite[Cor.~1.8]{HryniewiczSalomao2016} and \cite[Thm.~1.17]{HryniewiczSalomaoWysocki2023}. The other theorems do not depend on this part.

\medskip\noindent\textbf{Corollary~\ref*{cor:neck}.}\ {}
The proof uses the angle of Theorem~\ref{thm:birkhoff} and its uniqueness statement, and \cite[Thms.~1.5, 1.9]{LiuSalomao2025}, which so far is a preprint. It does not use Theorem~\ref{thm:main} or the computation behind Theorem~\ref{thm:mainconvex}. No other result of this paper depends on it.

\subsection{Repeating the computations}\label{sec:referee}
The archive contains the sources of all programs, their logs and the scripts that check the logs, but no compiled programs. The command \texttt{python -I run\_checks.py} checks all logs and repeats computations that take a few minutes. With the option \texttt{--long} it repeats a complete computer part for each of Theorems~\ref{thm:birkhoff}, \ref{thm:main} and~\ref{thm:mainconvex}, without any library, in $18$ minutes on four threads. The programs on which the proofs rest need only a compiler. The other program for Proposition~\ref{prop:sbox} needs the CAPD library and took $70$ minutes on four threads. The README of the archive gives the commands and the times.

\subsection{Comparisons and audits}\label{sec:audits}
Each of the computations listed in Table~\ref{tab:depends} was done twice, by two programs that share no code: the two tables, the bound for the size of the orbit, the three lists, the two inequalities for the stability, and the inequality for dynamical convexity. What the two programs of a pair have in common was described above and in the appendices. In particular, no second program checks the parts of the proofs that are done by hand. The archive also lists tests in which programs were run with wrong input or a deliberate error, to see that they can fail.

AI tools assisted with code development, debugging, and the review of mathematical proofs and computational results. This assistance extended to both sets of programs. The audits of the proofs and programs have so far relied on AI tools alone. They included four readings of the finished paper. A numerical search during the final reading found no counterexamples. These audits are therefore not independent of the way in which the proofs and the programs were made, and they do not replace a reading by people. The archive contains a list of the errors that were found in earlier versions and of their corrections.

\appendix
\section{The two tables for the surface of section}\label{app:tables}

The proof of Theorem~\ref{thm:section} uses the computer only in Lemmas~\ref{lem:tabone} and~\ref{lem:tabtwo}. Both are finite tables of inequalities between explicit functions, in which the only phase-space quantity is the radius $t$ in Table~\ref{tab:glue}. One short program, \texttt{table.cpp}, proves both in about five seconds on a PC.

\medskip\noindent\textbf{Arithmetic.}\ {}
The program uses its own interval arithmetic. Every sum, product, quotient and square root is computed in double precision, rounded to nearest, and the result $x$ is then moved outward by $2.3\cdot10^{-16}|x|+10^{-300}$, which is more than the rounding error. A bound for a cube root is accepted only after its cube has been compared with the argument in the same arithmetic.
For the constant $\varepsilon_0$ the program uses $\arcsin q\le q+q^3/(6(1-q^2))$ with $q=0.3$, and $\ln2>0.693147$, which gives $\varepsilon_0<0.46195$. No library is needed except for the approximate cube root. The program has to be compiled without options that change floating-point arithmetic, for example by
\begin{center}\texttt{g++ -O2 -std=c++17 -ffp-contract=off -o table.exe table.cpp}\end{center}

\subsection{Table~\ref{tab:glue}: twist and gluing}
A row belongs to an interval $[c_-,c_+]$ of length $\tfrac1{20}$ for $c=1-\mu$. A table entry belongs to such an interval and to one of ten cells $[t_-,t_+]$ of $[0.1,0.2]$. The formulas are evaluated at the corner $c=c_+$, $\kappa=(1-c_-)^{1/3}$, $k=4+0.56c_-$. This corner does not belong to a mass ratio, but by the three facts in Section~\ref{sec:twist} the result holds for the whole row and all larger $k$.
In each cell we take $t=t_+$ everywhere, except for the factor $1/t$ in \eqref{eq:G1} and \eqref{eq:G2}, where we take $t=t_-$. For each cell the program finds a number $\rho^*$, close to the solution of \eqref{eq:rho} at the corner, and proves that the left side of \eqref{eq:rho} is at
least $4$ there. The radius $R=\rho^*/k^2$ then takes the place of $R_a$; for $R_\delta$ the same is done once in each row, with $t=0.03$. The columns $G_1$, $G_2$ give the minimum over the ten cells of the lower bounds obtained in this way. The bound for $S$ is printed for the first cell and for the last one, where it is smallest. In every cell the program also checks $L_0>2R$, and the difference is always larger than $2.5$.

\begin{table}[!ht]
\centering
\caption{Lemma~\ref{lem:tabone}. The number $\rho^*$ is an upper bound for $R_ak^2$, and the last four columns are lower bounds, for all parameters of the row. These bounds have to be positive. Printed numbers are rounded to four digits and differ from the bounds proved by the program by at most $5\cdot10^{-5}$. The smallest bound for $G_1$ and $G_2$ is $0.02598$.}\label{tab:glue}
\small
\begin{tabular}{cccccccc}
\toprule
$[c_-,c_+]$ & $k\ge$ & $\rho^*$, $t=0.03$ & $\rho^*$, $t=0.2$ & $\min G_1$ & $\min G_2$ & $S$, first cell & $S$, last cell\\
\midrule
$[0.00,0.05]$ & 4.0000 & 4.1262 & 4.9027 & 0.1641 & 0.1265 & 0.1740 & 0.1567\\
$[0.05,0.10]$ & 4.0280 & 4.1301 & 4.9104 & 0.1499 & 0.1093 & 0.1666 & 0.1457\\
$[0.10,0.15]$ & 4.0560 & 4.1335 & 4.9174 & 0.1320 & 0.0942 & 0.1602 & 0.1362\\
$[0.15,0.20]$ & 4.0840 & 4.1367 & 4.9237 & 0.1149 & 0.0811 & 0.1546 & 0.1281\\
$[0.20,0.25]$ & 4.1120 & 4.1395 & 4.9293 & 0.0999 & 0.0697 & 0.1498 & 0.1211\\
$[0.25,0.30]$ & 4.1400 & 4.1420 & 4.9343 & 0.0867 & 0.0600 & 0.1458 & 0.1152\\
$[0.30,0.35]$ & 4.1680 & 4.1443 & 4.9387 & 0.0753 & 0.0518 & 0.1424 & 0.1102\\
$[0.35,0.40]$ & 4.1960 & 4.1463 & 4.9426 & 0.0654 & 0.0449 & 0.1396 & 0.1062\\
$[0.40,0.45]$ & 4.2240 & 4.1481 & 4.9460 & 0.0570 & 0.0393 & 0.1373 & 0.1030\\
$[0.45,0.50]$ & 4.2520 & 4.1497 & 4.9490 & 0.0499 & 0.0348 & 0.1355 & 0.1006\\
$[0.50,0.55]$ & 4.2800 & 4.1511 & 4.9515 & 0.0440 & 0.0313 & 0.1342 & 0.0988\\
$[0.55,0.60]$ & 4.3080 & 4.1523 & 4.9536 & 0.0391 & 0.0287 & 0.1333 & 0.0976\\
$[0.60,0.65]$ & 4.3360 & 4.1533 & 4.9554 & 0.0354 & 0.0270 & 0.1328 & 0.0971\\
$[0.65,0.70]$ & 4.3640 & 4.1541 & 4.9568 & 0.0325 & 0.0261 & 0.1326 & 0.0970\\
$[0.70,0.75]$ & 4.3920 & 4.1548 & 4.9579 & 0.0306 & 0.0260 & 0.1328 & 0.0975\\
$[0.75,0.80]$ & 4.4200 & 4.1554 & 4.9586 & 0.0296 & 0.0266 & 0.1333 & 0.0984\\
$[0.80,0.85]$ & 4.4480 & 4.1558 & 4.9591 & 0.0295 & 0.0280 & 0.1341 & 0.0999\\
$[0.85,0.90]$ & 4.4760 & 4.1560 & 4.9591 & 0.0304 & 0.0302 & 0.1353 & 0.1019\\
$[0.90,0.95]$ & 4.5040 & 4.1561 & 4.9588 & 0.0324 & 0.0335 & 0.1370 & 0.1046\\
$[0.95,1.00]$ & 4.5320 & 4.1558 & 4.9577 & 0.0363 & 0.0385 & 0.1395 & 0.1085\\
\bottomrule
\end{tabular}
\end{table}

\emph{An example for checking by hand.} Consider the weakest entry, $G_2$ in the row $[0.70,0.75]$ and the cell $[0.19,0.20]$. The corner is $c=0.75$, $\kappa=0.66943$, $k=4.392$. The numbers $\rho^*=4.1548$ for $t=0.03$ and $4.9579$ for $t=0.2$, divided by $k^2$, give $0.21539$ for $R_\delta$ and $R=0.25702$ for $R_a$, and hence $r=0.17206$, $\alpha=3.8745$, $\beta=8.8572$. Then
$L_0=3.3388$, $\chi=0.092378$ and $\Psi_0=0.11795$. The six terms subtracted from $\tfrac14$ in \eqref{eq:S} are
\[
0.02926,\quad 0.00750,\quad 0.01170,\quad 0.00185,\quad 0.07182,\quad 0.03040 ,
\]
and $S=0.0975$. The largest one, the fifth, is the variation of the tide. With $2cR^2\alpha/(0.19\,k^2)=0.10475$ we get $G_2=0.0975-0.4616\,(0.05+0.10475)=0.0260$.

\subsection{Lemma~\ref{lem:tabtwo}: the orbit for \texorpdfstring{$k\le10$}{k <= 10}}
The parameters are $d_1$ and $k$. The relation between $d_1$ and $\mu$ follows from \eqref{eq:RL}, which is equivalent to
\[
\frac\mu{1-\mu}=\bigl(1+\omega(d_1)\bigr)\frac{d_1^3}{1-d_1^3},\qquad \omega(d)=\frac1{1-d}+\frac1{(1-d)^2} .
\]
Both factors increase with $d_1$. Hence $\mu$ is an increasing bijective function of $d_1\in(0,1)$, and the range of $\kappa$ over an interval of $d_1$ is found from its two ends. The interval $[0,1]$ is divided into $80$ equal intervals, and on each of them
\eqref{eq:Lam} gives $R_L$. The lower bound for $k$ is the larger one of two: the bound that follows from $\Gamma>2b(R_L)$, and $4+0.56c$ from Lemma~\ref{lem:bregion}(e). From there to $k=10$ the program uses consecutive boxes in $k$ of relative length one per cent, and the test succeeds on each of them.

For one box in $(d_1,k)$ the unknown bounds $\mathbf a_j,\mathbf f_j$ are kept separately for $|j|\le7$, and all other modes are represented by the sum of their bounds. The program iterates the map $\mathcal M$ of Section~\ref{sec:orbitB}, slightly enlarged, until the result does not grow any more. This part serves only to
guess a box. The proof consists of the last step, in which \emph{one} evaluation of $\mathcal M$ with upward rounding shows that $\mathcal M$ maps the box into itself, and that $\|\mathbf a\|\le0.03k$, $\|\mathbf f\|<R_B$ and $R_B+\|\mathbf f\|<R_L$. Three remainders are added to all modes: the tide of degree $n\ge10$, the geometric series
for $1/\bar k$ and $1/\Omega$ after $25$ terms, and the products with modes $|j|>7$. A mode with $|j|>7$ in one factor can reach the mode $m$ of a product only through modes $l$ of the other factor with $|m-l|>7$, and therefore this remainder is small.
The factor $\ell=k/\bar k$ in the tide is written as $\ell_B+(\ell-\ell_B)$ with $\ell_B=k/k_B=1/(1+8/k^3)$, which is evaluated in the last form, so that $k$ occurs only once. The second part is $-2f\ell_B/\bar k$ and goes into the majorants. Without this the bounds are a little larger, but still below $0.03$.

The program needs $6603$ boxes, and none of them fails. Table~\ref{tab:orbit} shows how the bound for the size of the orbit depends on the mass ratio. The numbers are large for $d_1$ between $0.2$ and $0.4$ because of the near resonance in \eqref{eq:modes}: if the resonant factor $1/(2-\nu)$ is artificially replaced by the constant $0.6$, the largest value falls from $0.0283$ to $0.0186$.
The true orbits are smaller, numerically $|u_B|\le0.0157\,k$.

\begin{table}[ht]
\centering
\caption{Lemma~\ref{lem:tabtwo}: upper bounds for $\|\mathbf a\|/k$ over all $k\le10$ above the critical energy, for ten of the $80$ intervals of $d_1$. The bound needed is $0.03$. Entries are rounded to four digits; the program itself compares rigorous upper bounds.}\label{tab:orbit}
\small
\begin{tabular}{cccc}
\toprule
$d_1$ & $c=1-\mu$ & $k\ge$ & $\|\mathbf a\|/k\le$\\
\midrule
$[0.0000,0.0125]$ & $[1.0000,1.0000]$ & 4.5600 & 0.0193\\
$[0.1000,0.1125]$ & $[0.9952,0.9967]$ & 4.6003 & 0.0239\\
$[0.2000,0.2125]$ & $[0.9637,0.9702]$ & 4.6390 & 0.0273\\
$[0.3000,0.3125]$ & $[0.8742,0.8897]$ & 4.6614 & 0.0282\\
$[0.4000,0.4125]$ & $[0.7029,0.7287]$ & 4.6407 & 0.0255\\
$[0.5000,0.5125]$ & $[0.4697,0.5000]$ & 4.5606 & 0.0195\\
$[0.6000,0.6125]$ & $[0.2466,0.2713]$ & 4.4257 & 0.0123\\
$[0.7000,0.7125]$ & $[0.0962,0.1103]$ & 4.2669 & 0.0059\\
$[0.8000,0.8125]$ & $[0.0243,0.0298]$ & 4.1236 & 0.0019\\
$[0.9000,0.9125]$ & $[0.0022,0.0033]$ & 4.0274 & 0.0002\\
\bottomrule
\end{tabular}
\end{table}

\subsection{Checks}
Both lemmas were proved again by a second program, \texttt{check\_one}, which was written from the text of the proof, shares no code with the first one and uses other boxes. For Lemma~\ref{lem:tabone} it also works directly with boxes in $(c,t,k)$, $k\le64$, without the monotonicity argument, and finds
$G_1\ge0.037$, $G_2\ge0.031$ and $S\ge0.099$ there. With the ten cells of Table~\ref{tab:glue} its bound is $G_2\ge0.0252$, because its enclosures are a little wider, and this is why Lemma~\ref{lem:tabone} says $0.025$. For Lemma~\ref{lem:tabtwo} it uses boxes in $(\kappa,k)$, and $401$ of them are enough.

The formulas were compared in floating point with the Hamiltonian system itself: at $1.17$ million points of $\mathcal L$, for $240$ parameter values, about a third of them close to $L_1$, the derivative of $\arg W_*$ along the flow is positive. With $k$ in $W$ multiplied by $1.4$ it is not.
These comparisons are not part of the proof.

Both lemmas can be checked without these programs: Table~\ref{tab:glue} by hand, Lemma~\ref{lem:tabtwo} by a short interval program written from Section~\ref{sec:orbitB}.
\section{The three lists for uniqueness}\label{app:unique}

The proof of Theorem~\ref{thm:unique} uses the computer only in Lemmas~\ref{lem:usize}, \ref{lem:ufar}, \ref{lem:unear} and~\ref{lem:ucurve}. The last three are inequalities between functions that are explicit except for the radius $R$, the solution of \eqref{eq:lev}. They have two to five real variables, the second list depends in addition on a point $u_B$ in a disk, and they hold on regions that are not boxes. They are proved by covering the region with boxes and evaluating both sides in interval arithmetic. A box on which this does not succeed is halved. Table~\ref{tab:uniq} gives an overview. The arithmetic is that of Appendix~\ref{app:tables}; in addition, sine and cosine are enclosed by their Taylor polynomials with remainder, and a division by an interval that contains $0$ never leads to an accepted box.

\begin{table}[!ht]
\centering
\caption{The three lists. For the first two the proof in Section~\ref{sec:unique} needs the bound $1$, and the program proves $0.97$. The largest values that we found numerically are $0.88$ and $0.77$. In the third list the factor $0.98$ is the margin.}\label{tab:uniq}
\small
\renewcommand{\arraystretch}{1.25}
\begin{tabular}{>{\raggedright\arraybackslash}p{0.17\textwidth}>{\raggedright\arraybackslash}p{0.29\textwidth}>{\raggedright\arraybackslash}p{0.34\textwidth}r}
\toprule
list & variables & inequality & boxes\\
\midrule
first, Lemma~\ref{lem:ufar} & $\kappa$, $\tfrac1k$, $\tfrac{u_1}k\in[0,3]$, $\tfrac{u_2}k\in[-3,1.5]$ & $\mathcal S<0.97$ & $447\,144$\\
second, Lemma~\ref{lem:unear} & $\kappa$, $\tfrac1k$, $\varphi$, $t$, $\arg u$; for $t\le\tfrac3{32}$ only $\kappa$, $\tfrac1k$, $\varphi$, $\arg e$ & $1+\tfrac1R\bigl(\Delta_B+3.31\arcsin(\tfrac{\delta_*}{|u|})\,|\operatorname{Re}\zeta|\bigr)<0.97$, with the second term only for $\mathcal E>0.4$ & $502\,590$\\
third, Lemma~\ref{lem:ucurve} & (a) $d$, $x$, $\varphi$; (b) $d$, $x$ & the inequalities of the lemma & $70\,155$\\
\bottomrule
\end{tabular}
\end{table}

\medskip\noindent\textbf{The first two lists.}\ {}
The variable $\tfrac1k$ begins at $0$, and there is no separate argument for large $k$: with $R=\rho k^{-2}$ and $u_B=k^{-2}w_B$, $|w_B|\le\min(3,0.03\,k^3)$, all quantities divided by $R$ are regular at $\tfrac1k=0$. The variable $\kappa$ runs through $[0,1]$, and $u_1\ge0$ is enough in the first list because $\mathcal S$ is even in $u_1$. A box is left out only if interval arithmetic shows that it contains no point to which the lemma applies, that is, if on the whole box $C\le C_{L_1}$, or \eqref{eq:lev} has no solution with $u_2<\bar k$, or $\mathcal E$ is outside the range of the list. For the first of these conditions the program uses that $2\min b$ increases with $c$ and $\kappa$. In the first list $R$ is not a variable. On a box it is replaced in $\mathcal H_*(R)/R$ by an upper bound $R'$, the smallest one of the bound from the criterion before Lemma~\ref{lem:ufar}, an upper bound for $R_0$ and, for $u_2\ge k$, the bound $R<\tfrac{\tau}{1-2\tau}k$ with $\tau=\tau_0(c)$ at the smallest $c$ of the box, which expresses the condition $R/\bar k<\tau_0(c)$. The factor $\ell$ is replaced by the interval $[\tfrac k{k+2R'},1]$, and for $u_2>k$ its upper end is lowered to $k/u_2$, because $u_2<\bar k$. A box with $u_2\le k$ is left out if $\tfrac14R''|u||p|<0.4$ on all of it, where $R''$ is the first of these bounds, so that $\mathcal E<0.4$ there, and a box with $u_2\ge k$ if $u_2\ge k+2R'$ on all of it. On every other box the inequality is proved for the whole box. In the second list $R$ is enclosed with \eqref{eq:lev}, the point $u_B$ is not a variable but is replaced by the whole disk $|u_B|\le\delta_*$ with the help of \eqref{eq:ulin}, and the quotients of differences are enclosed as described after \eqref{eq:ulin}. For $\partial R$ the program intersects the two enclosures of step (i); on boxes where its enclosure of $R$ on the segment fails, it uses only the direct quotient. The program needs a few seconds for the first list and one to three minutes for the second.

\medskip\noindent\textbf{The third list.}\ {}
By \eqref{eq:ugamma} $R_L^3$ and $\gamma$ are rational functions of $d$, and the tide is written without division by $\kappa$ as in \eqref{eq:T}. A box is left out only if $\hat\Pi(x,\varphi)<\hat\Pi(1,\pi)$ on all of it. The left side of the second inequality in (a) is a convex function of $n_*$, so it is evaluated at the two ends of the interval for $n_*$. This takes about two seconds. The value $A=0.68$ leaves little freedom: at $x=1$, $d=\tfrac12$ inequality \eqref{eq:unearL} without the factor $0.98$ is $A^2>\tfrac7{17}$, or $A>0.6417$, and for $A=0.8$ the inequalities in (a) are false at some points.

\emph{An example for checking by hand.} The weakest point of \eqref{eq:unearL} is close to $d=0.4555$, $x=0.97$. There $R_L^3=0.24033$, $\gamma=0.14582$ and $\epsilon=0.55817$, the left side is $1.5679$, and the right side is $0.98\cdot0.4624\cdot0.88529\cdot3.9174=1.5716$.

\medskip\noindent\textbf{The size of $B$.}\ {}
For Lemma~\ref{lem:usize} the program of Appendix~\ref{app:tables} was run again on the same $6603$ boxes with the additional condition $\|\mathbf a\|\le3k^{-2}$. The largest value of $k^2\|\mathbf a\|$ is $2.9151$.

\medskip\noindent\textbf{Checks.}\ {}
All inequalities of this appendix were proved again by other programs, which use other variables and another enclosure of $R$. The formulas were also compared in floating point with the Hamiltonian system; this is not a part of the proof. The archive contains the details.
\section{The invariant tori near the retrograde orbit}\label{app:stability}

In this appendix we prove Proposition~\ref{prop:sbox}, the only place where the computer is used in Section~\ref{sec:stable}. We have to find the retrograde orbit, the angle by which the nearby orbits turn around it, and the change of this angle with the distance, with an error that is under control for all parameters at once. The last of these numbers depends on the flow up to third order, and an integration over a whole turn would have to carry many derivatives along. We avoid the integration. If one looks for the invariant tori around the orbit as a power series in the distance, then the two frequencies on the tori are among the unknowns, and the coefficients of the series are periodic functions that satisfy simple equations. An approximate solution of these equations is found numerically, and a contraction argument proves that there is an exact one close to it.

We keep the notation of Section~\ref{sec:stable} and write $\mathsf L=1+\varepsilon w$, so that $\Lambda=\ell_0\mathsf L$. The letters $u$, $v$, $s$, $p$, $q$, $g$ and $\sigma$ have a meaning of their own here. Constants denoted by $\beta$ are unknown numbers.

\subsection{The equations of motion}
Let $\psi$ be the eccentric longitude, that is, the eccentric anomaly plus $\mathsf g$. Instead of $x$ we use $v\in\mathbb{C}$ with $x=2\sqrt{\mathsf L}\,v$, and we put $u=(1-|v|^2)^{1/2}$ and $s=ve^{-i\psi}$. Then the square root of $\xi$ is linear in $u$ and $s$, and
\begin{equation}\label{eq:skepler}
\xi=\ell_0^2\hat\xi,\qquad \hat\xi=\mathsf L^2e^{i\psi}(u-s)^2,\qquad \eta=\frac{i\,e^{i\psi}}{\ell_0\mathsf L}\,\frac{u+s}{u-\bar s},\qquad t=\psi+2u\operatorname{Im}s .
\end{equation}
Indeed $|u+s|^2+|u-s|^2=2$ gives $\tfrac12|\eta|^2-|\xi|^{-1}=-\tfrac12\Lambda^{-2}$, one finds $\xi\wedge\eta=\Lambda(1-2|v|^2)$, and the last formula is Kepler's equation. The eccentricity is $2u|v|$.

On the ellipse the satellite is subject to two perturbations. The rotation of the frame turns $v$ and $e^{i\psi}$ with angular velocity one, and the tide adds the force $c\nabla T_\kappa(\xi)=c\,\ell_0^2\nabla T_\delta(\hat\xi)$ to $\dot\eta$. A force changes $\eta$ and not $\xi$. With $\Upsilon=\Lambda\,\overline{\sqrt\xi}\,\eta$ we have $\sqrt\xi-i\Upsilon=2\Lambda u\,e^{i\psi/2}$ and $\sqrt\xi+i\Upsilon=-2\Lambda v\,e^{-i\psi/2}$, and differentiating these two relations for fixed $\xi$ we obtain Gauss' equations for the changes of $\Lambda$, $v$ and $\psi$. With the time divided by $\varepsilon$, the tide changes $\mathsf L$ at the rate $i\varepsilon^2\mathsf L\,G_1$, $\psi$ at the rate $\varepsilon^2G_2$ and $v$ at the rate $i\varepsilon^2e^{i\psi}G_3$, where
\begin{equation}\label{eq:sgauss}
\begin{gathered}
g=-e^{-i\psi}\,\nabla T_\delta(\hat\xi),\qquad p=(u-\bar s)\,g,\qquad q=\frac{u+\bar s}{u-s}\,g,\qquad
G_1=\tfrac12c\mathsf L\,(q-\bar q),\\
G_2=\frac1{2u}\bigl(G_1(s-\bar s)+c\mathsf L\,(p+\bar p)\bigr),\qquad G_3=\tfrac12\bigl(G_1(u-s)+c\mathsf L\,p+s\,G_2\bigr).
\end{gathered}
\end{equation}
The mean motion in Kepler's problem is $\mathsf L^{-3}$ in this time, and the equations of motion are
\begin{equation}\label{eq:sfield}
\begin{gathered}
\dot v=i\varepsilon v+i\varepsilon^2\mathsf R,\qquad \dot w=i\varepsilon\mathsf W,\qquad \dot t=1+\varepsilon+\varepsilon\mathsf S,\qquad\text{with}\quad \mathsf R=e^{i\psi}G_3,\quad \mathsf W=\mathsf L\,G_1,\\
\mathsf S=\frac{\mathsf L^{-3}-1}\varepsilon+\varepsilon\Bigl(G_2\bigl(1-u(s+\bar s)\bigr)-\frac{(s-\bar s)(\bar sG_3-s\bar G_3)}{2u}+u\,(G_3+\bar G_3)\Bigr).
\end{gathered}
\end{equation}
The function $\mathsf S$ contains the effect of the tide on $t$ and the change of the mean motion. In its first term the factor $\varepsilon$ is cancelled by hand, and it is $-w\,(3+3\varepsilon w+\varepsilon^2w^2)\,\mathsf L^{-3}$. The tide is written without division by $\delta$. Let $A$, $B$ and $A_2$ be the power series with $(1+y)^{-1/2}=1+yA(y)$, $(1+y)^{-3/2}=1+yB(y)$ and $A=-\tfrac12+yA_2$. As $|1+y|^{-1}=(1+yA(y))\,\overline{(1+yA(y))}$, we have at $y=\delta\hat\xi$
\begin{equation}\label{eq:stide}
T_\delta=2\operatorname{Re}(\hat\xi^2A_2)+|\hat\xi A|^2,\qquad -\nabla T_\delta=\hat\xi A+\overline{\hat\xi B}+\delta\,\hat\xi A\,\overline{\hat\xi B}.
\end{equation}
Finally, the left side of \eqref{eq:senergy} is $(1+\varepsilon)\,w-\mathsf E$ with
\begin{equation}\label{eq:sen}
\mathsf E=2\mathsf L|v|^2+\varepsilon c\,T_\delta(\hat\xi)+\varepsilon w^2\bigl(\tfrac32+\varepsilon w\bigr)\mathsf L^{-2}.
\end{equation}

We also have to prove the statement on \eqref{eq:senergy} in Section~\ref{sec:spoincare}. Let $|x|\le0.05$ and $|\varepsilon w|\le0.1$. Then the eccentricity is less than $0.053$, $|\hat\xi|\le1.21\cdot1.053<1.275$ and $r:=\delta|\hat\xi|<0.32$, since $\ell_0\le\tfrac12$. By \eqref{eq:legendre}, as in the proof of Lemma~\ref{lem:worst}, $|T_\delta|\le|\hat\xi|^2/(1-r)<2.4$ and $|\nabla T_\delta|\le|\hat\xi|\,(2-r)/(1-r)^2<4.7$. Now let $t$ and $x$ be fixed. The eccentricity changes with $\mathsf L$ at most at the rate $|v|/\mathsf L$, and a point of the ellipse with semi-major axis $1$ and given mean anomaly changes with the eccentricity at most at the rate $2.1$. Hence $|\partial\hat\xi/\partial\mathsf L|\le2\mathsf L\cdot1.053+2.1\,\mathsf L|v|<2.32+0.06<2.4$, and $|\partial T_\delta/\partial\mathsf L|<11.3$. As $\varepsilon\le\tfrac18$, the derivative of the left side of \eqref{eq:senergy} with respect to $w$ is $\mathsf L^{-3}+\varepsilon-\varepsilon^2c\,\partial T_\delta/\partial\mathsf L>1.1^{-3}-11.3/64>\tfrac12$. At $\varepsilon w=0.1$ the first two terms of \eqref{eq:senergy} are at least $0.69+0.1$ and at $\varepsilon w=-0.1$ at most $-0.93-0.1$, while the other two have modulus less than $0.31$. Hence there is exactly one solution in this range.

\subsection{The tori and the twist coefficient}
We look for tori $|z|=\mathrm{const}$, parametrised by an angle $\theta$ along the orbit and by $z\in\mathbb{C}$ near $0$, on which the flow is
\begin{equation}\label{eq:sfreq}
\begin{gathered}
\dot\theta=\Omega:=\Omega_0+\varepsilon\beta_{11}|z|^2,\qquad \dot z=i\varsigma z,\quad \varsigma:=\varsigma_0+\varepsilon^2\beta_{21}|z|^2,\\
\Omega_0=1+\varepsilon+\varepsilon\beta_{00},\qquad \varsigma_0=\varepsilon\,(1+\varepsilon\beta_{10}).
\end{gathered}
\end{equation}
The unknown functions of $(\theta,z)$ are $v$, $w$, $\chi$ and $\Psi$, where $t=\theta-i\chi$ and $\psi=\theta-i\Psi$, so that $\chi$ and $\Psi$ are purely imaginary and Kepler's equation is
\begin{equation}\label{eq:skep}
\Psi-\chi+u\,(s-\bar s)=0 .
\end{equation}
Let $\mathfrak J$ be the ideal generated by $z^3$, $\bar z^3$ and all monomials of degree four in $z$ and $\bar z$. We compute modulo $\mathfrak J$. The unknowns are then polynomials $\sum v_{jk}(\theta)z^j\bar z^k$ with eight terms, and the equations for $z^3$ and $\bar z^3$ can be left out, because these terms have no influence on the others. Invariance means
\begin{equation}\label{eq:sinv}
\begin{gathered}
\mathcal Dv=i\varepsilon v+i\varepsilon^2\mathsf R,\qquad \mathcal Dw=i\varepsilon\mathsf W,\qquad \mathcal D(\theta-i\chi)=1+\varepsilon+\varepsilon\mathsf S\pmod{\mathfrak J},\\
\mathcal D=\Omega\,\partial_\theta+i\varsigma\,(z\partial_z-\bar z\partial_{\bar z}) .
\end{gathered}
\end{equation}
The flow is reversed by $(\xi,\eta)\mapsto(\bar\xi,-\bar\eta)$, which is $(v,w,\psi,t)\mapsto(\bar v,w,-\psi,-t)$. We therefore ask that all coefficient functions $v_{jk}$, $w_{jk}$, $\chi_{jk}$, $\Psi_{jk}$ have real Fourier coefficients; this means that the family is invariant under $(\theta,z)\mapsto(-\theta,\bar z)$ together with the reversal.

\begin{lemma}\label{lem:storus}
Let $v$, $w$, $\chi$, $\Psi$ be polynomials in $z$, $\bar z$ as above whose coefficients are analytic in $\theta$ with real Fourier coefficients, with $w$ real and $\chi$, $\Psi$ imaginary, and let \eqref{eq:skep} and \eqref{eq:sinv} hold modulo $\mathfrak J$ with $0<4\varsigma_0<\Omega_0$. Suppose that the coefficients of $1$ and of $z\bar z$ in $(1+\varepsilon)w-\mathsf E$ have mean value zero, that $|x|<0.05$ and $|\varepsilon w|<0.1$ for $z=0$, and that the mean value of
\begin{equation}\label{eq:sarea}
\mathfrak a:=|x_{10}|^2-|x_{01}|^2-4\varepsilon\operatorname{Re}(w_{10}\bar\chi_{10}),\qquad\text{where}\quad x=2\sqrt{\mathsf L}\,v=x_{00}+x_{10}z+x_{01}\bar z+\cdots .
\end{equation}
is positive. Then $\mathfrak a$ does not depend on $\theta$, the curve $z=0$ is a solution $x(t)$ of \eqref{eq:sxflow} with period $2\pi$ and $x(0)\in\mathbb{R}$, and for this solution
\begin{equation}\label{eq:stautorus}
\omega=2\pi\,\frac{\varsigma_0}{\Omega_0},\qquad \tau=\frac{2\pi}{\mathfrak a\,\Omega_0^2}\bigl(\beta_{21}\,\Omega_0-(1+\varepsilon\beta_{10})\,\beta_{11}\bigr).
\end{equation}
\end{lemma}
\begin{proof}
(1) \emph{The energy.} Let $\mathsf H=(1+\varepsilon)w-\mathsf E$. This is the left side of \eqref{eq:senergy}, so the flow preserves it, and $\mathcal D\mathsf H\in\mathfrak J$. Let $h_m$ be a Fourier coefficient of the coefficient of $z^j\bar z^k$ in $\mathsf H$, and $d=j-k$. For the monomials $1$, $z$ and $z^2$ and their conjugates we get $(m\Omega_0+d\varsigma_0)h_m=0$. Since $|d|\varsigma_0<\tfrac12\Omega_0$, the factor vanishes only for $m=d=0$, and then $h_m=0$ by assumption. After this the same equation holds for $z\bar z$, $z^2\bar z$ and $z\bar z^2$, and the conclusion is the same. Hence $\mathsf H\in\mathfrak J$.

(2) \emph{Coordinates.} Replace $w$ by the solution $w(x,t)$ of \eqref{eq:senergy}. By (1) this changes only terms in $\mathfrak J$. Now $(\theta,z)\mapsto(x,t)$ is an analytic map from a neighbourhood of the circle $z=0$ into the energy surface. The flow preserves the restriction of the symplectic form to this surface, which is $\ell_0\,(dt\wedge d\mathsf L+dx_1\wedge dx_2)$. On a slice $\theta=\mathrm{const}$, at $z=0$, we have $dt=-i(\chi_{10}dz+\chi_{01}d\bar z)$ and $d\mathsf L=\varepsilon(w_{10}dz+w_{01}d\bar z)$ with $\chi_{01}=-\bar\chi_{10}$ and $w_{01}=\bar w_{10}$. Hence the form is $\ell_0\,\mathfrak a\,dz_1\wedge dz_2$ there. By \eqref{eq:sinv} the linearised flow along the circle maps the slices to each other and rotates $z$, and therefore $\mathfrak a$ does not depend on $\theta$. As $\mathfrak a>0$ and the direction of the flow is the kernel of the form, the slice is transverse to the flow. Therefore $(\theta,z)\mapsto(x,t)$ is a local diffeomorphism near the circle, and in the coordinates $(\theta,z)$ the equations of motion are \eqref{eq:sfreq} up to terms in $\mathfrak J$.

(3) \emph{The orbit.} For $z=0$ we have $t=\theta-i\chi_{00}(\theta)$, and $t$ increases by $2\pi$ with $\theta$. As $\dot t>0$ on the energy surface, $x$ is a function of $t$ with period $2\pi$. At $\theta=0$ the sum of the Fourier coefficients of $\chi_{00}$ is real and imaginary, so $t=0$, and $x(0)$ is real.

(4) \emph{The return map.} Let $F$ be the return map of the section $\theta=0$, in the coordinate $z$. Along an orbit that starts at $z$ the number $|z|^2$ changes by $O(|z|^4)$ during one turn, and the turn takes the time $2\pi/\Omega(|z|^2)+O(|z|^3)$. Thus
\[
F(z)=z\,\exp\Bigl(2\pi i\,\frac{\varsigma(|z|^2)}{\Omega(|z|^2)}\Bigr)+\mathrm{const}\cdot z^3+\mathrm{const}\cdot\bar z^3+O(|z|^4).
\]
There are no terms of order two, so by Lemma~\ref{lem:stwist}(1),(2) the multiplier of $F$ is $\lambda=e^{i\omega}$ with $\omega$ as in \eqref{eq:stautorus}, $0<\omega<\tfrac\pi2$, and its twist coefficient is $\mathcal T(F)=2\pi\,\frac{d}{d|z|^2}\frac\varsigma\Omega$ at $z=0$. This derivative is $\varepsilon^2\Omega_0^{-2}\bigl(\beta_{21}\Omega_0-(1+\varepsilon\beta_{10})\beta_{11}\bigr)$.

The flow from $\theta=0$ to $t=0$ conjugates $F$ to the map \eqref{eq:smap}. On the section $t=0$ the symplectic form is $\ell_0\,dx_1\wedge dx_2$, and we take an area-preserving coordinate there in which the multiplier is also $\lambda$. Let $g$ be the conjugating map. Its differential $dg(0)$ commutes with the multiplication by $\lambda$, which is not real, so it is the multiplication by a number $\gamma$, and $|\gamma|^2=\mathfrak a$ because $\mathfrak a>0$. By the proof of Lemma~\ref{lem:stwist}(3) $\mathcal T(F)=|\gamma|^2\,\mathcal T$. This is the formula for $\tau=\varepsilon^{-2}\mathcal T$.
\end{proof}

\subsection{The equations for the Fourier coefficients}
We compare in \eqref{eq:sinv} the coefficients of $e^{im\theta}z^j\bar z^k$. Let $d=j-k$, and let $f_m$ denote the Fourier coefficients of $f_{jk}$. The result is
\begin{equation}\label{eq:sfourier}
\begin{aligned}
(m\Omega_0+d\varsigma_0-\varepsilon)\,v_m&=\varepsilon^2\mathsf R_m-(m\varepsilon\beta_{11}+d\varepsilon^2\beta_{21})\,v_m',\\
(m\Omega_0+d\varsigma_0)\,w_m&=\varepsilon\mathsf W_m-(m\varepsilon\beta_{11}+d\varepsilon^2\beta_{21})\,w_m',\\
(m\Omega_0+d\varsigma_0)\,\chi_m&=\varepsilon\mathsf S_m-(m\varepsilon\beta_{11}+d\varepsilon^2\beta_{21})\,\chi_m'\qquad(\text{for }m=d=0\text{ see below}),
\end{aligned}
\end{equation}
where the prime denotes the coefficient that belongs to $z^{j-1}\bar z^{k-1}$, if $j,k\ge1$. For $m=d=0$ the third equation is $\beta_{00}=\mathsf S_0$ in the monomial $1$ and $\beta_{11}=\mathsf S_0$ in $z\bar z$. The choice of $\theta$ and $z$ is still free, and we use it to prescribe that $v_{10}$ has mean value $\tfrac12$ and that $v_{21}$, $\chi_{00}$ and $\chi_{11}$ have mean value $0$. Then the first equation for $m=0$ becomes $\beta_{10}=2\mathsf R_0$ in the monomial $z$ and $\beta_{21}=2\mathsf R_0$ in $z^2\bar z$. The mean values of $w_{00}$ and $w_{11}$ are not determined by \eqref{eq:sfourier} either. For them we take the equation $(1+\varepsilon)w_0=\mathsf E_0$ of the energy, which Lemma~\ref{lem:storus} requires. The equation of \eqref{eq:sfourier} that it replaces holds by symmetry, since $\mathsf W$ is imaginary and has real Fourier coefficients.

The equations with $m\ne0$ are divided by $m$, and those with $m=0$ by the factor $\varepsilon$ or $\varepsilon^2$ that they contain. This is the only place where powers of $\ell_0$ are removed. Afterwards the main terms are of order one, also at $\ell_0=0$.

We solve in the order $1$, $z$, $z^2$, $z\bar z$, $z^2\bar z$. The unknowns for the monomial $J=z^j\bar z^k$ are the five functions $y=(v_{jk},\bar v_{kj},w_{jk},\chi_{jk},\Psi_{jk})$, where $v$ and $\bar v$ are regarded as independent, with a number $\beta$ in the place of the mean value that has been prescribed. In all formulas $\bar v$ is then replaced by the second unknown, $\bar w$ by $w$ and $\bar\Psi$ by $-\Psi$. We number the equations like the unknowns: the first is the first line of \eqref{eq:sfourier}, the second its conjugate for $z^k\bar z^j$, the third and the fourth are the other two lines, and the fifth is \eqref{eq:skep}. We write them as $\mathcal R_J(y)=0$. The earlier unknowns enter as parameters, the later ones do not occur.

\subsection{The contraction argument}\label{sec:scontr}
For $f=\sum f_me^{im\theta}$ let $\|f\|=\sum|f_m|\,(\tfrac98)^{|m|}$. This norm is submultiplicative, and a function with finite norm is analytic. For the five functions of one monomial we use
\[
\|y\|=\|y_1\|+\|y_2\|+\|y_3\|+\|y_4\|+\tfrac14\|y_5\|,
\]
where the number $\beta$ is counted in the place that it occupies. Let $\hat y_J$ be approximate solutions with $|m|\le18$. The derivative $\mathcal M_d$ of $\mathcal R_J$ with respect to $y$ consists of the diagonal terms in \eqref{eq:sfourier}, of multiplications by the derivatives of $\mathsf R$, $\bar{\mathsf R}$, $\mathsf W$, $\mathsf S$, $\mathsf E$ and $u(s-\bar s)$ with respect to $v$, $\bar v$, $w$ and $\Psi$ along the orbit $z=0$, followed by the division by $m$, and of one column for $\beta$. It depends on $J$ only through $d\in\{0,1,2\}$. Let $\mathcal A_d$ be the following approximate inverse. On the modes $|m|\le8$ it is a matrix that inverts the corresponding part of $\mathcal M_d$ approximately. On the modes $|m|>8$ it is multiplication by a number $\hat\Omega^{-1}\approx\Omega_0^{-1}$ in the first four equations, and $\Psi$ is obtained as the fifth right side plus $\hat\Omega^{-1}$ times the fourth.

In a weighted $\ell^1$ space the norm of a linear operator is the supremum of the norms of its columns, each divided by the weight of its basis vector. For $1-\mathcal A_d\mathcal M_d$ the columns with $|m|\le8$ are finite sums, which are computed one by one. All other columns are estimated together, for each of the five unknowns. Let $\sigma=(1,1,1,1,\tfrac14)$ be the weights in the norm.

We begin with the unknown $\chi$, the fourth one. It occurs only on the left side of the fourth equation and, with the coefficient $-1$, in Kepler's equation \eqref{eq:skep}. Let $|m|>8$, put $\chi=e^{im\theta}$ and set all other unknowns equal to zero. Then $\mathcal M_d$ gives the function $a\,e^{im\theta}$ with $a=\Omega_0+d\varsigma_0/m$ in the fourth equation and $-e^{im\theta}$ in the fifth. From these $\mathcal A_d$ forms $\chi=a\hat\Omega^{-1}e^{im\theta}$ and $\Psi=(-1+a\hat\Omega^{-1})e^{im\theta}$. Hence $1-\mathcal A_d\mathcal M_d$ maps our vector to $\chi=(1-a\hat\Omega^{-1})e^{im\theta}$, $\Psi=(1-a\hat\Omega^{-1})e^{im\theta}$, and as $\varsigma_0=\varepsilon(1+\varepsilon\beta_{10})$ and $|m|\ge9$, the norm of this column is
\[
\Bigl(1+\frac{\sigma_5}{\sigma_4}\Bigr)\Bigl|1-\frac a{\hat\Omega}\Bigr|\ \le\ \Bigl(1+\frac{\sigma_5}{\sigma_4}\Bigr)\Bigl(\Bigl|1-\frac{\Omega_0}{\hat\Omega}\Bigr|+\frac{\varepsilon\,|d(1+\varepsilon\beta_{10})|}{9\,\hat\Omega}\Bigr).
\]

For the $l$-th unknown with $l\le3$ the left side of \eqref{eq:sfourier} gives the same without the factor in front, but with $\Omega_0+\varepsilon(d(1+\varepsilon\beta_{10})+e_l)/m$ in place of $a$, where $e=(-1,1,0)$. For $l=5$ it gives nothing, because $\mathcal A_d$ takes over the coefficient $1$ of $\Psi$ in \eqref{eq:skep} exactly. If $l\ne4$, the unknown also occurs in $\mathsf R$, $\bar{\mathsf R}$, $\mathsf W$, $\mathsf S$, $\mathsf E$ and $u(s-\bar s)$. Let $g^{il}_k$ be the Fourier coefficients of the function by which it is multiplied in the $i$-th equation. Then $e^{im\theta}$ is mapped to the modes $n=m+k$, with the coefficients $\varepsilon_ig^{il}_k/n$ up to sign after the division by $n$, where $\varepsilon_i=\varepsilon^2$ for $i=1,2$ and $\varepsilon_i=\varepsilon$ for $i=3,4$. The weight of the mode $n$ is at most $(\tfrac98)^{|k|}$ times that of the mode $m$, and for $m>8$ we have $n\ge9+k$. Let $\|\mathcal A_d\|_{i,k}$ be the norm of $\mathcal A_d$ on the modes $n\ge9+k$ of the $i$-th equation. Altogether, with $e_4=0$, the norm of a column with $m>8$ is at most
\begin{equation}\label{eq:stail}
\Bigl(1+\frac{\sigma_5}{\sigma_4}[l=4]\Bigr)\Bigl(\Bigl|1-\frac{\Omega_0}{\hat\Omega}\Bigr|+\frac{\varepsilon\,|d(1+\varepsilon\beta_{10})+e_l|}{9\,\hat\Omega}\Bigr)
+\sum_{i,k}\frac{\sigma_i}{\sigma_l}\,\frac{\varepsilon_i\,|g^{il}_k|}{9+k}\,\bigl(\tfrac98\bigr)^{|k|}\,\|\mathcal A_d\|_{i,k},
\end{equation}
where the first product is absent for $l=5$ and the sum is absent for $l=4$. Some terms of the sum have to be changed:
\begin{itemize}
\item for $i=5$ the quotient $\varepsilon_i/(9+k)$ is replaced by $1$, because \eqref{eq:skep} is not divided by $n$;
\item for $k\le-9$ the mode $n=0$ can occur, in which the equations were divided by $\varepsilon$ or $\varepsilon^2$. The quotient is then replaced by the largest factor in the $i$-th equation, which is $\varepsilon$ for $i=2$, and for $i=1$ if $d\ne1$, and $1$ in the other cases;
\item for $k\le-9$, $d=0$ and $i=3$ the mode $n=0$ belongs to the equation $(1+\varepsilon)w_0=\mathsf E_0$, and $|g^{3l}_k|$ is replaced by the larger one of the coefficients that come from $\mathsf W$ and from $\mathsf E$;
\item for $m<-8$ we have $-n\ge9-k$, and $k$ is replaced by $-k$ in the denominator, in $\|\mathcal A_d\|_{i,k}$ and in the two conditions $k\le-9$;
\item the part of $g^{il}$ with more than $18$ modes is bounded by its norm, with the largest factor of the $i$-th equation and the norm of $\mathcal A_d$ on all modes of this equation.
\end{itemize}

Let $q_d$ be a bound for $\|1-\mathcal A_d\mathcal M_d\|$ that holds for all $y$ in the balls of radius $\varrho_J$ around $\hat y_J$, where $\varrho=10^{-5},10^{-4},10^{-2},10^{-2}$ for $J=1,z,z^2,z\bar z$. For the dependence on the earlier unknowns let $\gamma_{d,K}$ be a bound, on the same balls, for the norm of $\mathcal A_d$ composed with the multiplications by the coefficients of the monomial $K$ in those derivatives. There is no radius $\varrho_J$ for $J=z^2\bar z$, and $\gamma_{1,z^2\bar z}$ is taken at $\hat y_{z^2\bar z}$. This is enough, because for $J\ne1,z$ the equations are affine in $y_J$ and $\mathcal M_d$ does not depend on $y_J$. Finally put $\|y\|_d=\sum_{i\le4}\|\mathcal A_d\|_i\,\|y_i\|$, where $\|\mathcal A_d\|_i$ is the norm of $\mathcal A_d$ on the $i$-th equation, and $\alpha_d=\max_{i\le4}\|\mathcal A_d\|_i$. In $\|y\|_d$ the functions are meant with their prescribed mean values, without $\beta$.

\begin{lemma}\label{lem:scontr}
Let $\varepsilon\le\tfrac18$, $q_d<1$, and let $r_1$, $r_z$, $r_{z^2}$, $r_{z\bar z}$, $r_{z^2\bar z}$ be defined by
\begin{align*}
(1-q_0)\,r_1&=\|\mathcal A_0\mathcal R_1(\hat y)\|,\\
(1-q_1)\,r_z&=\|\mathcal A_1\mathcal R_z(\hat y)\|+\gamma_{1,z}r_1+\varepsilon r_1\bigl(\|\hat y_z\|_1+\alpha_1\varrho_z\bigr),\\
(1-q_2)\,r_{z^2}&=\|\mathcal A_2\mathcal R_{z^2}(\hat y)\|+\gamma_{2,z^2}r_1+\gamma_{2,z}r_z+\varepsilon\,(r_1+2r_z)\,\|\hat y_{z^2}\|_2,\\
(1-q_0)\,r_{z\bar z}&=\|\mathcal A_0\mathcal R_{z\bar z}(\hat y)\|+\gamma_{0,z\bar z}r_1+(\gamma_{0,z}+\gamma_{0,\bar z})r_z+\varepsilon r_1\|\hat y_{z\bar z}\|_0+\varepsilon|\hat\beta_{11}|\alpha_0r_1,\\
(1-q_1)\,r_{z^2\bar z}&=\|\mathcal A_1\mathcal R_{z^2\bar z}(\hat y)\|+\gamma_{1,z^2\bar z}r_1+(\gamma_{1,z\bar z}+\gamma_{1,z^2})r_z+\gamma_{1,\bar z}r_{z^2}+\gamma_{1,z}r_{z\bar z}\\
&\quad+\varepsilon\,(r_1+r_z)\,\|\hat y_{z^2\bar z}\|_1+\varepsilon r_{z\bar z}\bigl(\|\hat y_z\|_1+\alpha_1\varrho_z\bigr)+\varepsilon\,(|\hat\beta_{11}|+r_{z\bar z}+|\hat\beta_{21}|)\,\alpha_1r_z .
\end{align*}
If $r_J\le\varrho_J$ for the first four, then there are exact solutions $y_J$ of all five systems with $\|y_J-\hat y_J\|\le r_J$. They have real Fourier coefficients, the first two components and their conjugates belong to one function $v$, $w$ is real, and $\chi$ and $\Psi$ are imaginary.
\end{lemma}
\begin{proof}
Let the earlier unknowns be exact solutions in their balls. By the mean value theorem the map $y\mapsto y-\mathcal A_d\mathcal R_J(y)$ has the Lipschitz constant $q_d$ on the ball of radius $r_J$ around $\hat y_J$. We show below that it moves $\hat y_J$ by at most $(1-q_d)r_J$. The map is therefore a contraction of the ball and has a fixed point $y_J$, with $\mathcal A_d\mathcal R_J(y_J)=0$. As $\|1-\mathcal A_d\mathcal M_d\|<1$, $\mathcal A_d$ is onto. Its finite matrix is then invertible, so that $\mathcal A_d$ is injective and $\mathcal R_J(y_J)=0$. All equations have real coefficients, so we may work with real Fourier coefficients. For $d=0$ the equations and the ball are invariant under $(y_1,\dots,y_5)\mapsto(\bar y_2,\bar y_1,\bar y_3,-\bar y_4,-\bar y_5)$, where $\beta$ is left unchanged, if $\hat y$ is, and the solution is invariant because it is unique. For $d\ne0$ the coefficients of $\bar z^j z^k$ are defined by the same rule.

It remains to estimate $\mathcal A_d\mathcal R_J(\hat y_J)$. If the earlier unknowns had their approximate values, its norm would be the first term on the right side in the lemma. The other terms bound the change that arises when the earlier unknowns pass to their exact values, while $y_J$ is fixed at $\hat y_J$. We carry this out for $J=z^2\bar z$, where everything occurs that can occur.

\emph{The terms with $\gamma$.} Let $F$ be one of the functions $\mathsf R$, $\bar{\mathsf R}$, $\mathsf W$, $\mathsf S$, $\mathsf E$, $u(s-\bar s)$. We integrate its derivative along the segment from the approximate to the exact values. The change of $F$ is then a sum of products of two polynomials in $z$, $\bar z$: the derivatives of $F$, with the coefficients that enter $\gamma_{1,K}$, and the changes of the unknowns, which have the coefficients $y_{K'}-\hat y_{K'}$. Only the products with $KK'=z^2\bar z$ count, and they are
\[
\begin{array}{c|ccccc}
K' & 1 & z & \bar z & z^2 & z\bar z\\\hline
K & z^2\bar z & z\bar z & z^2 & \bar z & z\\\hline
\text{bound} & \gamma_{1,z^2\bar z}\,r_1 & \gamma_{1,z\bar z}\,r_z & \gamma_{1,z^2}\,r_z & \gamma_{1,\bar z}\,r_{z^2} & \gamma_{1,z}\,r_{z\bar z}
\end{array}
\]
The unknowns of $\bar z$ are, up to order and sign, the conjugates of those of $z$, and therefore their change is bounded by $r_z$ too.

\emph{The terms with $\varepsilon$.} They come from the numbers $\beta$ in \eqref{eq:sfourier}. The error of $\beta_{00}$, $\beta_{10}$ and $\beta_{11}$ is at most $r_1$, $r_z$ and $r_{z\bar z}$, because each $\beta$ is counted in the norm with weight $1$. In $\Omega_0$, $\varsigma_0$ and on the right side the four numbers $\beta_{00},\beta_{10},\beta_{11},\beta_{21}$ have the factors $m\varepsilon$, $\varepsilon^2$, $m\varepsilon$, $\varepsilon^2$. For $m\ne0$ we divide by $m$, and all factors are at most $\varepsilon$ in modulus. For $m=0$ only $\beta_{10}$ and $\beta_{21}$ are left. They keep the factor $\varepsilon$ where we divide by $\varepsilon$. In the first equation we divide by $\varepsilon^2$ and their factor is $1$, but there they multiply the mean values of $v_{21}$ and $v_{10}$. These are prescribed, the first one is $0$, and the second one has no error, so there is no contribution. It follows that the change of $\beta_{00}$ and $\beta_{10}$, which multiply $\hat y_J$, contributes at most $\varepsilon(r_1+r_z)\|\hat y_J\|_1$. The number $\beta_{11}$ multiplies the functions $y_z$ of the monomial $z$, and here both factors change:
\[
\beta_{11}y_z-\hat\beta_{11}\hat y_z=(\beta_{11}-\hat\beta_{11})\,y_z+\hat\beta_{11}\,(y_z-\hat y_z).
\]
The exact $y_z$ satisfies $\|y_z\|_1\le\|\hat y_z\|_1+\alpha_1\varrho_z$, and $\|y_z-\hat y_z\|_1\le\alpha_1r_z$. This gives $\varepsilon r_{z\bar z}(\|\hat y_z\|_1+\alpha_1\varrho_z)$ and $\varepsilon|\hat\beta_{11}|\alpha_1r_z$. The number $\beta_{21}$ is an unknown of the system for $J$ itself and stays fixed at $\hat\beta_{21}$. It also multiplies $y_z$ and contributes $\varepsilon|\hat\beta_{21}|\alpha_1r_z$. The remaining term $\varepsilon r_{z\bar z}\alpha_1r_z$ of the lemma is not needed; it only makes the bound larger.

The other systems are shorter. For $J=z^2$ we have $KK'=z^2$ only for $K'=1$ and $K'=z$, there are no primed functions in \eqref{eq:sfourier}, and $\beta_{10}$ has the factor $d=2$. For $J=z\bar z$ we have $d=0$, so $\beta_{10}$ does not occur. The primed functions are those of the monomial $1$, whose error is at most $r_1$, and $\beta_{11}$ is an unknown of this system. For $J=z$ only $K'=1$ is possible, $\beta_{10}$ is an unknown of this system, and only $\beta_{00}$ changes, which multiplies $\hat y_z$. Here $\varepsilon r_1\|\hat y_z\|_1$ would be enough, and the program uses the larger number that is needed for $J=z^2\bar z$.
\end{proof}

\subsection{The computation}
The set of parameters in Proposition~\ref{prop:sbox} is covered by $1224$ rectangles, with sides between $\tfrac1{128}$ and $\tfrac1{32}$ in $\kappa$ and between $\tfrac1{128}$ and $\tfrac1{64}$ in $\ell_0$. On a rectangle every number in the computation is a polynomial of degree four in the two parameters, scaled to $[-1,1]$, with intervals as coefficients and a bound for the remainder; only in the bounds $q_d$ and $\gamma_{d,K}$ for the operators it is replaced by its range. A function is a trigonometric polynomial with $|m|\le18$ whose coefficients are such numbers, together with a bound for the norm of everything else; in a product the modes with $|m|>18$ go into this bound. The functions $u$, $u^{-1}$, $\mathsf L^{-1}$, $(u-s)^{-1}$, $e^\Psi$, $A$, $B$ and $A_2$ are evaluated by their power series, with a geometric bound for the tail, and as functions of $z$ by Taylor's formula. The approximate solution $\hat y$ is computed by Newton's method in floating point, as a polynomial in the parameters, and its accuracy is not assumed but enters through $\mathcal R_J(\hat y)$. The interval arithmetic uses directed rounding and no library.

On all rectangles the hypotheses of Lemma~\ref{lem:scontr} hold, with $q_0<0.40$, $q_1<0.96$, $q_2<0.42$ and $r_1<2\cdot10^{-7}$, $r_z<10^{-5}$, $r_{z^2}<10^{-4}$, $r_{z\bar z}<2\cdot10^{-4}$, $r_{z^2\bar z}\le0.02$. From the enclosures of the solutions one obtains
\begin{equation}\label{eq:sresult}
\begin{gathered}
1+\varepsilon\beta_{10}>0,\qquad \frac{\varsigma_0}{\Omega_0}\le0.1142,\qquad \mathfrak a>0,\qquad 6.61<\tau<9.64,\\
|v|<0.0174,\qquad |\mathsf L-1|<0.0103\qquad\text{for }z=0 .
\end{gathered}
\end{equation}
Here $\mathfrak a>0$ follows from the signs of $\tau$ and of $\beta_{21}\Omega_0-(1+\varepsilon\beta_{10})\beta_{11}$. In particular $|x|<0.05$ and $|\varepsilon w|<0.1$, and Lemma~\ref{lem:storus} gives Proposition~\ref{prop:sbox}. The largest value of $\varsigma_0/\Omega_0$ and the smallest of $\tau$ occur for $\ell_0$ close to $\tfrac12$ and $\kappa$ close to $1$. The corners of the rectangles are dyadic numbers, and a separate script, \texttt{check\_cover2.py}, proves in exact rational arithmetic, from the log alone, that the rectangles cover the set. It also tests the bounds in \eqref{eq:sresult} on every rectangle, except $1+\varepsilon\beta_{10}>0$, which the program itself tests, and it reports a gap if one of them is removed.

\subsection{Checks and another proof}
The equation $(1+\varepsilon)w=\mathsf E$ is imposed only for two mean values, but by the first step in the proof of Lemma~\ref{lem:storus} it holds for all coefficients. The program requires that the enclosures are compatible with this. In floating point, and not as a part of the proof, the formulas of this appendix were compared at random points with the equations of motion and with the program, and $\omega$ and $\tau$ from \eqref{eq:stautorus} with a return map computed by integration in other coordinates. For $\kappa=1$ the problem is Kepler's in the rotating frame, and there $\omega=\tfrac{2\pi}9$ at $k=4$, in agreement with the enclosure.

The two inequalities $0<\omega<\tfrac\pi2$ and $\tau\ne0$ were also proved by integration (Part~3 of the supplement). The program \texttt{tcap.cpp}, which uses the CAPD library \cite{CAPD2021}, follows the solution of \eqref{eq:sxflow} and the expansion of the flow around it up to third order over one turn, on $1154$ rectangles of parameters. The result is $0<\omega<0.71$ and $2.15<\tau<14.43$. Wherever a rectangle of one program overlaps one of the other, the enclosures of $\tau$ have common points. The program of this appendix is \texttt{cover.cpp} in the folder \texttt{stability/tori} of the archive, not the one in \texttt{convexity/cover}. Like the other one it was written with artificial intelligence tools, from the statement, the derivation for \texttt{tcap.cpp} and an earlier version of this paper, but without knowledge of the source code of \texttt{tcap.cpp}. The two programs share the scaling, the set of parameters, and the results that identify the orbit and turn the inequalities into statements about it, namely Theorem~\ref{thm:unique}, Lemmas~\ref{lem:bregion} and~\ref{lem:stwist} and, for $\kappa=0$, Lemma~\ref{lem:hill}. An error there would not be seen by either of them.
\section{The inequality for dynamical convexity}\label{app:dynconv}

To prove Lemma~\ref{lem:dcineq} we have to show that the matrix $\mathsf M(\mathsf q)$ is positive definite on $\mathcal L$, for all $\mu$, all $C>C_{L_1}$ and the values of $\mathsf q$ named in Section~\ref{sec:dcineq}. Interval arithmetic cannot be applied directly, because the energy is unbounded, some terms are quotients of small numbers when the other primary comes close, and at the equilibria the matrix tends to zero for $C\to C_{L_1}$. We therefore write it in a form in which these limits are ordinary points. Then we prove that the five regions of Table~\ref{tab:dcreg} cover $\mathcal L$, and describe what is verified on a box. Letters are as in Section~\ref{sec:dcineq}. We write $T=T_\kappa(Re^{i\varphi})$, with indices for its derivatives in $R$ and $\varphi$, and
\[
\begin{gathered}
r=\kappa R=d_1x,\qquad D=|1+q|=(1+2r\cos\varphi+r^2)^{1/2},\qquad \varrho=\frac{\bar d}D,\\
\mathsf b=\frac{1-D}r=-\frac{2\cos\varphi+r}{1+D},\qquad \varpi=\mathsf b\,(1+D+D^2).
\end{gathered}
\]

\subsection{The matrix}\label{sec:dcmatrix}
By Section~\ref{sec:dcineq} it is enough to compute at $Z=\sqrt R$. We need the second derivatives of $\hat K$ there, and its gradient $(fk\,p,V)$ for the frame.
\begin{lemma}\label{lem:dcmatrix}
Let $Y=V+2iR^{3/2}$ and
\begin{gather*}
A=1-R^3-cR^2T_R,\qquad B=cR\,T_\varphi,\qquad P=8A-|V|^2-6R^{3/2}b+2i\,(R^{3/2}a-4B),\\
\mathsf T_1=cR^2\Bigl(\frac T{R^2}+\frac{2T_R}R+\frac1{D^3}\Bigr),\qquad \mathsf T_2=cR^2\Bigl(\frac{T_R}R+\frac{iT_\varphi}{R^2}+\frac{n^2}{D^3}\Bigr),\qquad n=\frac{r+e^{-i\varphi}}D .
\end{gather*}
On $\mathcal L$, at $Z=\sqrt R$, formula \eqref{eq:dcM} holds with
\begin{equation}\label{eq:dcentries}
p=\frac P{fk\sqrt R},\qquad \mathsf a=\frac1f\Bigl(1-\frac{16}{k^3}-\frac8{k^2}\bigl(\sqrt R\operatorname{Im}Y+\mathsf T_1\bigr)\Bigr),\qquad \mathsf s=\frac4{fk^2}\bigl(i\sqrt R\,Y-6\,\mathsf T_2\bigr).
\end{equation}
Furthermore, with $\mathsf w=\dfrac{iV-fp}{Y+ik\sqrt R}$,
\begin{equation}\label{eq:dcspeeds}
\frac4kX\arg W=\operatorname{Im}\mathsf w,\qquad \frac4kX\ln|u|=\operatorname{Re}\mathsf w-\frac a{k\sqrt R},\qquad \frac4kXg=-\frac{a_0}k\operatorname{Re}\bigl(\bar VY-P\bigr) .
\end{equation}
\end{lemma}
\begin{proof}
At $Z=\sqrt R$ we have $\hat w=Y$ and $\partial_{\hat w}\hat K=V$. Put $\hat w=V+2iRZ$ in \eqref{eq:dcK}. On $\hat K=0$ we get
\begin{equation}\label{eq:dclevel}
|V|^2=8-4\Gamma R+4R^3+8cR\,T .
\end{equation}
By \eqref{eq:dcK}, $\sqrt R\,\partial_Z\hat K=4\Gamma R-6R^{3/2}b-12R^3-8cR(T+RT_R)+i(2R^{3/2}a-8cRT_\varphi)$, and with \eqref{eq:dclevel} this is $P$.

For $\zeta\in\mathbb{C}$ write $\langle\partial_Z^2\hat K\,\zeta,\zeta\rangle=h_0|\zeta|^2+\operatorname{Re}(\bar h_2\zeta^2)$. Differentiating \eqref{eq:dcK} twice we find
\begin{align*}
h_0&=4\Gamma-8\sqrt R\operatorname{Im}Y-8c\,(T+3RT_R+R^2T_{RR}+T_{\varphi\varphi}),\\
h_2&=4i\sqrt R\,Y-8c\,\bigl(2RT_R+R^2T_{RR}-T_{\varphi\varphi}+i(T_\varphi+2RT_{R\varphi})\bigr).
\end{align*}
Now use $T_\kappa(\xi)=\kappa^{-2}\bigl(|1+\kappa\xi|^{-1}-1+\kappa\operatorname{Re}\xi\bigr)$. The Laplacian of $1/|\xi|$ in the plane is $|\xi|^{-3}$, so $R^2T_{RR}+RT_R+T_{\varphi\varphi}=R^2D^{-3}$. Furthermore $4\xi^2\partial_\xi^2T=3\xi^2(1+\kappa\bar\xi)^2D^{-5}$, which is the complex conjugate of $3R^2n^2D^{-3}$, while in polar coordinates it is $R^2T_{RR}-RT_R-T_{\varphi\varphi}-2i(RT_{R\varphi}-T_\varphi)$. Hence the two brackets with $T$ are $\mathsf T_1/c$ and $3\mathsf T_2/c$, and $h_0=fk^2\mathsf a$, $h_2=fk^2\mathsf s$, because $4\Gamma=k^2-16/k$.

The mixed second derivatives of $\hat K$ at $Z=\sqrt R$ come from the term $-2|Z|^2\operatorname{Im}(\bar Z\hat w)$. The Hessian of $\tfrac1k\hat K$ in the coordinates $(\tilde z,\tilde w)$ is therefore the quadratic form
\[
\mathsf h(\zeta,\zeta')=\mathsf a|\zeta|^2+\operatorname{Re}(\bar{\mathsf s}\zeta^2)-\frac{4R}k\operatorname{Im}(\zeta\zeta')-\frac{8R}k\operatorname{Im}(\bar\zeta\zeta')+f|\zeta'|^2 .
\]
In these coordinates $(p,V)$ is normal to $\mathcal L$, so $e_0,e_1,e_2$ are $(V,-p)$, $(ip,-iV)$, $(-iV,-ip)$, divided by $\mathsf N^{1/2}$. In $\mathsf h(e_1)+\mathsf h(e_0)$ all terms with $R/k$ cancel, in $\mathsf h(e_2)+\mathsf h(e_0)$ there remains $\tfrac{8R}k\operatorname{Im}(pV)$, and in the mixed term of $e_1$ and $e_2$ there remains $\tfrac{2R}k\operatorname{Im}(V^2-p^2)$. This is \eqref{eq:dcM}. Finally $XZ=\tfrac14V$ and $X\hat w=-\tfrac14\partial_Z\hat K=-\tfrac14fk\,p$. With $W=\kappa^{3/2}(\hat w+ikZ)$, $\ln|u|=\ln|W|-\ln|Z|+\mathrm{const}$ and $g=-a_0\operatorname{Re}(\bar Z\hat w)$ we get \eqref{eq:dcspeeds}.
\end{proof}

\medskip\noindent\textbf{The tide.}\ {}
We express the tide by $\bar d$, so that the small denominators cancel when the other primary comes close. By \eqref{eq:RL} and $c+\kappa^3=1$, with $g_0=\frac{1+d_1+d_1^2}{1+\bar d+\bar d^{\,2}}$,
\begin{equation}\label{eq:dcends}
R_L^3=\frac{\bar d^{\,2}+d_1^3(1+\bar d)}{1+\bar d+\bar d^{\,2}}=1-\bar d\,(1+\bar d)\,g_0,\qquad c\,R_L^3=g_0\,\bar d^{\,3},\qquad \kappa=\frac{d_1}{R_L}.
\end{equation}
Every $\mu\in(0,1)$ corresponds to one $\bar d\in(0,1)$. Put $G=g_0x^2/R_L$, so that $cR^2=G\bar d^{\,3}$. From the formula for $T_\kappa$ and $1-D^3=r\varpi$ we obtain
\begin{equation}\label{eq:dctide}
\begin{gathered}
cT=G\,\bar d^{\,2}\varrho\,\frac{3\cos^2\varphi-2r\cos^3\varphi-(1-r\cos\varphi)^2}{1+(1-r\cos\varphi)D},\qquad
\mathsf T_1=cT-G\varrho^3(1+2\varpi\cos\varphi),\\
\mathsf T_2=G\varrho^3\bigl(n^2-1-\varpi e^{-i\varphi}\bigr),\qquad cRT_R=-G\varrho^3(1+\varpi\cos\varphi),\qquad cT_\varphi=G\varrho^3\varpi\sin\varphi,\\
A=1-R_L^3x^3+g_0x^3\varrho^3(1+\varpi\cos\varphi),\qquad B=g_0x^3\varrho^3\varpi\sin\varphi .
\end{gathered}
\end{equation}
Since $D\ge1-r\ge\bar d$, we have $\varrho\le1$, and all these terms are bounded up to $\bar d=0$.

\medskip\noindent\textbf{The energy.}\ {}
Let $\hat\Pi=R_L\Pi$ as in Section~\ref{sec:ucurve} and $\mathsf E=\hat\Pi(x,\varphi)-\hat\Pi(1,\pi)$, where $\hat\Pi(1,\pi)=1+\tfrac12R_L^3+g_0\bar d^{\,2}$. By \eqref{eq:dclevel}, $\tfrac12R_L\Gamma=\hat\Pi(x,\varphi)-\tfrac{|V|^2}{8x}$. Therefore
\begin{equation}\label{eq:dcE}
C>C_{L_1}\iff|V|^2<8x\,\mathsf E,\qquad\text{and}\qquad 4\Gamma=\frac8{R_L}\Bigl(1+\tfrac12R_L^3+g_0\bar d^{\,2}+\mathsf E-\frac{|V|^2}{8x}\Bigr).
\end{equation}
Only positions with $\mathsf E>0$ matter. In the variables $(\bar d,x,\varphi,V)$ the energy is explicit, and $e=1/k$ is the positive root of $16e^3+4\Gamma e^2=1$. With $\eta=1-x$,
\begin{equation}\label{eq:dcexcess}
\mathsf E=\eta^2\Bigl(\frac1x+\frac{R_L^3}2\Bigr)+\eta\,\bar d\,(1+\bar d)\,g_0+g_0\bar d^{\,2}\Bigl(\frac{x^2\bar d\,T}{R^2}-1\Bigr).
\end{equation}

\subsection{Near the equilibria}\label{sec:dcneck}
At $L_1$, and for $\mu\to0$ also at $L_2$, we have $V=0$, $A=B=0$ and $\mathsf E=0$, so $\mathsf M$ vanishes to second order there. In the regions \texttt S, \texttt L and \texttt N the program therefore computes with $V/\eta$, $A/\eta$, $B/\eta$ and $\mathsf E/\eta^2$. Then $P/\eta$, $p/\eta$ and $\mathsf M/\eta^2$ are given by the formulas of Lemma~\ref{lem:dcmatrix} without division by small numbers, if $A/\eta$, $B/\eta$, $\mathsf E/\eta^2$ and $n$ are written without cancellation. In each of the cases (L), (S) and (N) below, $\nu$ is the quotient that is the second variable of the region in Table~\ref{tab:dcreg}.

\begin{lemma}\label{lem:dcneck}
Let $D_0=1-r=\bar d+d_1\eta$, $\varrho_0=\bar d/D_0$, $\mathsf y=1+\cos\varphi$ and
\begin{gather*}
\Xi=\frac1x+\frac{R_L^3}2+g_0\varrho_0,\\
A_0=R_L^3(1+x+x^2)+g_0\varrho_0\bigl(d_1(1+\varrho_0)(1+\bar d)+\bar d\varrho_0((3-3\eta+\eta^2)(1+D_0)-d_1)\bigr).
\end{gather*}
Then
\begin{align}
\mathsf E&=\eta^2\,\Xi-g_0\bar d^{\,3}x^2\,\frac{\mathsf y\,\mathsf N_0}{D_0D(D_0+D)},\qquad\mathsf N_0=2+2D_0+D_0^2(1+\mathsf b)-2D_0\mathsf y,\label{eq:dcEneck}\\
A&=\eta A_0+g_0x^3\varrho^3\mathsf y\Bigl(\varpi+\frac{2(D^2+DD_0+D_0^2)}{D_0^2(D_0+D)}\Bigr).\label{eq:dcAneck}
\end{align}
\textup{(L)} If $\eta=\nu\bar d$, $2\cos\frac\varphi2=\eta t$, $w_0=1+\nu d_1$ and $h=(w_0^2+r\nu^2t^2)^{1/2}$, then $D_0=\bar dw_0$, $D=\bar dh$ and
\begin{gather*}
\frac{\mathsf E}{\eta^2}=\Xi-\frac{g_0x^2t^2\,\mathsf N_0}{2w_0h(w_0+h)},\qquad \frac B\eta=\frac{g_0x^3\varpi\,t}{h^3}\Bigl(1-\frac{\eta^2t^2}4\Bigr)^{1/2},\\
\frac A\eta=A_0+\frac{g_0x^3\nu t^2}2\Bigl(\frac{2(w_0^2+w_0h+h^2)}{w_0^2h^3(w_0+h)}+\frac{\bar d\varpi}{h^3}\Bigr),\\
n=\frac1h\Bigl(\frac{\nu\eta t^2}2-w_0-i\nu t\Bigl(1-\frac{\eta^2t^2}4\Bigr)^{1/2}\Bigr).
\end{gather*}
\textup{(S)} If $\bar d=\nu\eta$ and $\tan\chi=\frac{2\sqrt r}{D_0}\cos\frac\varphi2$, $0\le\chi<\frac\pi2$, then $\varrho_0=\frac\nu{\nu+d_1}$, $D=\frac{D_0}{\cos\chi}$, $\varrho=\varrho_0\cos\chi$, $\mathsf y=\frac{D^2\sin^2\chi}{2r}$ and
\begin{gather*}
\frac{\mathsf E}{\eta^2}=\Xi-\frac{g_0x^2\nu^2}{r^2}\bigl(\varrho_0(1-\cos\chi)-\bar d\,r\,\mathsf y\bigr),\qquad \frac B\eta=g_0x^3\nu\varrho^2\varpi\,\frac{\sin\varphi}D,\\
\frac A\eta=A_0+g_0x^3\nu\Bigl(\frac{\varrho_0^2(1-\cos^3\chi)}r+\frac{\varrho^2\varpi\,\mathsf y}D\Bigr),\\
n=\frac{\mathsf y}D-\cos\chi-i\,\frac{\sin\varphi}D,\qquad \frac{\mathsf y}D=\frac{D\sin^2\chi}{2r},\qquad \frac{\sin\varphi}D=\sin\chi\Bigl(\frac{2-\mathsf y}{2r}\Bigr)^{1/2}.
\end{gather*}
\textup{(N)} If $d_1=\nu\eta^2$, $2\sin\frac\varphi2=\eta t$, $D_1=1+r$ and $\mathsf z=1-\cos\varphi=\frac12\eta^2t^2$, then
\begin{gather*}
\frac{\mathsf E}{\eta^2}=\Xi-g_0\bar d^{\,3}x^2\Bigl(\frac{2x\nu}{1-r^2}+\frac{t^2}2\,\Theta\Bigr),\qquad \Theta=\frac{2+2D_1+D_1^2(1-\mathsf b)-2D_1\mathsf z}{D_1D(D_1+D)},\\
\frac A\eta=A_0+g_0\bar d^{\,3}x^3\eta\Bigl(\frac{x\nu(6-2r^2)}{(1-r^2)^2}+\frac{t^2}2\Bigl(\frac{2(D_1^2+D_1D+D^2)}{D_1^2D^3(D_1+D)}-\frac\varpi{D^3}\Bigr)\Bigr),\\
\frac B\eta=\frac{g_0\bar d^{\,3}x^3\varpi\,t}{D^3}\Bigl(1-\frac{\mathsf z}2\Bigr)^{1/2}.
\end{gather*}
\end{lemma}
\begin{proof}
Let first $\varphi=\pi$. Then $D=D_0$, $\varpi=1+D_0+D_0^2$ and $\bar dT/R^2=\varrho_0$. Since $x^2\bar d-D_0=-\eta(1+\bar d)+\eta^2\bar d$ and $1-\varrho_0=d_1\eta/D_0$, the last two terms of \eqref{eq:dcexcess} are $g_0\eta^2\varrho_0\,(d_1(1+\bar d)+\bar d^{\,2})=g_0\eta^2\varrho_0$. This gives \eqref{eq:dcEneck} with $\mathsf y=0$. In the same way $A=1-R_L^3x^3-g_0x^3\varrho_0^3D_0(1+D_0)$, and $1-R_L^3x^3=\bar d(1+\bar d)g_0+R_L^3\eta(1+x+x^2)$ together with $x^3=1-\eta(3-3\eta+\eta^2)$ gives $A=\eta A_0$.

For other $\varphi$ we use $D^2-D_0^2=2r\mathsf y$. By the formula for $T_\kappa$ the change of $\mathsf E$ is
\begin{equation}\label{eq:dcdiff}
-\frac{g_0\bar d^{\,3}}{d_1^2}\Bigl(\frac1{D_0}-\frac1D-r\mathsf y\Bigr)=-\frac{g_0\bar d^{\,3}}{d_1^2}\,r\mathsf y\,\frac{2-D_0D(D_0+D)}{D_0D(D_0+D)} .
\end{equation}
With $D_0=1-r$ and $D=1-r\mathsf b$ one finds $2-D_0D(D_0+D)=r\,\mathsf N_0$. For $A$ write $\varrho^3(1-\varpi)=\tfrac{\bar d^{\,3}}r\bigl(1-D_0D^{-3}\bigr)$. The difference to its value at $\varphi=\pi$ is $\tfrac{\bar d^{\,3}D_0}r\bigl(D_0^{-3}-D^{-3}\bigr)$, and this is the last term in \eqref{eq:dcAneck}.

(L) and (S) are substitutions, and for $n$ one writes $r+\cos\varphi=\mathsf y-D_0$; in (S) the first form of \eqref{eq:dcdiff} and $D_0(D_0^{-3}-D^{-3})=D_0^{-2}(1-\cos^3\chi)$ are used. In (N) we go from $\varphi=\pi$ first to $\varphi=0$, where $\tfrac1{D_0}-\tfrac1{D_1}-2r=\tfrac{2r^3}{1-r^2}$ and $\tfrac1r\bigl(D_0^{-2}+D_1^{-2}-2\bigr)=\tfrac{r(6-2r^2)}{(1-r^2)^2}$, and then to $\varphi$ with $D_1^2-D^2=2r\mathsf z$, in the same way as before.
\end{proof}

\subsection{The regions cover \texorpdfstring{$\mathcal L$}{L}}\label{sec:dccover}
One of the five conditions in Table~\ref{tab:dcreg} holds at every point with $0\le\varphi\le\pi$, because $0\le x<1$ by Lemma~\ref{lem:bregion}(a). The next lemma says that the point then lies in the root box of the region.

\begin{lemma}\label{lem:dccover}
On $\mathcal L$ with $C>C_{L_1}$ the following holds.
\begin{enumerate}
\item[(a)] If $x\le\frac3{16}$, then $k\sqrt R<3$. Always $\frac1k<\frac14$.
\item[(b)] If $\frac3{16}\le x\le\frac78$, then $|V|^2<7.14$ (interval arithmetic).
\item[(c)] If $\eta\le\frac18$, then $|V|<6\eta$.
\item[(d)] If $\eta\le\frac18$, $\eta\le\frac14\bar d$ and $2\cos\frac\varphi2\ge2.75\,\eta$, then $d_1\le4.5\,\eta^2$ and $2\sin\frac\varphi2\le2.5\,\eta$ (interval arithmetic).
\end{enumerate}
\end{lemma}
\begin{proof}
(a) Let $S=k\sqrt R$. By \eqref{eq:dclevel} $S^2(1-16k^{-3})=8-|V|^2+4R^3+8cRT$. We have $r\le x\le\tfrac3{16}$, $R\le x$ and $|T|\le R^2/(1-r)$ by Lemma~\ref{lem:worst}(b), so the right side is at most $8+4R^3\bigl(1+\tfrac2{1-r}\bigr)<8.1$. If $S\ge3$, then $k^{-2}=R/S^2<0.0209$ and $1-16k^{-3}>0.95$, hence $S^2<8.6$, a contradiction. The second statement is Lemma~\ref{lem:bregion}(e).

(b), (c) By \eqref{eq:dcE}, Lemma~\ref{lem:worst}(b) and \eqref{eq:dcEneck} at $\varphi=\pi$,
\[
|V|^2<8x\,\eta^2\,\Xi=8\eta^2\bigl(1+x(\tfrac12R_L^3+g_0\varrho_0)\bigr).
\]
As $R_L\le1$, $g_0\le3$ and $\varrho_0\le1$, this is at most $36\,\eta^2$. For $\tfrac3{16}\le x\le\tfrac78$ the program \texttt{claims.cpp} proves on six boxes of $(\bar d,x)$ that it is at most $7.14$.

(d) We show that $\mathsf E\le0$ at all other points. Put $\nu=\eta/\bar d\le\tfrac14$ and $w_0=1+\nu d_1$. Since $\mathsf y\ge\tfrac12(2.75)^2\eta^2$, \eqref{eq:dcEneck} shows that $\mathsf E\le0$ if $\mathsf N_0\ge0$ and
\begin{equation}\label{eq:dcclaimone}
\Xi\,(\varrho_0+\varrho)\Bigl(2r\nu^2+\frac{2w_0^2}{2.75^2}\Bigr)\le g_0x^2\varrho_0^2\,\mathsf N_0,\qquad\text{where}\quad \varrho\le\bigl(w_0^2+2.75^2\,r\nu^2\bigr)^{-1/2},
\end{equation}
because $\bar d^{\,3}/(D_0D(D_0+D))=\varrho_0^2\varrho^2/(\varrho_0+\varrho)$ and $\eta^2/(\mathsf y\varrho^2)=2r\nu^2+\nu^2D_0^2/\mathsf y$. The left side of \eqref{eq:dcclaimone} increases with $\varrho$ and with $\nu^2D_0^2/\mathsf y=w_0^2\eta^2/\mathsf y$, so upper bounds may be inserted. On the other hand, by part (N) of Lemma~\ref{lem:dcneck}, $\mathsf E\le0$ holds at all points with $d_1\ge4.5\,\eta^2$ or $2\sin\tfrac\varphi2\ge2.5\,\eta$ if $\Theta\ge0$ and
\begin{equation}\label{eq:dcclaimtwo}
g_0\bar d^{\,3}x^2\cdot\frac{2\cdot4.5\,x}{1-r^2}\ge\Xi\qquad\text{and}\qquad g_0\bar d^{\,3}x^2\cdot\frac{2.5^2}2\,\Theta\ge\Xi .
\end{equation}
The program divides $(\bar d,\nu,\varphi)\in[0,1]\times[0,\tfrac14]\times[0,\pi]$ into $110$ boxes. On $93$ of them it proves $\mathsf N_0\ge0$ and \eqref{eq:dcclaimone}, on $6$ it proves $\Theta\ge0$ and \eqref{eq:dcclaimtwo}, and on $11$ we have $\eta\ge\tfrac18$. Where this is better, it uses the bounds $\nu^2D_0^2/\mathsf y$ and $\bar d/D$ themselves in \eqref{eq:dcclaimone}, and in \eqref{eq:dcclaimtwo} the lower bound of $d_1/\eta^2$ on the box in place of $4.5$.
\end{proof}

In region \texttt{K} the variables $\tfrac1k$ and $S$ replace $x$ and $|V|$, so that $C=\infty$ is included. There $R=S^2/k^2$, $|V|^2$ is given by \eqref{eq:dclevel}, and $p$ is computed in the form
\[
fp=S\Bigl(1-\frac{16}{k^3}-\frac{6S}{k^3}\operatorname{Im}Y-\frac{8c}{k^2}(T+RT_R)\Bigr)+2iS\Bigl(\frac{S\,a}{k^3}-\frac{4c}{k^2}T_\varphi\Bigr),
\]
which has no division by $S$ and contains the collisions, $S=0$. In region \texttt{S} the interval $[0,\tfrac\pi2]$ for $\chi$ contains every $\varphi\in[0,\pi]$. Where $\cos\chi$ is close to $0$, the program encloses $D$ by $\max(D_0,D_0/\cos\chi)\le D\le1+r$, and $\mathsf y$ by $\mathsf y=(D^2-D_0^2)/(2r)$ and $0\le\mathsf y\le2$.

\subsection{What is verified on a box}\label{sec:dcprogram}
\medskip\noindent\textbf{Taylor models.}\ {}
A box is the image of $[-1,1]^5$ under an affine map in the five variables $t_1,\dots,t_5$. A \emph{Taylor model} consists of a polynomial $Q$ of degree two in $t$ with floating-point coefficients and a number $\rho\ge0$, and it stands for all functions $F$ with $|F-Q|\le\rho$ on $[-1,1]^5$. Sums and products of Taylor models are formed with the polynomials; the terms of degree three and four of a product, estimated by the absolute values of their coefficients, are added to $\rho$. The functions $1/y$, $\sqrt y$, $\sqrt[3]y$, $\sin$, $\cos$ and the root $e(4\Gamma)$ of $16e^3+4\Gamma e^2=1$ are replaced by their Taylor polynomials of degree two at the value in the centre, and the third derivative on the range gives the remainder; for $1/y$, with the value $y_0$ in the centre, it is exactly $-(y-y_0)^3/(y_0^3y)$. The derivatives of $e$ with respect to $4\Gamma$ satisfy
\[
e'=-\frac{e^3}{2+16e^3},\qquad \tfrac12e''=\frac{3e^5}{(2+16e^3)^3},\qquad |e'''|\le\tfrac1{32}\,(60\,e^7+384\,e^{10}).
\]
Where the range is too large, a square root, and $1/y$ for a quantity known to be at least $1$, are replaced by a constant with the range as its error; in all other cases the box is halved. After every sum and product $\rho$ is increased by $2^{-49}$ times the sum of the absolute values of all terms before cancellation, which is more than the rounding errors of binary64 arithmetic with rounding to nearest. The values of $\sin$, $\cos$, $\sqrt[3]y$ and $e$ in the centre have larger errors. These are bounded separately, by $10^{-12}$ for $\sin$ and $\cos$ and by the residual of the equation for $\sqrt[3]y$ and $e$, and added to $\rho$. For $\sin$ and $\cos$ the program uses Taylor's formula at $\tfrac1{32}$ of the argument, with an error below $2\cdot10^{-17}$, and then five doublings $(s,c)\mapsto(2sc,1-2s^2)$, each of which multiplies an error by at most $4$ to first order; with the rounding errors the total is less than $5\cdot10^{-13}$. The upper bound of a Taylor model is the constant term plus $\rho$ plus the maximum over $[-1,1]$ of each $l_it_i+q_{ii}t_i^2$ plus the sum of all other $|q_{ij}|$. No library is needed except for an approximate cube root.

\medskip\noindent\textbf{The inequality.}\ {}
All formulas of Sections~\ref{sec:dcmatrix} and~\ref{sec:dcneck} are evaluated in Taylor models, with the variables of Table~\ref{tab:dcreg}. On a box the program does one of three things.

\emph{It discards the box}, if it proves that no point of it belongs to $C>C_{L_1}$. In \texttt{A}, \texttt{L}, \texttt{S} and \texttt{N} this means $8x\mathsf E-|V|^2\le0$ on the whole box, in \texttt{K} that the right side of \eqref{eq:dclevel} is negative or that $4\Gamma\le\tfrac8{R_L}(1+\tfrac12R_L^3+g_0\bar d^{\,2})$. A box is also discarded if it lies entirely in $x\ge\tfrac3{16}$ (region \texttt{K}) or $\eta\ge\tfrac18$ (region \texttt{L}), or if $\mathsf y>2$ on it (region \texttt{S}).

\emph{It accepts the box}, if for every $\mathsf q$ that is needed
\[
\mathsf M_{11}(\mathsf q)+\mathsf M_{22}(\mathsf q)>0\quad\text{and}\quad \mathsf M_{11}(\mathsf q)\mathsf M_{22}(\mathsf q)-\mathsf M_{12}^2>0
\]
on the whole box, where in \texttt{K} only the points with $|V|^2\ge0$ are considered and in \texttt{S} only those with $\mathsf y\le2$; no other points of the box belong to $\mathcal L$. For a symmetric $2\times2$ matrix the two inequalities are equivalent to positive definiteness. The values of $\mathsf q$ are
\begin{itemize}
\item if the box does not meet $|u|\le\tau_2$: $\ \mathsf q=\frac4k(X\arg W+Xg)$;
\item if it meets $\tau_1\le|u|\le\tau_2$: the four values $\mathsf q_i\pm\varepsilon_0\frac4kX\ln|u|+\frac4kXg$, $i=1,2$, where $\mathsf q_1=\frac4kX\arg W$ and $\mathsf q_2=1-\frac{2R}k+0.39831$, with $0.46161$ in place of $\varepsilon_0=0.46155\ldots$;
\item if it meets $|u|\le\tau_1$: $\ \mathsf q_2+\frac4kXg$.
\end{itemize}
A box may belong to two of these cases. Since $\mathsf M(\mathsf q)$ is affine in $\mathsf q$, it is positive definite for all values between two of them as well. By Lemma~\ref{lem:dctwist}, $\tfrac4kX\arg W_g\le\mathsf q_2$, and so Lemma~\ref{lem:dcineq} holds at every point of $\mathcal L\setminus B$ in an accepted box. In \texttt{L}, \texttt{S} and \texttt{N} trace and determinant are those of $\mathsf M/\eta^2$.

\emph{Otherwise it halves the box} in one variable. The choice of the variable does not matter.

\begin{lemma}[interval arithmetic]\label{lem:dcboxes}
Each root box of Table~\ref{tab:dcreg} is divided in this way into finitely many boxes, all of which are accepted or discarded.
\end{lemma}
The program is \texttt{cov2.cpp}. The computation consists of $77$ parts, which are intervals of the first variable. In each part the program adds the volumes of the accepted and the discarded boxes in integer arithmetic and checks that they fill the part, and a script checks in the log that the parts join without a gap. Lemmas~\ref{lem:dccover} and~\ref{lem:dcboxes} prove Lemma~\ref{lem:dcineq}.

\subsection{Checks}\label{sec:dcchecks}
\medskip\noindent\textbf{An example for checking by hand.}\ {}
The smallest value of $\tfrac4k\bigl(\lambda_{\min}(\mathsf S)-X\arg W_*-Xg\bigr)$ that we found in floating point is $0.076$. It is approached in the limit $\mu=1$, $C=C_{L_1}$ at $x=0.82$, where it does not depend on $\varphi$. In this limit $c=0$, $\Gamma=3$, $k=4$, $f=0.74$, $a_0=0.32$. Take $R=0.82$ and $V=ib$ with $b^2=8R\bigl(\tfrac1R+\tfrac{R^2}2-\tfrac32\bigr)=0.3655$, $b=0.6045$. Then $P=8(1-R^3)-b^2-6R^{3/2}b=0.530$, $p=0.198$, $\mathsf N=0.4046$, $\operatorname{Im}Y=2.0896$, $\mathsf a=-0.265$, $\mathsf M_{12}=0$, and $\mathsf M_{22}(0)=2\mathsf ab^2+2fp^2+\tfrac{8R}4\,p\,b=0.0603$. Moreover $\tfrac4kX\arg W=0.1315$ and $\tfrac4kXg=-0.0586$. Hence $\mathsf q=0.073$ and $\mathsf M_{22}(\mathsf q)/\mathsf N=0.149-0.073=0.076>0$. The other entry is larger, $\mathsf M_{11}(\mathsf q)/\mathsf N=1.04$.

\medskip\noindent\textbf{Another proof.}\ {}
The program \texttt{cover.cpp} in the folder \texttt{convexity/cover} also proves Lemma~\ref{lem:dcineq}, with interval gradients instead of Taylor models and with ten other regions (Part~3 of the supplement). The program \texttt{cov2.cpp} was written, again with artificial intelligence tools, from the statement of the inequality and without use of \texttt{cover.cpp}, and the matrix was derived anew. The two programs have in common the statement of Lemma~\ref{lem:dcineq}, the functions $f$ and $a_0$ in \eqref{eq:dcchoice}, and the estimate near $B$ in Lemma~\ref{lem:dctwist}. Neither checks Proposition~\ref{prop:dccrit} or the results used from Sections~\ref{sec:birkhoff} and~\ref{sec:unique}.

\medskip\noindent\textbf{Tests in floating point.}\ {}
These are not part of the proof. The formulas of this appendix were compared at random points with the second derivatives of $\hat K$ and with the values computed by \texttt{cov2.cpp}. Random points of $\mathcal L$ lie in the root boxes of their regions and in accepted boxes.
\section{Earlier results in detail}\label{app:earlier}
This appendix supplements Section~\ref{sec:earlier}. As there, $\mu$ is the mass of the primary around which the satellite moves.

\medskip\noindent\textbf{Surfaces of section.}\ {}
Birkhoff expected that the disk of Theorem~\ref{thm:birkhoff} has a further consequence, a direct periodic orbit of simple type \cite[p.~328]{Birkhoff1915}. By this he means an orbit that makes a single circuit of the given retrograde orbit \cite[p.~327]{Birkhoff1915}, and in this topological sense Theorem~\ref{thm:birkhoff} and Corollary~\ref{cor:symmetric}(1) together confirm it. For $\mu\in[\tfrac12,\tfrac9{10}]$ and $C_{L_1}\le C\le4.2$ Joung and van Koert \cite[Thm.~1.1]{JoungvanKoert2025} proved with the computer that there is a nondegenerate symmetric direct orbit that crosses the axis exactly twice, and they call a direct orbit plausible for all energies below the critical one \cite[p.~2]{JoungvanKoert2025}. Their statement is stronger than ours in one respect: our orbit $P$ may have collisions, and we do not say that it goes around the primary once in the plane.

That the bounded components are of contact type for every mass ratio and every $C>C_{L_1}$ is due to Albers,
Frauenfelder, van Koert and Paternain \cite{AFvKP2012}. The surfaces of section that were known to us are listed in Table~\ref{tab:sos}. In particular, part (2) of Theorem~\ref{thm:birkhoff} is not new for $\mu$ near $0$, $\tfrac12$ and $1$, nor, with a bound that is not explicit, for large $C$.

\emph{Large $C$.} For every mass ratio and sufficiently large $C$ Kummer \cite[pp.~1334--1335]{Kummer1979} describes a disk that is transverse to the flow, with the direct orbit as centre and the retrograde orbit as boundary. He computes the return map near the centre, and on the whole surface he works with the annulus between the two orbits, which he relates to Conley's \cite[Section~4]{Kummer1979}. Frauenfelder, van Koert and Zhao cite both authors for Birkhoff's conjecture in this range \cite[p.~4]{FrauenfelderVanKoertZhao2016}.

\emph{Dynamical convexity.} For $\mu$ near $0$, $\tfrac12$ and $1$ Liu and Salom\~ao prove that \emph{every} retrograde orbit binds such an
open book \cite[Thm.~1.16]{LiuSalomao2025}, \cite[Thm.~1.1]{LiuSalomaoNecks2026}. They also show that the flow is dynamically convex, which means that all closed orbits turn by a certain minimal amount. Their ranges of $\mu$ are not explicit. In Hill's lunar problem they prove dynamical convexity for every energy up to and including the critical one \cite[Cor.~2.7]{LiuSalomaoHill2026}, and below it that the retrograde orbit binds an open book with disk-like pages \cite[Thm.~2.1(i)]{LiuSalomaoHill2026}. For $\mu\in[\tfrac12,1]$ and $4.2\le C\le4.2+2\cdot10^{-6}$ Joung and van Koert proved with the computer that the regularised component is convex in Levi-Civita's coordinates, and hence dynamically convex \cite[Thm.~1.5]{JoungvanKoert2025}. For Kepler's problem in the rotating frame, the case $\mu=1$, dynamical convexity for every $C>C_{L_1}$ was proved by Albers, Fish, Frauenfelder and van Koert \cite[Thm.~1.1]{AFFvK2013}. They asked whether it holds in the restricted problem too \cite[p.~2]{AFFvK2013}, and they refer to \cite{AFFHvK2012} for a range of mass ratios at sufficiently low energies. For large $C$ it is not surprising, because in scaled coordinates the surface is close to a round sphere (Section~\ref{sec:dcineq}).

\emph{Annuli.} Hryniewicz, Salom\~ao and Wysocki \cite[Thm.~1.17]{HryniewiczSalomaoWysocki2023} show that for a dynamically convex flow the retrograde and the direct orbit together bound an annulus-like surface of section, which is a page of an open book. They obtain such annuli for each $C>3$ and $\mu$ near $0$, depending on $C$. For every $C>C_{L_1}$ the annuli are due to Liu and Salom\~ao if $\mu$ is near $0$, $\tfrac12$ or $1$ \cite[Thm.~1.16(iii)]{LiuSalomao2025}, \cite[Thm.~1.1(ii)]{LiuSalomaoNecks2026}, and so they are in Hill's problem below the critical energy \cite[Thm.~2.1(ii)]{LiuSalomaoHill2026}. With Theorem~\ref{thm:mainconvex} the result of \cite{HryniewiczSalomaoWysocki2023} applies to every $(\mu,C)$ (Corollary~\ref{cor:annulus}).

\emph{Disks from dynamical convexity.} For $\mu$ near $0$, depending on $C$, the retrograde orbit was treated before by Hryniewicz and Salom\~ao \cite{HryniewiczSalomao2016}, and Kim \cite[Thm.~2.1]{Kim2022} found symmetric disks in this case. That there are invariant disks whenever the flow is dynamically convex is due to Frauenfelder and Kang \cite[Thm.~2.3]{FrauenfelderKang2023}; their theorem does not say which orbit is the boundary. Where dynamical convexity was known, all closed orbits with the knot type and the self-linking number of $\bar B$ were known to bind such open books: see \cite[Thm.~1.12]{HryniewiczSalomao2016} for $\mu$ near $0$, depending on $C$, \cite[Thm.~1.16(ii)]{LiuSalomao2025} and \cite[Thm.~1.1(i)]{LiuSalomaoNecks2026}. The basis of most of these results is the strict convexity of the regularised surface, or of its image under a shear, together with the theorem of Hofer, Wysocki and Zehnder \cite{HWZ1998}.

\emph{Convexity around the heavy primary.} Frauenfelder, van Koert and Zhao found a symplectic embedding of the double cover for Kepler's problem in the rotating frame whose image is convex below the first critical energy \cite{FrauenfelderVanKoertZhao2016}. In \cite{FrauenfelderVanKoertZhao2022} they extend this to the bounded component around the heavy primary of the restricted problem, outside a small neighbourhood of the collisions.

\emph{Convexity in Levi-Civita's coordinates.} For Kepler's problem in the rotating frame the surface is not convex for energies close to the critical one \cite[Thm.~1.2]{AFFvK2013}. For other mass ratios Albers, Fish, Frauenfelder and van Koert tested the tangential Hessian numerically on a discretised energy surface. Their results suggest that the surface is convex for most mass ratios, and where it was not, the set of the points concerned was very small \cite[p.~2]{AFFvK2013}. Frauenfelder, van Koert and Zhao report the ranges quoted in Section~\ref{sec:earlier} \cite[p.~5]{FrauenfelderVanKoertZhao2016}. The work of Bowen Liu and van Koert that Joung and van Koert announce \cite[Remark~1.4]{JoungvanKoert2025} has the title \emph{Convexity and non-convexity of the restricted three-body problem} and is listed there as in preparation. Joung quotes from it that for $\mu=\tfrac12$ the surface is convex at $C=4.02$, and not convex at $C_{L_1}=4$ and at some energies between these two \cite[Thm.~6.4.6]{Joung2025}. In other coordinates Liu and Salom\~ao proved strict convexity for $\mu=\tfrac12$ and all $C\ge C_{L_1}$ \cite[Thm.~1.12]{LiuSalomao2025}.

Two results of Grisa
are computer-assisted; they are archived with programs but not refereed, and we have not checked them. According to its abstract, a further paper of the same author reports exact identities and a numerical scan of convexity for other mass ratios \cite{Grisa2026scan}.

\emph{Uniqueness.} When the mass of the other body is small, the retrograde orbit is unique and nondegenerate, which according to Joung and van Koert was already known to Poincar\'e. They add that in general both properties were unknown \cite[p.~1]{JoungvanKoert2025}. With the computer they prove uniqueness among symmetric orbits of small action \cite[Thm.~3.6]{JoungvanKoert2025}: for $\mu\in[\tfrac12,1]$ and $4.2\le C\le4.2+2\cdot10^{-6}$, and for $\mu\in[1-10^{-5},1]$ and $3.24\le C\le4.2$, there is a number $A>0$ such that every symmetric periodic orbit with action less than $A$ is the retrograde orbit, and this orbit is nondegenerate. Part (1) of Theorem~\ref{thm:birkhoff} covers every mass ratio and every $C>C_{L_1}$.

\emph{General theorems.} A Reeb flow on a closed three-manifold has a surface of section if it satisfies a condition of Kupka--Smale type \cite{ContrerasMazzucchelli2022}, and generic flows have one \cite{ColinDehornoyHryniewiczRechtman2024}. Theorem~\ref{thm:birkhoff} does not follow from this: such a condition is not known for a given pair $(\mu,C)$, and these theorems prescribe neither the boundary nor the genus.
For the spatial problem Moreno and van Koert \cite{MorenovanKoert2022} found hypersurfaces of section for every mass ratio, below and slightly above the first critical energy. The boundary of these hypersurfaces is the energy surface of the planar problem, so they give no information about surfaces of section in it.

\begin{table}[ht]
\centering
\caption{Earlier results on surfaces of section near one primary of mass $\mu$ below the first critical energy, and Theorem~\ref{thm:birkhoff} for comparison. ``Not explicit'': the proof gives no number. Last column: does the retrograde orbit bound a disk-like surface of section? (c) computer-assisted; (n) not refereed, and not checked by us.}\label{tab:sos}
\footnotesize
\setlength{\tabcolsep}{4pt}
\renewcommand{\arraystretch}{1.25}
\begin{tabular}{>{\raggedright\arraybackslash}p{0.25\textwidth}>{\raggedright\arraybackslash}p{0.22\textwidth}>{\raggedright\arraybackslash}p{0.21\textwidth}>{\raggedright\arraybackslash}p{0.23\textwidth}}
\toprule
source & mass $\mu$ & energies & retrograde orbit\\
\midrule
Birkhoff 1915 \cite[\S19]{Birkhoff1915} & near $1$, not explicit, depending on $C$ & each $C>3$ & yes, sketched\\
Conley 1963 \cite{Conley1963}, according to \cite{AFFHvK2012} & all & $C$ large, not explicit & no, annuli\\
McGehee 1969 \cite{McGehee1969}, according to \cite{JoungvanKoert2025} & near $1$, not explicit & all $C>C_{L_1}$ & yes\\
Kummer 1979 \cite{Kummer1979} & all & $C$ large, not explicit & yes, described in the paper's introduction; computed near the centre\\
Albers et al.\ 2012 \cite{AFFHvK2012} & near $0$, not explicit, depending on $C$ & each $C>3$ & disk, boundary not identified\\
Hryniewicz, Salom\~ao 2016 \cite[Thm.~1.12]{HryniewiczSalomao2016} & near $0$, not explicit, depending on $C$ & each $C>3$ & yes\\
Kim 2022 \cite[Thm.~2.1]{Kim2022} & near $0$, not explicit, depending on $C$ & each $C>3$ & yes, symmetric disk\\
Kim 2022 \cite[Thm.~2.6]{Kim2022} & Hill's problem & very low, not explicit & yes, symmetric disk\\
Joung, van Koert 2025 \cite[Thm.~1.5]{JoungvanKoert2025} & $[\tfrac12,1]$ (the heavier primary) & $4.2\le C\le4.2+2\cdot10^{-6}$ & yes (c)\\
Joung 2025 \cite[Thm.~8.1.1]{Joung2025} & $\tfrac12$ & $C=4.2$ & yes, explicit disk (c)\\
Liu, Salom\~ao 2025 \cite[Thm.~1.16]{LiuSalomao2025} & near $\tfrac12$, not explicit & all $C>C_{L_1}$ & yes, every retrograde orbit\\
Liu, Salom\~ao 2026 \cite[Thm.~2.1]{LiuSalomaoHill2026} & Hill's problem & all below the critical one & yes\\
Liu, Salom\~ao 2026 \cite[Thm.~1.1]{LiuSalomaoNecks2026} & near $0$ and near $1$, not explicit & all $C>C_{L_1}$ & yes, every retrograde orbit\\
Grisa 2026 \cite{Grisa2026} & $0.01215\ldots$ (the Moon) & all $C>C_{L_1}$ & yes (c, n)\\
Grisa 2026 \cite{Grisa2026b} & $0.40145\ldots$ and $0.59854\ldots$ & all $C>C_{L_1}$ & yes (c, n)\\
\midrule
Theorem~\ref{thm:birkhoff} & every $\mu\in(0,1)$ & every $C>C_{L_1}$ & yes, every retrograde orbit (c)\\
\bottomrule
\end{tabular}
\end{table}

\medskip\noindent\textbf{The pages in Kepler's problem.}\ {}
The picture in Section~\ref{sec:ideaA} for the limit $\mu=1$ is not ours. McGehee perturbed surfaces of section of the Kepler problem. Frauenfelder and van Koert \cite{FrauenfelderVanKoert2018} proposed, as a conjecture according to \cite{Joung2025}, an explicit formula for a disk with the retrograde orbit as boundary, built from the retrograde and the direct orbit, and
Joung \cite{Joung2025} verified it for $\mu=\tfrac12$, $C=4.2$. For circular orbits our pages $\{\arg(w+i\kappa kz)=\mathrm{const}\}$ coincide with those of this formula: $w+i\kappa kz$ is linear, vanishes on the retrograde circle and turns uniformly along the direct one.
For other mass ratios Birkhoff remarked that such a disk exists if and only if every orbit, in a sufficiently long time, winds around the retrograde orbit arbitrarily often \cite[p.~327]{Birkhoff1915}.
Here the angle is used on the whole energy surface, with the sign of its derivative as the criterion and with $k$ chosen from the energy by \eqref{eq:kintro}, and this works for all $(\mu,C)$ up to $C_{L_1}$.

\medskip\noindent\textbf{Infinitely many periodic orbits.}\ {}
The existence of infinitely many periodic orbits is classical in two ranges. When nearly all mass is in the body around which the satellite moves ($\mu$ near $1$ in our notation),
Poincar\'e found an annulus-like surface of section, and the Poincar\'e--Birkhoff theorem gives infinitely many periodic orbits
\cite{Poincare1912,Birkhoff1913}; see the survey \cite[\S6]{HryniewiczSalomaoSurvey}. Birkhoff \cite[\S\S9--14, 20]{Birkhoff1915} constructed this annulus, which lies between the retrograde and the direct orbit, for $C\ge C_1$ with any fixed $C_1>\sqrt[3]{32}\approx3.175$ and a mass of the other body that is small enough, and found infinitely many symmetric periodic orbits there. For $C$ above a bound that does not depend on the mass ratio, Conley \cite{Conley1963}
constructed such sections and found long periodic orbits; see \cite[\S2]{AFFHvK2012}. Kummer \cite{Kummer1979} corrected a number in this work that does not affect the existence of the orbits. For every mass ratio and large $C$ he found a nondegenerate twist near the direct and near the retrograde orbit, and from it infinitely many invariant tori. For this reason infinitude for large $C$ should also be regarded as
classical. Theorem~\ref{thm:main} extends the statement on the tori near the retrograde orbit to every $C>C_{L_1}$. Chenciner and Llibre \cite{ChencinerLlibre1988} found invariant tori of another kind for large $C$ and every mass ratio, which are punctured by the collisions.
In Hill's lunar problem Grotta-Ragazzo, Liu and Salom\~ao proved that there are infinitely many periodic orbits for all sufficiently large values of the Jacobi constant \cite[Thm.~6.1]{GrottaRagazzoLiuSalomao2025}, with a test that uses the rotation numbers of two orbits. 

By a theorem of Cristofaro-Gardiner, Hryniewicz, Hutchings and Liu \cite{CGHHL2026} many Reeb flows in dimension three, ours among them, have two or infinitely many periodic orbits. It has been applied to the restricted problem before. Kim and Ruck \cite[Thm.~1.4]{KimRuck2026} obtained infinitely many
periodic orbits for equal masses and energies between those of $L_1$ and $L_2$. There the two components are joined, the regularised surface is
$\mathbb{RP}^3\#\mathbb{RP}^3$, and a contact form on it cannot have exactly two orbits. Below the first critical energy the surface is a lens space and exactly two is
not excluded by topology. The supplement excludes it by a volume. For small mass ratios, Liu and Salom\~ao \cite[Thm.~1.2]{LiuSalomaoNecks2026} found infinitely many periodic orbits on both sides of the open neck. Corollary~\ref{cor:neck} gives this for every mass ratio, but only for $C$ slightly below $C_{L_1}$.

\medskip\noindent\textbf{Collision orbits.}\ {}
Without restriction on the mass ratio, Frauenfelder and Zhao \cite{FrauenfelderZhao2017} found a periodic collision
orbit or infinitely many consecutive collision orbits below the first critical energy. Zhao \cite{Zhao2020} found
infinitely many generalised periodic orbits that accumulate at a primary, without fixing the energy. Poincar\'e's conjecture
\cite[Chap.~III, no.~36, p.~82]{Poincare1892} that periodic orbits are dense is, to our knowledge, open.

\section*{Acknowledgements}
The author thanks Marija Jankovic and Yarush Tiwari for their support.

\section*{Statements and Declarations}
\subsection*{Funding}
This research received no specific funding.

\subsection*{Competing interests}
The author declares no financial or non-financial competing interests.

\subsection*{Code and data availability}
The programs, their plans and logs, the scripts that check them and the supplement are available at \url{https://doi.org/10.5281/zenodo.25313071}.

\subsection*{Declaration of AI use}
AI tools contributed to the development of mathematical arguments, including the increasing-angle construction in Section~\ref{sec:birkhoff}, the uniqueness argument in Section~\ref{sec:unique}, the stability argument in Section~\ref{sec:stable} and the dynamical convexity argument in Section~\ref{sec:dynconv}. They also assisted with the computational estimates, the writing and debugging of the verification programs, the examination of mathematical proofs and the preparation of the manuscript. The scope and limitations of the computational checks are described in Section~\ref{sec:audits}. The author takes full responsibility for the mathematical content and the accompanying programs.


\end{document}